\documentclass[11pt,reqno,twoside]{amsart}
\usepackage[T1]{fontenc}
\usepackage{lmodern}
\usepackage[a4paper,textwidth=162mm,textheight=245mm,centering,headsep=6mm]{geometry}
\usepackage{amsmath,amssymb,amsthm}
\usepackage[unicode,bookmarksopen=false,bookmarksdepth=2,colorlinks=true,
  linkcolor=black,citecolor=black,urlcolor=black,
  pdftitle={Control of transfer at three},
  pdfauthor={L\"{u} Gong, Jiaye Chen, Yiyun Qin and Yeran Xu},
  pdfsubject={Kourovka Notebook, Problem 21.50}]{hyperref}
\newtheorem{thm}{Theorem}[section]
\newtheorem{lem}[thm]{Lemma}
\newtheorem{cor}[thm]{Corollary}
\numberwithin{equation}{section}
\newcommand{\F}{\mathbb F_3}
\newcommand{\Syl}{\operatorname{Syl}}
\newcommand{\Aut}{\operatorname{Aut}}

\newcommand{\norm}{\mathcal N}

\makeatletter
\@ifundefined{subjclassname@2020}{%
  \@namedef{subjclassname@2020}{2020 Mathematics Subject Classification}}{}
\makeatother
\newcommand{\proofpart}[1]{\par\smallskip\noindent\textit{#1}\enspace}
\newcommand{\doi}[1]{\href{https://doi.org/#1}{\nolinkurl{doi:#1}}}
\allowdisplaybreaks[2]
\title{Control of transfer at three}
\newcommand{\NantongAddress}{School of Mathematics and Statistics, Nantong University,
  9 Seyuan Road, Chongchuan District, Nantong, Jiangsu 226019, China}
\author[L. Gong]{L\"{u} Gong}
\author[J. Chen]{Jiaye Chen}
\author[Y. Qin]{Yiyun Qin}
\author[Y. Xu]{Yeran Xu}

\address{\NantongAddress}
\email[L\"{u} Gong]{\href{mailto:lieningzai1917@126.com}{lieningzai1917@126.com}}
\email[Jiaye Chen]{\href{mailto:Cjyi@stmail.ntu.edu.cn}{Cjyi@stmail.ntu.edu.cn}}
\email[Yiyun Qin]{\href{mailto:1797412938@qq.com}{1797412938@qq.com}}
\email[Yeran Xu]{\href{mailto:17798641211@163.com}{17798641211@163.com}}
\thanks{Corresponding author: L\"{u} Gong
  (\href{mailto:lieningzai1917@126.com}{lieningzai1917@126.com}), Nantong University.}
\date{}
\begin{document}
\begin{abstract}
For each nontrivial finite $3$-group $S$ we construct a nontrivial
characteristic subgroup whose normalizer controls transfer in every
finite group with Sylow $3$-subgroup $S$. This answers a question of
Glauberman. The proof combines a descent inside $S$ with a reduction
to almost simple groups.
\end{abstract}
\maketitle

\section{Introduction}\label{sec:intro}

How much of a finite group is needed to recover its largest abelian
quotient of prime-power order? Fix a prime $p$ and a Sylow $p$-subgroup
$S$ of a finite group $G$. The image of $S$ in the abelianization of
$G$ is its full $p$-part. Thus the quotient in question is
$S/(S\cap G')$. The group $S$ supplies the numerator, while the
denominator records which elements of $S$ become equal in the
abelianization after conjugations in $G$ are taken into account.
By the focal subgroup theorem of Higman \cite{Higman} one has
\[
 S\cap G'=\langle x^{-1}x^g\mid x,x^g\in S,\ g\in G\rangle.
\]
A subgroup $L$ containing $S$ \emph{controls transfer} if
$S\cap L'=S\cap G'$. If $L$ contains a subgroup controlling transfer,
then $L$ also controls transfer.

We ask for a subgroup $D$ that can be chosen from the group $S$ alone,
before the ambient group and its conjugations are known. It must be
nontrivial and characteristic in $S$. The first requirement excludes
the choice $D=1$, whose normalizer is always $G$. The second ensures that
$N_G(D)$ contains $N_G(S)$. Our main result concerns the prime three.

\begin{thm}\label{main}
For every nontrivial finite $3$-group $S$ there is a nontrivial
characteristic subgroup $D_{\mathrm f}(S)$ such that for every finite
group $G$ with $S\in\Syl_3(G)$ one has
\begin{equation}\label{goal}
             S\cap G'=S\cap N_G(D_{\mathrm f}(S))'.
\end{equation}
The assignment $S\mapsto D_{\mathrm f}(S)$ commutes with isomorphisms.
\end{thm}

This answers Glauberman's question in the \emph{Kourovka Notebook}
\cite[Problem~21.50]{KN}. As usual the request for a nontrivial
subgroup presupposes $S\ne1$. In the terminology of \cite{G24},
$D_{\mathrm f}$ is a positive characteristic $3$-functor. The argument
uses the classification of finite simple groups through results on
Sylow normalizers and maximal overgroups, together with explicit
calculations on modules in characteristic three.

\subsection{Transfer and fusion}
Gr\"un \cite{Grun} and Wielandt \cite{Wielandt} studied how
intersections of conjugate Sylow subgroups enter the calculation
of $p$-quotients. For background on this use of transfer see
\cite[IV, Section~3]{Huppert} and \cite{Isaacs}.
Alperin's fusion theorem \cite{Alperin} decomposes conjugations
into local ones. Alperin and Gorenstein \cite{AG} developed the
connection with transfer. The point for our problem is that the
focal subgroup records only the relations imposed by fusion on an
abelian quotient. Tate's theorem \cite{Tate} identifies control of
the elementary abelian, abelian and general $p$-quotients.
Gagola and Isaacs \cite{GI} gave a proof by transfer.

For $S\le L\le G$ the degree-one formulation of the criterion is
\[
 S\cap L'=S\cap G'
 \quad\Longleftrightarrow\quad
 H^1(G,\mathbb F_p)\longrightarrow H^1(L,\mathbb F_p)
 \text{ is onto},
\]
with trivial coefficients and the restriction map. Indeed restriction
to $S$ is injective for both groups, and the two images consist of
linear forms vanishing on $S\cap G'$ and $S\cap L'$, respectively.
Their equality gives equality on elementary abelian quotients,
to which Tate's theorem applies. Lemma~\ref{local} constructs a
form detecting failure and locates the failure on a subgroup of $S$.

The corresponding question in all cohomological degrees is stronger.
Mislin \cite{Mislin} showed that an isomorphism on mod-$p$
cohomology induced by inclusion implies control of $p$-fusion.
For odd $p$, Benson, Grodal and Henke \cite{BGH} showed that an
$F$-isomorphism suffices when $[G:L]$ is prime to $p$. Their
fusion theorem detects equality on elementary abelian subgroups.
Henke and Liao \cite{HL} restricted this test to the hyperfocal
subgroup, for which see Puig \cite{Puig}. The proof of \eqref{goal}
will use only the degree-one criterion.

\subsection{Characteristic subgroups and the prime}

A different starting point is the detection of a normal $p$-complement.
For odd $p$, Thompson \cite{Thompson} detected $p$-nilpotence
using $C_G(Z(S))$ and the normalizer of a characteristic subgroup
of $S$. To recover the quotient itself one must also handle groups
with proper nontrivial focal subgroup. Building on his earlier work
\cite{G68}, Glauberman proved in 1970 \cite{G70} that for $p\ge5$
the normalizer of either $K_\infty(S)$ or $K^\infty(S)$ controls
transfer. See also \cite[X, Theorem~8.11]{HB}. At two a Sylow
$2$-subgroup $S$ of the symmetric group $S_4$ is dihedral of order
eight. It has $|S'|=2$ but $|S\cap A_4|=4$. Its two elementary
abelian subgroups of order four are interchanged by an automorphism
of $S$. Thus no nontrivial characteristic subgroup of $S$ is normal
in $S_4$, and each has normalizer $S$ since $[S_4:S]=3$.
This rules out the analogue of Theorem~\ref{main} at two.

One line of work seeks a subgroup of $S$ normal in $G$ under local
hypotheses. The $ZJ$-theorem and the work of Glauberman and Solomon
\cite{Gstable,GS} give such results under stability assumptions.
For instance, suppose that $p$ is odd, $G$ has no section
isomorphic to $\mathrm{Qd}(p)=\mathbb F_p^2\rtimes\mathrm{SL}_2(p)$
and $C_G(O_p(G))\le O_p(G)$. In this setting one can choose a
nontrivial characteristic subgroup of $S$ normal in $G$.
Flavell and Stellmacher \cite{FS} use almost quadratic actions to make
a choice valid at every prime under these two group hypotheses.
Flavell \cite{Flavell} has given a short proof for odd primes.
Zhang, Zhang and Shen \cite{ZZS} obtain characteristicity in the
ambient group under $p$-stability and characteristic $p$.
For odd $p$ the section restriction alone already has consequences
for fusion. If $B\le S$ is strongly closed in $S$ with respect to
$G$, K{\i}zmaz \cite[Theorem~E]{KizmazZJ} proves that
$N_G(Z(J_o(B)))$ controls strong fusion. Here $J_o(B)$ is generated
by the abelian subgroups of maximum order in $B$.

A second line of work allows arbitrary $G$. The choice of a
characteristic subgroup draws on local factorizations \cite{G77},
large abelian subgroups \cite{G97,G06} and pushing up \cite{G13,GN}.
For $p\ge5$, Glauberman \cite[Theorem~4]{G97} used large abelian
subgroups to obtain a further normalizer recovering the maximal
$p$-quotient. The local
$C(G,T)$ theorem of Bundy, Hebbinghaus and Stellmacher \cite{BHS}
provided another approach. Glauberman's
variant involving the Baumann subgroup \cite{G24local} is an input
to his work on transfer \cite{G24}. In Theorem~A of the latter paper
he constructs two nontrivial characteristic subgroups $K_1,K_2$ of
each nontrivial $S$ for odd $p$, with $K_1\le Z(S)$. Writing
$H_i=N_G(K_i)$, one obtains
\begin{equation}\label{two}
 S\cap G'=(S\cap H_1')(S\cap H_2').
\end{equation}
In fact the theorem gives the smaller first factor
$S\cap C_G(K_1)'$. Since $C_G(K_1)\le H_1$ and both factors in
\eqref{two} lie in $S\cap G'$, this implies the displayed equality.
Theorem~B of \cite{G24} gives the single choice $J_N(S)$ for $p\ge5$.
At three, \eqref{two} leaves the question of finding one normalizer
whose derived group accounts for both contributions simultaneously.
The wreath product example below shows why taking the intersection
of two characteristic subgroups with joint control does not in
general solve this problem.

\subsection{The Sylow normalizer and weak closure}

There are strong criteria for using the Sylow normalizer itself.
Yoshida's theorem \cite[Theorem~4.2]{Yoshida} gives control by
$N_G(S)$ unless the regular wreath product $C_p\wr C_p$ is a quotient
of $S$. See also the character-theoretic developments in
\cite{YoshidaII}. In the absence of this quotient \emph{every}
nontrivial characteristic subgroup works, by the inclusions
$N_G(S)\le N_G(D)\le G$. Thus at three the outstanding case is
confined to groups $S$ admitting an epimorphism onto
$C_3\wr C_3$. Other approaches use
closure properties and local hypotheses on Sylow intersections
\cite{GilottiSerena,GSS,Kizmaz}. For powerful Sylow subgroups in
the sense of Lubotzky and Mann \cite{LM}, Mann proved control by
the Sylow normalizer \cite{Mann}. Moravec extended the result to
Sylow subgroups of powerful class less than $p$
\cite{Moravec24,Moravec25}. His proof of
\cite[Proposition~3.2]{Moravec25} uses the powerful class of
$C_p\wr C_p$ to exclude this quotient. If the largest powerfully
embedded subgroup $\eta(S)$ is weakly closed, its normalizer
also controls transfer \cite[Corollary~3.4]{Moravec25}.

Fusion systems place these results in a wider setting
\cite{AKO,BLO}. Kessar and Linckelmann \cite{KL} established
$ZJ$-theorems in this setting. D\'iaz, Glesser, Mazza and Park
developed fusion analogues of the nilpotence criteria of Glauberman
and Thompson \cite{DGMP09}. The same authors
\cite{DGMP} proved control of transfer by Glauberman's two functors
$K_\infty$ and $K^\infty$ individually for $p\ge5$, and control of
weak closure of elements for $p\ge3$. D\'iaz, Glesser, Park and Stancu
\cite{DGPS} established fusion-system versions of the theorems of Tate
and Yoshida. Lynd's Thompson--Lyons lemma \cite{Lynd} uses
transfer to force conjugates of particular elements into a prescribed
normal subgroup of the Sylow group.

Weak closure itself has a different history. Suppose that $p$ is
odd and $S=A\times B$. If no indecomposable direct factor of $B$
is isomorphic to a subgroup of $A$, Glauberman and Thompson
\cite[Theorem~A]{GT} showed that $S$ has a weakly closed direct
factor isomorphic to $B$. More recently, Glauberman and Lynd
\cite[Theorem~1.3]{GL26} showed, in particular, that for odd $p$
the elements of $S$ weakly closed with respect to $G$ form a direct
factor of $Z(S)$. The distinction between weak closure and control
of transfer is relevant here. We obtain a weakly closed subgroup in
an auxiliary quotient and use it to constrain the possible ambient
groups. Theorem~\ref{main} concerns finite groups. We make no assertion
for arbitrary saturated fusion systems.

\subsection{A wreath product and the prime three}\label{wreathintro}
The obstruction in Yoshida's theorem can actually occur. Let $V$ be
the subspace of $\F^4$ of coordinate sum zero. Let $A_4$ permute
coordinates, set $G=V\rtimes A_4$, and take $S=V\rtimes\langle x\rangle$
with $x=(1\,2\,3)$. Projection onto the first three coordinates
identifies $V$ with the regular $\F[\langle x\rangle]$-module.
Thus $S\simeq C_3\wr C_3$ and $N_G(S)=S$. We have
\[
 S'=[V,x],\quad \dim_{\F}[V,x]=2,\qquad S\cap G'=V.
\]
Indeed $[V,A_4]=V$ since the full permutation module is the direct
sum of $V$ and the constants, and its differences span $V$ by
transitivity. Also $A_4'$ has order four. The Sylow normalizer loses
one dimension. Now $V$ is the unique abelian subgroup of
index three in $S$. An element of $S\setminus V$ centralizes only a
line in $V$, whereas two distinct subgroups of index three intersect
in a plane. Hence $V$ is characteristic, and $N_G(V)=G$ here.
Rule (A) of Section~\ref{sec:1} takes $S$ to $V$ and the descent
then stops.

This example also tests a possible shortcut. Take the two
characteristic subgroups $Z(S)$ and $V$. Their normalizers jointly
control transfer, since $N_G(V)=G$. Yet
\[
 Z(S)\cap V=Z(S)=\langle(1,1,1,0)\rangle,\qquad N_G(Z(S))=S.
\]
Indeed a permutation stabilizing this line must fix the fourth
coordinate, and its stabilizer in $A_4$ is $\langle x\rangle$.
Thus replacing a pair by its intersection can lose a dimension
even when the intersection is nontrivial. We show after
Lemma~\ref{Qloc} that this pair works jointly in \emph{every}
ambient group with Sylow subgroup $S$.

The calculation also explains a feature of the proof. On a module
in characteristic $p$, an operator $x$ of order $p$ has cyclic norm
\[
 1+x+\cdots+x^{p-1}=(x-1)^{p-1}.
\]
On a section with $(x-1)^3=0$ this is zero for $p\ge5$. For $p=3$
a single block of length three contributes rank one. In the example
that one block detects exactly the step from $S$ to $V$. Discarding
such blocks would remove an essential case. Keeping them requires
a compatibility argument when two candidate steps intersect.

\subsection{Outline of the proof}
We choose a nontrivial normal subgroup $W$ inside a proposed target
$M\triangleleft U$ and test the action of $U/M$ on sections of $W$.
The key point is to retain $W$ when a second target is imposed.
Sections~\ref{sec:construction}--\ref{sec:24} establish this property
and define the characteristic subgroup. The index-three argument
uses quadratic pairs \cite{Chermak,Ho}. It lifts three character
lines to actual commuting elements and works with the last nonzero
commutator layer. There is no bound on the nilpotency class.

One reason to keep track of the actual commutator layers is that
quadratic action need not pass to a central element. In a related
module problem, let $R$ be a finite $p$-group with a faithful
$\mathbb F_p R$-module $A$. Suppose that $1\ne E\le R$ is elementary
abelian, weakly closed in $C_R(E)$ with respect to $R$, and satisfies
$[A,E,E]=0$. Green and Lynd \cite{GreenLynd} constructed an example
of order $3^{49}$ where no element of order three in $Z(R)$ acts
quadratically. A recent preprint of Duan and An
\cite[Theorem~1.3]{DA} proves the central conclusion for odd $p$
when $R$ has class at most $p+2$. Our use of quadratic pairs does
not require this implication.

In Section~\ref{sec:failure} a failure of transfer gives a linear
form whose domain can be enlarged through normalizers. In a minimal
counterexample this produces a normal $3$-subgroup $O=O_3(G)$ and a
unique maximal overgroup of $S$. An auxiliary chain is then allowed
to depend on $O$. Its endpoint $U$ still satisfies
$D_{\mathrm f}(U)=D_{\mathrm f}(S)$. We use the classification of
maximal overgroups by Baumeister, Burness, Guralnick and Tong-Viet
\cite{BBGT}, and the result on self-normalizing Sylow subgroups
in \cite{GMN}, to obtain the list in Theorem~\ref{shortlist}.
Two other local hypotheses lead to related classification questions.
Guralnick, Navarro and Tiep \cite{GNT} restrict the composition
factors when the Sylow normalizer has odd order. Guralnick, Tong-Viet
and Tracey \cite{GTT} obtain uniqueness of a maximal overgroup
from weak subnormality. Here the failure of extension of a linear
form will give uniqueness directly.

The distinction between $S/O$ and its subgroup $P=U/O$ is important.
In the defining characteristic cases the critical chief factor $V$
has dimension $|S/O|$. On the other hand, failure of a further step
from $U$ to $O$ gives a \emph{single} element $x$ of order three in
$P$ for which
\[
  \sum_D \operatorname{rank}\bigl((x-1)^2|_D\bigr)\le\log_3|P|.
\]
Here we count the absolutely simple constituents of the chief factors
of a characteristic subgroup $Q(O)$ with multiplicity. In the cases
of Lemma~\ref{Fpair}, commutation embeds the scalar extension of $V$
in $\operatorname{Hom}_K(D,E)$ for two such constituents and
$K=\Phi(G/O)$. This forces the two modules together to be large,
while the sum of their ranks is small.

To compare these bounds we use standard modular representation theory
\cite{AlperinRep} and the structure and representations of groups of
Lie type \cite{LubeckSmall,MalleTesterman,Steinberg,WilsonFSG}.
The passage from projective to linear representations depends on
the Schur multipliers, as recorded for the groups we need in
\cite{BreuerFrob}. For the groups over the field of eight elements,
the argument uses connected centralizers and the Lang--Steinberg
theorem \cite{Cotner,GeckMalle}, together with Schulte's analysis of
field and graph automorphisms \cite{Schulte,Schulte16}.

The group $J_3$ and the two covers arising over the field of nine
elements require separate calculations. The $3$-local structure
of $J_3$ is described in \cite{MOJ3}. For $R\in\Syl_3(J_3)$,
the two proper nontrivial strongly closed subgroups $Z(R)$ and
$\Omega_1(R)$ feature in Aseeri and Kaspczyk's example
\cite[Example~1.4]{Aseeri}. Section~\ref{sec:51} uses the action on
the successive layers associated with $Z(R)$ to exclude $J_3$.

For the small Ree groups, the action on the Ree unital
\cite{DeSmet} supplies the regular module. Subfield subgroups,
involutions and centralizer orders \cite{ArumugamRee,LeemansRee}
then give the rank estimates. For the unitary groups we use
tensor product decompositions for $\mathrm{SL}_3$ in characteristic
three \cite{BowmanSL3}. Over the prime field a single rank estimate
is insufficient. The last descent rule keeps track of the subgroup
generated by all elements of low rank. Section~\ref{sec:62} assembles
the exclusions.

\subsection{Methodology}\label{methodology}
The problem was approached by structural reduction, with the
requirement that the same characteristic subgroup work for every
ambient group. The authors specified the problem, the uniformity
condition and the use of reduction in place of a search by group
order. Codex contributed to the development of the descent rules,
the proposed proofs of the local and almost simple reductions, and
the case analyses. It drafted and revised the English text, searched
the literature, compared bibliographic records and generated and
ran the three verification programs. These checks used ordinary
mathematical arguments and exact finite-field arithmetic. No formal
proof assistant was used.

\smallskip\noindent\textit{AI declaration.}
We used OpenAI Codex (GPT-6.3) to revise the exposition, check steps in the proofs and bibliographic references, and run computations on Brace and finite groups. We also used Codex to prepare the journal version. We take full responsibility for the manuscript, including its mathematical arguments.

\smallskip\noindent\textit{Code and data.}
The supplementary files \texttt{q9cert.js}, \texttt{j3verify.js} and
\texttt{q9rank.js} implement the finite calculations in
Sections~\ref{sec:48}, \ref{sec:51} and~\ref{sec:54}, respectively.
They require only Node.js and can be run independently. The first
computes spaces of bilinear maps, the second implements two recursions
and arithmetic with specified character values, and the third checks
two ideal containments. The inputs and tests are described where
they enter the proofs. The character data and structural information
are taken from \cite{CTblLib,Atlas,AtlasRep}. Section~\ref{sec:51}
includes separate commands for checking the character inputs in
GAP \cite{GAP}. The three programs verify only the indicated finite
calculations.

\tableofcontents

\section{The characteristic subgroup}\label{sec:construction}

All groups considered below are finite unless an algebraic group or a
coefficient group is explicitly specified. We write $\F=\mathbb F_3$,
$x^g=g^{-1}xg$ and $[x,y]=x^{-1}y^{-1}xy$. Longer commutators are
left-normed. Thus $[A,{}_0B]=A$ and $[A,{}_{i+1}B]=[[A,{}_iB],B]$.
We use right actions for conjugation and the corresponding left actions
on linear forms. We also use column vectors when writing matrices.
A section of a group $W$ is a quotient $W_1/W_0$ with
$W_0\trianglelefteq W_1\le W$. Invariance of a section refers to both
terms. For an operator $x$ we write $\Delta_x=x-1$ and call its action
quadratic if $\Delta_x^2=0$, allowing trivial action.

\subsection{The norm and the descent rules}\label{sec:1}
For a $3$-group $P$ put $\norm_P=\sum_{g\in P}g\in\F[P]$. If
$P=\langle x\rangle$ has order three, then $\norm_P=\Delta_x^2$.
The following elementary observation will let us compare steps having
different targets.

\begin{lem}\label{regular}
If $V$ is an $\F[P]$-module and $V\norm_P\ne0$, then $V$ contains
a regular submodule. In particular, for $Q\le P$ it contains
$[P:Q]$ independent copies of the regular $Q$-module on restriction.
For $1\ne x\in P$ of order $r$ we have
\[
 \operatorname{rank}(\Delta_x^2|_V)\ge (r-2)|P|/r\ge |P|/3 .
\]
If the cube of the augmentation ideal of $\F[Q]$ annihilates $V$, then
$|Q|\le3$.
\end{lem}
\begin{proof}
Choose $v$ with $v\norm_P\ne0$. Any nonzero kernel of the map
$\F[P]\to V$ sending $1$ to $v$ would have a nonzero $P$-fixed vector.
The fixed space in the domain is spanned by $\norm_P$. This proves
injectivity. Restriction splits the regular basis into cosets, and each
$r$-cycle gives one unipotent block of size $r$. Finally if $|Q|\ge9$,
choose $c\in Z(Q)$ of order three and $b\in Q\setminus\langle c\rangle$.
The element $(c-1)^2(b-1)$ is nonzero, since the two cosets in its
support are disjoint.
\end{proof}

For a $3$-group $R$ set
\[
 Q(R)=\langle y\in R\mid [R,y,y]=1\rangle .
\]
This is the product of all abelian normal subgroups of $R$. Indeed,
$[R,y,y]=1$ says that $y$ commutes with each of its conjugates.
Conjugating these relations shows that $\langle y^R\rangle$ is abelian.

We specify when a proper normal subgroup $M$ of $U$ is an admissible
next term, written $U\to M$. Write $P=U/M$ and require a
\emph{witness} $1\ne W\triangleleft U$ contained in $M$. In every
rule we require
\begin{equation}\label{generation}
 W=\langle y\in W\mid [M,y,y]=1\rangle .
\end{equation}
A \emph{norm section} for this step means a $U$-invariant elementary
abelian section $V$ of $W$ on which $M$ acts trivially and
$V\norm_P\ne0$. Any one of the following rules suffices.

\begin{description}
\item[(A)] $W$ is abelian and has a norm section.
\item[(A$^+$)] $W$ has a norm section and is generated by elements $y$
with $[U,y,y]=1$.
\item[(B)] $W$ is nonabelian, $[W,M]\le Z(W)$, and there is a norm
section $W_1/W_0$ with $Z(W)\le W_0$, both terms characteristic in $W$,
which is simple as an $\Aut(W)$-module.
\item[(C)] There is a norm section $V$. When $|P|=3$ we require
$\operatorname{rank}(\norm_P|_V)\ge2$.
\item[(D)] $|P|=3$, $W$ is nonabelian and $W'\le Z(M)$. There is a norm
section $V=Y/Y_0$ with $Z(W)\le Y_0$ such that for every chain
$1=W_0<\cdots<W_m=W$ of characteristic subgroups of $W$, the norm
is nonzero on some $V_i/V_{i-1}$, where $V_i=(Y\cap W_i)Y_0/Y_0$.
\item[(E)] $|P|=3$. There are subgroups
$\operatorname{Inn}(W)\le J\triangleleft\widehat X\le\Aut(W)$
with $J$ a $3$-group. Put $X=\widehat X/J$ and choose
$\langle a\rangle\in\Syl_3(X)$ of order three with inverse image
$\widehat P$ in $\widehat X$. The action of $U$ on $W$ has image in
$\widehat P$ and induces an isomorphism $U/M\to\langle a\rangle$.
There is an $\widehat X$-invariant elementary abelian section $F=Y/Y_0$
of $W$ with $[Y,J]\le Y_0$, simple as an $X$-module, and
$(a-1)^2F\ne0$.
\item[(F$^+$)] For every integer $b\ge1$ define
\[
 \mathcal P_b(U,M,W)=
 \langle yM\mid y\in U,\ \exists L\le W,\ [W:L]\le3^b,\
                                      [L,y,y]=1\rangle .
\]
Require $|\mathcal P_b(U,M,W)|<3^b$ for each $b$.
\end{description}

In (A) and (B) every element of $W$ satisfies the condition on
generators in \eqref{generation}. In (B) the three subgroups lemma gives
$[W',M]=1$. All the data in (E) belong to the automorphism group of
$W$ and its action, so this rule also makes sense before an overgroup
of $U$ is given.

\subsection{The index test}\label{sec:59}
Write $[U:M]=3^d$. In (F$^+$) it suffices to check $1\le b\le d$.
We will often apply the following sufficient condition, called (F).
For $x\in U\setminus M$ and any $L\le W$ require
\begin{equation}\label{rank9rule}
 [L,x,x]=1\quad\Longrightarrow\quad [W:L]\ge 3^{d+1}.
\end{equation}
Then $\mathcal P_b=1$ for $b\le d$. No normality or $x$-invariance of
$L$ is assumed. If $1=W_0<\cdots<W_m=W$ is an $x$-invariant series
with elementary abelian factors, the image of $L\cap W_i$ in
$W_i/W_{i-1}$ lies in the kernel of $\Delta_x^2$ whenever
$[L,x,x]=1$. Multiplying the indices gives
\begin{equation}\label{rank9total}
 \log_3[W:L]\ \ge\
 \sum_{i=1}^m\operatorname{rank}(\Delta_x^2|_{W_i/W_{i-1}}).
\end{equation}
This inequality permits us to add contributions from distinct factors
for one fixed element $x$.

Each rule gives
\begin{equation}\label{common}
 W\le Q(M),\qquad [W,x,x]\ne1\quad(x\in U\setminus M).
\end{equation}
For (F$^+$) use $b=1$ and for the other rules use Lemma~\ref{regular}.
In particular
\begin{equation}\label{alwaysinside}
 Q(U)\le M,\qquad Q(U)\le Q(M),
\end{equation}
since a generator of $Q(U)$ outside $M$ would contradict
\eqref{common}. All rules satisfy the weak bound $|\mathcal P_b|\le3^b$.
Indeed for $b\ge d$ this is immediate. For $b<d$ and a norm section,
an element outside $M$ has second difference of rank at least
$3^{d-1}\ge d$ there. Applying the argument of \eqref{rank9total}
to that section gives $\mathcal P_b=1$.

\subsection{The rank-one intersection}\label{sec:2}
Two steps with the same initial group must admit a common continuation.
The delicate case occurs when both quotients have order three and each
norm has rank one.

\begin{lem}\label{rankone}
Let $W$ be a $3$-group of class at most two and let $x$ be an
automorphism of $3$-power order preserving a subgroup $L$ of index
three. Suppose that $[W,x,x]$ centralizes $L$ and is fixed pointwise
by $x$. For $d=[w,x,x]\notin Z(W)$ put
$D_d=\langle d^\alpha\mid\alpha\in\Aut(W)\rangle$.
If $D_d\nleq L$, then $[D_d,x,x]\le Z(W)$.
\end{lem}
\begin{proof}
We have $C_W(d)=L$ and $|[d,W]|=3$, since commutators are central.
Choose $v=d^\alpha\notin L$. Then
$[d,W]=[v,W]=\langle[d,v]\rangle=:Z_*$.
The automorphism $x$ fixes $d$ and thus preserves $Z_*$. It fixes
$Z_*$ pointwise by coprimality. Put
$P_*=\{e\in W\mid [e,W]\le Z_*\}$. This $x$-invariant subgroup contains
$v$. Write $W/Z(W)$ additively and set $\delta=x-1$, so $\delta^3=0$.
The commutator pairing $\beta$ on $P_*/Z(W)$ and $W/Z(W)$ takes
values in $Z_*$. The adjoint of $x$ is $x^{-1}$, and
$(x^{-1}-1)^2=x^{-2}\delta^2=\delta^2$. Thus, for $e\in P_*$,
\[
 \beta(\delta^2 e,e)=\beta(e,\delta^2 e)=-\beta(\delta^2 e,e)=0.
\]
If $e\notin L$, then $[e,x,x]$ centralizes both $e$ and $L$ and hence
lies in $Z(W)$. For $e\in L\cap P_*$ apply the preceding assertion
to $ev$ and $v$ and use the additivity of $\delta^2$.

For a conjugate $e=d^\alpha$ outside $P_*$, the subgroups
$[e^{x^i},W]$ all have order three and all differ from $Z_*$.
Consequently $[e^{x^i},v]\in[e^{x^i},W]\cap Z_*=1$.
Again $[e,x,x]$ centralizes both $v$ and $L$. Thus $\delta^2$ kills
the images of all the generators of $D_d$.
\end{proof}

\begin{lem}\label{pair}
Suppose $U\to M$ and $U\to N$ have witnesses $W$ and $B$,
respectively, by rules (A)--(D), including (A$^+$).
Then $W\le N$ and $B\le M$.
\end{lem}
\begin{proof}
Suppose $B\nleq M$. By \eqref{generation} there exists
$x\in B\setminus M$ with $[N,x,x]=1$. Thus $W\nleq N$ by
\eqref{common}. Choose $y\in W\setminus N$ with $[M,y,y]=1$.
Neither step uses (A$^+$), by \eqref{alwaysinside}. Write
$[U:M]=3^a$ and $[U:N]=3^b$. On the norm section $V=W_1/W_0$ for $W$,
the image of $W_1\cap N$ has codimension at most $b$ and is killed
by $\Delta_x^2$. Lemma~\ref{regular} gives
\[
 b\ge\operatorname{rank}(\Delta_x^2|_V)\ge3^{a-1},\qquad
 a\ge3^{b-1},
\]
where the second inequality follows by symmetry. As $3^{j-1}>j$
for $j\ge2$, we get $a=b=1$ and both ranks are one. This excludes
(C). If $B$ were abelian, $[W,x]\le B$ would give $[W,x,x]=1$.
The same argument excludes abelian $W$.

Both steps now use (B) or (D). With $L=W\cap N$ we have
$[W:L]=3$, $[L,x,x]=1$ and $[W,x,x]\le B'\le Z(N)$.
In particular $x$ centralizes $[W,x,x]$.
In case (D) choose a maximal characteristic series of $W$ through
$Z(W)$. Some term $W_i$ contains $w\in Y\cap W_i$ with
$d=[w,x,x]\notin W_{i-1}$. Indeed, the norm is nonzero on the
corresponding induced factor of $Y/Y_0$, and $Z(W)\le Y_0$ implies
$Z(W)\le W_{i-1}$. Thus $W_i/W_{i-1}$ is a simple
$\Aut(W)$-module. In case (B) take the given simple section with
the same notation and use Lemma~\ref{regular} to choose $w$.

The images of the automorphic conjugates of $d$ span this section.
If $D_d\le L$, then $[D_d,x,x]=1$. Otherwise Lemma~\ref{rankone}
gives $[D_d,x,x]\le Z(W)$. Either conclusion forces $\Delta_x^2$
to vanish on the section, contrary to the choice of $w$.
\end{proof}

\section{Descent at index three}\label{sec:indexthree}

We prove the following local result using only rules (A), (B) and (C).
For a group acting on an abelian $3$-group, a simple factor means a
factor in a composition series invariant under the acting group.
If $a$ has order three, we call its action on an $\F$-space
\emph{quadratic} when $(a-1)^2=0$. This includes the trivial action.

\begin{thm}\label{allindexthree}
Let $M\triangleleft T$, where $T$ is a $3$-group, $[T:M]=3$ and
$C_T(M)=Z(M)$. Identify $P=T/M$ with its image in
$\operatorname{Out}(M)$ and suppose that
$P\in\Syl_3(X)$ for some $X\le\operatorname{Out}(M)$.
If a generator $a$ of $P$ acts nonquadratically on a simple
$X$-factor of $\gamma_h(M)/\gamma_{h+1}(M)$ for some $h\ge1$,
then $T\to M$. In particular, this holds if $M/\Phi(M)$ has a
nonquadratic simple $X$-factor.
\end{thm}

The norm of $P$ is $(a-1)^2$. In particular, a single Jordan block
of length three gives a nonzero norm of rank one. This rank suffices
in (A) but falls short of the bound in (C). We shall work at the
last term of the lower central series of $M$ whose successive quotient
has a nonquadratic simple factor. If (A) and (B) fail, a quaternion
group singles out three vectors in that quotient. After lifting them to
commuting elements of $M$, we use the rank bound in (C) to show that
a certain commutator subgroup is abelian. Rule (A) then applies to its
sections.

\subsection{The quaternion action}\label{sec:9}

Write
\[
 H_0=\mathrm{SL}_2(3)=Q\rtimes\langle \alpha\rangle ,
 \qquad Q\simeq Q_8,\qquad |\alpha|=3,
\]
and let $N=\F^2$ be the natural module. We use column vectors for
linear operators. When an action is written on the right, $v\mapsto v^g$
is the operator attached to $g$, so the order of multiplication is
reversed on passing to operators. One can equivalently identify a group
with its opposite by inversion. In particular, a change of generator of
$P$ does not affect quadraticity or the norm.

On $N$ we may use the quaternion matrices
\[
 I=\begin{pmatrix}0&1\\-1&0\end{pmatrix},\qquad
 J=\begin{pmatrix}1&1\\1&-1\end{pmatrix},\qquad IJ .
\]
They anticommute in pairs and have square $-1$. Together with the
identity they span $\operatorname{End}_{\F}(N)$, so $N|_Q$ is absolutely
irreducible. The four linear characters of $Q$ and $N|_Q$ exhaust the
simple $\F Q$-modules, by Maschke's theorem and $4+2^2=8$.
The central involution $z$ of $Q$ acts as $-1$ on $N$.
For any $Q$-module, superscripts $+$ and $-$ denote the two
eigenspaces of $z$, and superscripts $0$ and $\chi$ denote the
isotypic components for the trivial character and for a specified
nontrivial linear character $\chi$, respectively.

Under conjugation on $\operatorname{End}_{\F}(N)$ we have
\[
 N^*\otimes N=\F\,1\oplus R_0,\qquad
 R_0=\langle I,J,IJ\rangle_{\F}.
\]
The three indicated lines afford the three nontrivial linear
characters of $Q$. They are permuted cyclically by $\alpha$, so $R_0$
is simple for $H_0$. We denote by $I_1,I_2,I_3$ generators of these
lines chosen in cyclic order, with signs such that
\[
 A I_i A^{-1}=I_{i+1},\qquad I_1 I_2=I_3 ,
\]
where $A$ is the operator of $\alpha$ on $N$ and indices are read
modulo three. Indeed one may start with any one of the six quaternion
matrices of order four and take its orbit, then reverse all three
signs if necessary. Write $\chi_i$ for the character on $\F I_i$.
We use the alternating determinant form $\epsilon$ on $N$. In
particular
\[
 \epsilon(I_i x,y)=-\epsilon(x,I_i y),\qquad
 \operatorname{Hom}_Q(N\otimes N,\F)=\F\epsilon .
\]

If $\alpha$ acts quadratically on an $H_0$-module $U$, none of the
$\chi_i$ occurs in $U|_Q$. Otherwise the orbit sum of any nonzero
vector in a $\chi_i$-space would have three nonzero components in
distinct isotypic spaces. On $U^-$ we have a canonical evaluation
isomorphism
\[
 N\otimes E \simeq U^-,\qquad E=\operatorname{Hom}_Q(N,U^-),
\]
where $H_0$ acts on $E$ through $H_0/Q$. In this notation quadraticity
forces $\alpha$ to act trivially on $E$. Indeed, if it acts
nontrivially, choose length-two Jordan chains $x,x'$ and $u,u'$ in
$N$ and $E$, respectively. Then $(\alpha-1)^2$ sends $x\otimes u$ to
$2x'\otimes u'\ne0$. Thus $U^-$ is a direct sum of natural
$H_0$-modules. The action on $U^0$ need only be quadratic.

\subsection{A simultaneous choice on two quadratic modules}\label{sec:11}

\begin{lem}\label{even}
Suppose $\langle a\rangle\in\Syl_3(X)$ has order three, and
$\mathcal U$ is a direct sum of simple $\F X$-modules on which $a$
acts quadratically. Suppose a nonquadratic simple $X$-module $F$
is a composition factor of $U_1^*\otimes U_2$ for two summands of
$\mathcal U$. Let $\bar X$ be the image of $X$ on $\mathcal U$ and
$L$ the kernel. Then $3\nmid |L|$ and there is a subgroup
$H_0\simeq\mathrm{SL}_2(3)$ of $\bar X$ containing $\bar a$ such
that $F|_{H_0}$ has $R_0$ as a composition factor.
\end{lem}

\begin{proof}
The action on $F$ factors through $\bar X$. Since a normal
$3$-subgroup acts trivially on a simple module in characteristic
three, $\bar a\notin O_3(\bar X)$. In particular $L$ has order
prime to three. The action of $\bar X$ on $\mathcal U$ is faithful
and quadratic for $\bar a$, and its Sylow $3$-subgroups are cyclic.
By \cite[Lemma 2.6]{Chermak}, for each
$g\notin N_{\bar X}(\langle\bar a\rangle)$ we have
\[
 \langle\bar a,\bar a^g\rangle\simeq
          \mathrm{SL}_2(3)\quad\text{or}\quad \mathrm{SL}_2(5).
\]

Suppose first that $\mathrm{SL}_2(5)$ occurs. In it take the inverse
image $H_0$ of a point stabilizer $A_4$ containing the image of
$\bar a$ in $A_5$. This inverse image is $\mathrm{SL}_2(3)$.
Indeed its Sylow $2$-subgroup is quaternion of order eight, since
$\mathrm{SL}_2(5)$ has a unique involution and the quotient by that
involution is elementary abelian on this Sylow subgroup. An element
of order three cycles the three subgroups of order four.
The central involution of $\mathrm{SL}_2(5)$ is $z$ in $H_0$. On
the positive part of either $U_i$ the action factors through $A_5$,
and the Klein four subgroup acts trivially by Section~\ref{sec:9}.
Simplicity of $A_5$ gives trivial action on this whole part. The
negative part is a sum of natural $H_0$-modules. Thus the restriction
of $U_1^*\otimes U_2$ to $H_0$ is semisimple with possible constituents
$\F,N,R_0$. The first two are quadratic, so $F|_{H_0}$ contains $R_0$.

Suppose henceforth that all the two-generator groups above are
$\mathrm{SL}_2(3)$. Put $Y=\langle\bar a^{\bar X}\rangle$. Sylow
conjugacy in $Y$ gives $Y=\langle\bar a^Y\rangle$. Restriction of
each simple $\bar X$-module to $Y$ is semisimple, since the conjugates
of any simple $Y$-submodule span the module. Choose a nonquadratic
simple constituent $F_0$ of $F|_Y$ occurring in $V_1^*\otimes V_2$,
where $V_i$ is a simple constituent of $U_i|_Y$. Both $V_i$ have
nontrivial action of $\bar a$, since otherwise this tensor product
would be quadratic.

Write $Y_i$ for the image of $Y$ on $V_i$, $a_i$ for the image of
$\bar a$, and $R_i=O_2(Y_i)$. We claim that
\begin{equation}\label{ixthreefitting}
 [R_i,a_i]\ne1,\qquad R_i'\le Z(Y_i).
\end{equation}
First $Y_i$ has no component. In fact, $Y_i$ acts faithfully and
irreducibly on $V_i$ and is generated by the conjugates of the
quadratic subgroup $\langle a_i\rangle$. If a component exists,
we may use the reduction from Hypothesis 1.0 to Hypothesis 1.1 in
the introduction of \cite{Chermak} and then apply
\cite[Theorem A]{Chermak}. This uses the classification of finite
simple groups. With Sylow $3$-subgroups of order three, the only
possible central quotient on that list is $A_5$. For simple groups
of Lie type in characteristic three the unipotent Sylow subgroup
has order at least nine, since $\mathrm{PSL}_2(3)$ is soluble.
The groups $\mathrm{PGU}(n,2)$ with $n\ge5$ contain a diagonal
subgroup of order nine, and $A_n$ with $n\ge6$ contains two disjoint
$3$-cycles. All the groups in part (c) of that theorem have order
divisible by nine. Finally $A_5$ is generated by two conjugate
$3$-cycles, for example $(123)$ and $(345)$. The image of $a_i$
in this quotient is nontrivial because its conjugates generate.
Lifting a generating pair to $\bar a$ and a conjugate in $Y$
contradicts the solubility of every such two-generator group.

Consequently $F^*(Y_i)=F(Y_i)$, the Fitting subgroup. For each odd
prime $s$, $a_i$ centralizes $O_s(Y_i)$. This follows for $s=3$
from faithful irreducibility. For $s\ne3$ any $b\in O_s(Y_i)$
moving $a_i$ would give a noncyclic group
$\langle a_i,a_i^b\rangle$ of odd order. On lifting $b$ to $Y$ this
group would be a noncyclic quotient of $\mathrm{SL}_2(3)$, hence
$\mathrm{SL}_2(3)$ or $A_4$, a contradiction. Here and below, if
$b$ lies in a $3'$-subgroup normalized by $a_i$, the two elements
$a_i,a_i^b$ have the same image modulo that subgroup and hence cannot
generate a cyclic group unless they coincide. If $a_i$ centralized
$R_i$ as well, the self-centralizing property of $F^*(Y_i)$ would
put $a_i$ in $F(Y_i)$, contradicting $O_3(Y_i)=1$.

For an abelian normal $2$-subgroup the same two-generator argument
gives a group with abelian derived group, leaving only $A_4$ in the
noncyclic case. A faithful quadratic action of $A_4$ is impossible
by the argument with the three linear characters of its Klein four
subgroup. Thus $a_i$ centralizes each abelian normal $2$-subgroup
and so does $Y_i$. If $R_i$ has class $c\ge3$, then
$\gamma_{c-1}(R_i)$ is an abelian normal subgroup and hence central,
a contradiction. This proves \eqref{ixthreefitting}.

Put $B_i=O_{3'}(Y_i)$. We next show that $[B_i,a_i]\le R_i$.
For every odd prime dividing $|B_i|$ there is an $a_i$-invariant
Sylow subgroup, since the number of such Sylow subgroups divides
$|B_i|$. The odd-order argument just given shows that $a_i$ fixes
it pointwise. Hence $|B_i:C_{B_i}(a_i)|$ is a power of two.
Extend a Sylow $2$-subgroup of $C_{B_i}(a_i)$ to an $a_i$-invariant
Sylow $2$-subgroup $D$ of $B_i$. To do this, for an invariant
$2$-subgroup $D_0$ which is not yet Sylow, lift an invariant Sylow
$2$-subgroup of $N_{B_i}(D_0)/D_0$ and repeat. We obtain
\[
 |D:C_D(a_i)|=|B_i:C_{B_i}(a_i)|.
\]
These indices count the distinct values of $[b,a_i]$ for $b$ in
$D$ and $B_i$, respectively. All the values therefore belong to
$D$, and the subgroup they generate is normal in $B_i$. It lies
in $O_2(B_i)=R_i$.

Let $Y_{12}$ be the image on $V_1\oplus V_2$. Each projection to
$Y_i$ has $3'$-kernel, so $O_{3'}(Y_{12})$ maps onto both $B_i$.
By \eqref{ixthreefitting} the preimages of the two centralizers of
$a_i$ are proper subgroups of $O_{3'}(Y_{12})$. Their union cannot
cover this group. Choose an element outside the union and lift it to
$g\in Y$. Now $H_0=\langle\bar a,\bar a^g\rangle$ is isomorphic to
$\mathrm{SL}_2(3)$ and its images in both coordinates are noncyclic.
Each image is again $\mathrm{SL}_2(3)$, since $A_4$ was excluded.
The two generators have the same image modulo $R_i$, so the derived
group in each coordinate lies in $R_i$. The central involution lies
in the derived group of that quaternion subgroup and hence in
$R_i'\le Z(Y_i)$. It acts as $-1$ on the irreducible $V_i$.
Both $V_i|_{H_0}$ are thus sums of natural modules. As before,
the nonquadratic subquotient $F_0$ contains $R_0$ on restriction to
$H_0$, as required.
\end{proof}

\subsection{Lifting the three character lines}\label{sec:12}

Put $L_h=\gamma_h(M)$, and let $\widehat X$ be the inverse image of
$X$ in $\Aut(M)$. Inner automorphisms act trivially on $L_h/L_{h+1}$.

\begin{lem}\label{lift}
In the setting of Theorem~\ref{allindexthree}, suppose that a simple
factor $F$ of $L_r/L_{r+1}$ satisfies the hypotheses of
Lemma~\ref{even}, with $\mathcal U$ the sum of the simple factors
of all $L_h/L_{h+1}$ for $h>r$. Use the groups $L,H_0,Q$ from
that lemma, with $\alpha=\bar a$. One can choose a $3'$-subgroup
$K\le\widehat X$ and a lift $t\in T$ of $a$ with the following
properties.
\begin{enumerate}
\item The image of $K$ in $X$ is the full inverse image of $Q$.
The map from $K$ onto this image is an isomorphism. Identifying
$L$ with its lift to $K$, we have $K/L=Q$. Conjugation by $t$
on $M$ induces an automorphism $\tau$ normalizing $K$ and $L$.
\item There is an elementary abelian subgroup
$V=\langle w_1,w_2,w_3\rangle\le L_r$ mapping isomorphically
onto a copy of $R_0$ in $L_r/L_{r+1}$, with
\[
 w_i^k=w_i^{\chi_i(k)}\quad(k\in K),\qquad
 w_i^\tau=w_{i+1}.
\]
Here $\chi_i$ denotes also its inflation to $K$.
\item Every $K$-invariant elementary abelian section of $L_{r+1}$
is a direct sum of trivial modules and copies of $N$ inflated
from $Q$.
\end{enumerate}
\end{lem}

\begin{proof}
Let $\widehat K$ be the full inverse image of $Q$ in $\widehat X$.
The subgroup $\operatorname{Inn}(M)$ is a normal Hall $3$-subgroup
of $\widehat K$. Choose a complement $K$ by Schur--Zassenhaus.
Conjugation by any lift of $a$ preserves $\widehat K$ and takes $K$
to another complement. The complements are conjugate by an inner
automorphism of $M$. Adjusting the lift by an element of $M$ gives
the required $t$. The assertion about $L_{r+1}$ follows by intersecting
with the lower central series and refining by the chosen composition
series. Indeed, $K$ acts on the resulting factors through $Q$, and
Section~\ref{sec:9} excludes the $\chi_i$ on each factor.
Restriction to $K$ is semisimple on elementary abelian sections by
coprime action.

Set $E=L_r/L_{r+1}$, and let $H$ be the inverse image of $H_0$ in
$X$. By Lemma~\ref{even}, $E$ has $R_0$ as a simple $H$-factor
inflated from $H_0$. Taking $L$-fixed points on abelian $3$-groups
is exact by averaging, so $E^L$ still has $R_0$ as a factor. The
projector
\[
 |Q|^{-1}\sum_{q\in Q}\chi_1(q)^{-1}q
\]
is defined on $E^L$, as multiplication by $|Q|$ is invertible there.
Its image is nonzero. Choose an element $e_1$ of order three in
that image and take its orbit $e_1,e_2,e_3$ under $\tau$. These
elements are independent since their characters are distinct. They
span an actual copy of $R_0$, with $\tau$ cycling the three vectors.

Let $K_i=\ker\chi_i$. By coprime action, $e_i$ has a lift
$y\in C_{L_r}(K_i)$. Explicitly, for an arbitrary lift $y$ the two
complements $K_i$ and $K_i^y$ in $L_{r+1}\rtimes K_i$ are conjugate
by an element of $L_{r+1}$, which gives the adjustment. For
$k\in K\setminus K_i$ take $w_i=y^{-1}y^k$. It is fixed by $K_i$
and inverted by $k$ since $k^2\in K_i$, and its image is
$-2e_i=e_i$.

This lift with character $\chi_i$ is unique. If $w_i d$ is another
one and $d\in L_h$ with $h\ge r+1$, then $dL_{h+1}$ transforms by
$\chi_i$ since $L_h/L_{h+1}$ is central in $M/L_{h+1}$. Such a
character cannot occur even on an element of higher $3$-power order,
as an appropriate power would give an element of order three.
Induction gives $d=1$. The same argument applied to $w_i^3$ gives
$w_i^3=1$, and uniqueness gives $w_i^\tau=w_{i+1}$.
For $i\ne l$, the commutator $[w_i,w_l]$ lies in
$L_{2r}\le L_{r+1}$. Whenever it lies in $L_h$, its image modulo
$L_{h+1}$ transforms by $\chi_i\chi_l$, since inverting either
argument inverts the commutator up to conjugacy. This character is
the third nontrivial linear character. Induction now gives
$[w_i,w_l]=1$. This proves the assertion about $V$.
\end{proof}

\subsection{Pairings when the norm has rank at most one}\label{sec:19}

We record the linear algebra used below. Let $U$ and $Y$ be
$H_0$-modules whose restrictions to $Q$ have only the trivial module
and $N$ as constituents. Assume that the norm of $\langle\alpha\rangle$
has rank at most one on $U$ and vanishes on $Y$. Write
\[
 U^-=N\otimes E,\qquad Y^-=N\otimes E',
\]
with $\alpha$ acting on the multiplicity spaces by $D$ and $1$,
respectively. For an equivariant pairing
\begin{equation}\label{eightpair}
       R_0\times U\longrightarrow Y
\end{equation}
write $g_i$ for evaluation at $I_i$ in the first variable.
By the $Q$-characters, $g_i$ kills $U^0$. Its restriction to
$U^-$ is $I_i\otimes e_i$ for a linear map $e_i:E\to E'$,
since $\F I_i$ is the entire $\chi_i$-space of
$\operatorname{End}_{\F}(N)$. Equivariance gives
$e_{i+1}D=e_i$. We have
\begin{equation}\label{eightell}
 (D-1)^2=0,\qquad \operatorname{rank}(D-1)\le1,\qquad
 e_1+e_2+e_3=0 .
\end{equation}
In fact a length-three block on $E$ would give two regular summands
in the tensor product with $N$. For the diagonal action on the
tensor product of any module with the regular module, applying the
inverse of the indexing group element on each coordinate removes
the action on the first factor. A length-two block on $E$ contributes
rank one, as follows by applying $(\alpha-1)^2$ to a pair of length-two
chains. This proves the first two assertions, and the last follows
from $1+D+D^2=(D-1)^2$. If the norm also vanishes on $U$, then
$D=1$ and the three $e_i$ coincide.

We shall use one further observation. If $q_i\in N\otimes E'$ satisfy
$I_l q_i=I_i q_l$ for all $i,l$, where the matrices act on the first
factor, then all three $q_i$ vanish. Indeed $q_2=-I_1I_2 q_1$ and
$q_3=-I_1I_3 q_1$. Substituting in $I_3 q_2=I_2 q_3$ gives
$2 I_1I_2I_3 q_1=0$ by anticommutation.

\subsection{The last nonzero commutator with the lifted subgroup}\label{sec:27}

Let $M\triangleleft T$ have index three in the $3$-group $T$.
Suppose a $3'$-group $K\le\Aut(M)$ has a normal subgroup $L$
with $K/L=Q$. Assume that conjugation by some $t\in T\setminus M$
induces an automorphism $\tau$ of $M$ normalizing $K$ and $L$
and inducing the action of $\alpha$ on $Q$. Let
$V=\langle w_1,w_2,w_3\rangle\le M$ be an elementary abelian
subgroup carrying the action from Lemma~\ref{lift}. Thus $V$
identifies with $R_0$ by sending $w_i$ to $I_i$, with $K$ acting
through $Q$ and $\tau$ cycling the three basis elements. Set
\[
 B_1=[V,M],\qquad B_{h+1}=[B_h,M]\quad(h\ge1),\qquad W=VB_1 .
\]
Suppose $V\cap B_1=1$ and $B_1$ has a $K$-invariant series with
elementary abelian factors on which $K$ acts through $Q$ with
constituents only $\F$ and $N$. Set
\[
 M_*=C_M(L),\qquad
 \mathcal L_h=\gamma_h(M_*)/
       \bigl(\gamma_h(M_*)^3\gamma_{h+1}(M_*)\bigr).
\]
We shall distinguish the actual subgroup $V$ from the graded spaces
$\mathcal L_h$. In particular, we do not assume that $M$ normalizes
$V$.

\begin{thm}\label{maxjreduction}
With these hypotheses, suppose that for some $r\ge1$,
\begin{equation}\label{maxjweight}
 V\le\gamma_r(M),\qquad
 \mathcal L_a^{\chi_i}=0\quad(a>r,\ 1\le i\le3).
\end{equation}
Then $T\to M$.
\end{thm}

\begin{proof}
Suppose that $T\to M$ fails. We first reduce the commutator
calculations to $M_*$. The group $L$ fixes $V$ and acts trivially
on each factor of the series of $B_1$. Since $|L|$ is prime to
three, coprime fixed-point lifting up the series shows that $L$
fixes $B_1$ pointwise. Thus $L$ centralizes $W$. As $W$ is the
normal closure of $V$ in $M$, for $w\in W$, $m\in M$ and
$\lambda\in L$ we have
\[
 w^{m^\lambda}=(w^m)^\lambda=w^m .
\]
It follows that $[M,L]\le C_M(W)$. Coprime action gives
$M=M_*[M,L]$, so replacing $M$ by $M_*$ in the definition of
the $B_h$ does not change them. All $B_h$ are normal in $T$
and invariant under $K$ and $\tau$.

The group $Q$ acts on $M_*$, and $\tau^3$ acts there by an inner
automorphism. Indeed, $\tau^3$ is induced by some $m_0\in M$
normalizing $M_*$. For $\lambda\in L$, the elements $m_0^\lambda$
and $m_0$ induce the same automorphism on $M_*$. The coset of
$m_0$ modulo $C_M(M_*)$ in $N_M(M_*)$ is fixed by $L$ and thus
has a representative in $C_M(L)=M_*$. In particular each
$\mathcal L_h$ carries an $H_0$-action.

\proofpart{The last layer and its pairings.}
If $[B_1,V]=1$, normality in $M$ implies that $B_1$ centralizes
every $M$-conjugate of $V$. Then $W$ is abelian and $W/B_1\simeq V$
has nonzero norm, giving (A). Hence we can take $j\ge1$ maximal
with $[B_j,V]\ne1$. Now $B_{j+1}$ centralizes $W$ by the same
normality argument. In particular,
\[
 1\ne R=[B_j,W]\le B_{j+1}\cap Z(W).
\]
For $b\in B_j$, the map $w\mapsto[b,w]$ is a homomorphism
$W\to R$ and satisfies
\begin{equation}\label{maxjmove}
 [b,[w,m]]=[[b,w],m]\qquad(w\in W,\ m\in M).
\end{equation}
Indeed $[b,m]\in C_M(W)$, so $[b,w^m]=[b^m,w^m]=[b,w]^m$.
Since $W$ is generated by conjugates of $V$, it follows that
$R$ has exponent three and is generated by the $M$-conjugates of
$[B_j,V]$. Starting from $[W,M]=B_1$ and iterating
\eqref{maxjmove} gives
\[
 [R,{}_h M]=[B_j,B_h]\quad(h\ge1),\qquad
 [R,{}_{j+1}M]=1,\qquad C=[B_j,B_j]\le Z(M).
\]
Here $[R,{}_h M]$ denotes $h$ successive commutators with $M$.

For $h\ge1$ put $U_h=B_h/(B_h^3B_{h+1})$. The norm on $U_j$
has rank at most one by (C), since $[M,B_j,B_j]=1$. By (A) the
norm vanishes on $R/[R,M]$. Both spaces are $H_0$-modules since
$L$ and the inner automorphisms of $M$ act trivially. The maps
\[
 g_i:U_j\longrightarrow R/[R,M],\qquad
 g_i(b)=[w_i,b]\bmod [R,M]
\]
come from an equivariant pairing as in \eqref{eightpair}, since
$B_{j+1}$ centralizes $V$ and $R$ has exponent three. They vanish
on $U_j^0$. Write $U_j^-=N\otimes E$ and
$(R/[R,M])^-=N\otimes E'$. On these spaces $g_i=I_i\otimes e_i$.
If $D$ is the operator of $\tau$ on $E$, \eqref{eightell} gives
\begin{equation}\label{maxjrow}
 (D-1)^2=0,\qquad \operatorname{rank}(D-1)\le1,\qquad
 e_1+e_2+e_3=0 .
\end{equation}
If $B_j$ is abelian, (A) also gives $D=1$ and $e_1=e_2=e_3$.

\proofpart{Generators of the negative components.}
The group $Q$ fixes $C_{B_1}(z)$ pointwise. Indeed, its induced
action on the factors of the intersected series is trivial, so
coprime fixed-point lifting applies. Also $C_{B_1}(z)$ centralizes
$V$. For $u\in C_{B_1}(z)$ we have $u^{w_i}\in C_{B_1}(z)$.
Applying an element of $Q$ inverting $w_i$ gives
$u^{w_i}=u^{w_i^{-1}}$, whence $[u,w_i]=1$. Similarly,
$C_{M_*}(Q)$ centralizes $V$. For $m$ in this centralizer,
$[w_i,m]\in C_{B_1}(z)$ is fixed by $Q$, so
$[w_i,m]=[w_i^{-1},m]$. Thus $(w_i^m)^2=w_i^2$ and $m$ commutes
with $w_i$.

Set $B_0=W$, $U_0=W/B_1=V$ and use degree $h$ for $U_h$.
Induction with the three-subgroup lemma gives
$[B_h,\gamma_s(M)]\le B_{h+s}$. Consequently commutation defines
bilinear maps
\[
 U_h\times\mathcal L_s\longrightarrow U_{h+s}.
\]
Indeed the maps are additive modulo the next term on either side,
and then factor through the quotients by cubes. The Hall--Witt
identity modulo the next term gives the Jacobi identity for these
brackets with two inputs from $\mathcal L=\bigoplus_{s\ge1}\mathcal L_s$.
The trivial component of $\mathcal L_s$ lifts to $C_{M_*}(Q)$ by
coprime action. Thus $[V,\mathcal L_s^0]=0$. Since the $U_h$ for
$h>0$ have no $\chi_i$-components, we obtain, with
$P_a=[V,\mathcal L_a]^+$,
\begin{equation}\label{ixthreegenerators}
 \begin{aligned}
 P_a&=\sum_i[w_i,\mathcal L_a^{\chi_i}],\\
 U_h^-&=[V,\mathcal L_h^-]+
       \sum_{\substack{a+b=h\\a,b\ge1}}[P_a,\mathcal L_b^-]
             \qquad(h\ge1).
 \end{aligned}
\end{equation}

To prove the second equality, denote the sum of its right sides over
all degrees by $J^-$. We have $[P_a,\mathcal L_s^{\chi_i}]=0$
by characters, and $[P_a,\mathcal L_s^0]\le P_{a+s}$ by Jacobi.
The same identity then gives $[J^-,\mathcal L^+]\le J^-$.
For $x\otimes u\in J^-$ and $y\otimes v,z_1\otimes w\in\mathcal L^-$
in homogeneous components, the difference
\[
 [[x\otimes u,y\otimes v],z_1\otimes w]
 -
 [[x\otimes u,z_1\otimes w],y\otimes v]
\]
belongs to $J^-$, again by Jacobi. Modulo $J^-$ the two terms have
the forms
\[
 \epsilon(x,y)z_1\otimes c,\qquad
 \epsilon(x,z_1)y\otimes c',
\]
respectively, with $c,c'$ depending only on the multiplicity
coordinates. In fact the first bracket in each term lands in a
trivial isotypic component, and the second uses
$\operatorname{End}_Q(N)=\F$. Take $x=z_1$ independent of $y$
to get $c=0$, and similarly $c'=0$. It follows that
\[
 J^-+\sum_a P_a+[J^-,\mathcal L^-]
\]
is closed under bracketing with $\mathcal L$. For the bracket of
$[J^-,\mathcal L^-]$ with $\mathcal L^+$ this follows by Jacobi.
The displayed space contains $[V,\mathcal L_1]$ and therefore all
positive degrees $U_h$, by the definition of the $B_h$.
This proves \eqref{ixthreegenerators}.

\proofpart{The commutator form on $U_j$.}
We prove that $B_j$ is abelian. Since $B_{j+1}$ centralizes $W$
and $C$ is central of exponent dividing three, commutation induces
an alternating pairing $U_j\times U_j\to C$. The component $U_j^0$
is in its radical. Indeed, elements there lift to $C_{B_j}(z)$.
These lifts centralize $V$, and then centralize $W$ by
\eqref{maxjmove}. On $U_j^-$ the pairing has the form
\[
 [x\otimes u,y\otimes v]=\epsilon(x,y)H(u,v)
\]
for a symmetric bilinear map $H:E\times E\to C^0$. Here $z$ fixes
the values and the only positive constituent of $C$ is the trivial
one.

Write $\mathcal L_j^-=N\otimes E_0$ and introduce linear maps
$\delta_i:E_0\to E$ by
\[
 [w_i,y\otimes d]=I_i y\otimes \delta_i d .
\]
We claim that
\begin{equation}\label{ixthreerowsum}
 H(u,(\delta_1+\delta_2+\delta_3)d)=0 .
\end{equation}
We may apply any sequence of commutators of total weight $j$ to
the values of $g_i$ in $R/[R,M]$, taking the result in $C$.
Indeed, putting $\mathcal R_0=R$ and
$\mathcal R_s=[R,{}_s M]$ for $s\ge1$, we have
$[\mathcal R_s,\gamma_d(M)]\le\mathcal R_{s+d}$ and
$\mathcal R_{j+1}=1$.
The bracket of $(R/[R,M])^-$ with $\mathcal L_j^-$ also has the
form $\epsilon$ times a multiplicity pairing, say $H'$. Applying
\eqref{maxjmove} to $b=x\otimes u$ and $n=y\otimes d$ on the
relevant layers gives
\[
 \epsilon(x,I_i y)H(u,\delta_i d)
       =-\epsilon(I_i x,y)H'(e_i u,d).
\]
For each $i$ choose $x,y$ with
$\epsilon(x,I_i y)=-\epsilon(I_i x,y)\ne0$. Cancelling this
scalar and summing over $i$ proves \eqref{ixthreerowsum} by
\eqref{maxjrow}.

The terms $[P_a,\mathcal L_{j-a}^-]$ in \eqref{ixthreegenerators}
also lie in the radical. To see this, fix
$c\in\mathcal L_a^{\chi_k}$ and take successive brackets with
$c$ and $n=y\otimes d\in\mathcal L_{j-a}^-$ on $R/[R,M]$.
On the negative part the first bracket has matrix $I_k$ on $N$
and the second uses $\epsilon$. For $i\ne k$,
$[w_i,c]=0$ in $U_a$, so applying \eqref{maxjmove} twice shows
that the composite vanishes on $I_i x\otimes e_i u$ for all $x,u,y,d$.
Since $I_k I_i$ is invertible, the multiplicity pairing vanishes on
$e_i u$ for every $u$. By $\sum_i e_i=0$ it vanishes also on
$e_k u$. Applying \eqref{maxjmove} in reverse gives
$[b,[[w_k,c],n]]=0$ in $C$ for all $b\in U_j^-$, as asserted.

Put $H_{il}(d,f)=H(\delta_i d,\delta_l f)$. For $m\in\gamma_j(M_*)$ we
have $[V,m]\le B_j$ and $[B_j,V]\le Z(W)$. Expanding
$m^{w_iw_l}=m^{w_lw_i}$ thus gives
\[
 [w_i,m,w_l]\equiv [w_l,m,w_i]\pmod{C}.
\]
Taking a further commutator with $n\in\gamma_j(M_*)$ removes the
central error. By \eqref{maxjmove} the result is
$[[w_i,m],[w_l,n]]=[[w_l,m],[w_i,n]]$. On negative components
this is
\[
 \epsilon(I_i x,I_l y)H_{il}(d,f)
       =\epsilon(I_l x,I_i y)H_{li}(d,f).
\]
For $i\ne l$ the two scalar forms are negatives of one another by
anticommutation. Hence $H_{il}=-H_{li}$. Every row of the matrix
$(H_{il})$ sums to zero by \eqref{ixthreerowsum}. At $d=f$ all
off-diagonal entries vanish by symmetry of $H$, so $H_{ii}(d,d)=0$.
Polarization gives $H_{ii}=0$. We conclude that
\[
 H_{12}=H_{23}=H_{31}=A_0,\qquad A_0(d,f)=-A_0(f,d).
\]

Suppose $A_0\ne0$. Write $E_{\mathrm{red}}=E_0/\operatorname{rad}A_0$,
where the radical is the common radical for all scalar coordinates
of the form. Then $\dim E_{\mathrm{red}}\ge2$. Consider the map
$\F^3\otimes E_0\to E$ taking the $i$th coordinate tensored with
$d$ to $\delta_i d$. It is surjective modulo $\operatorname{rad}H$ by
\eqref{ixthreegenerators} and the radical calculation above. The
pullback of $H$ is the tensor product of $A_0$ with the matrix
\[
 \begin{pmatrix}0&1&-1\\-1&0&1\\1&-1&0\end{pmatrix}.
\]
The latter has radical the constant vectors. Equivalently, a triple
$(d_1,d_2,d_3)$ is in the pullback radical precisely when all its
differences lie in $\operatorname{rad}A_0$. By equivariance of
$[w_i,y\otimes d]$ the map intertwines the action of $\tau$ on
$E$ with the simultaneous cyclic permutation of the coordinates
and action on $E_0$. The radicals are invariant, so we have an
isomorphism of $\langle\tau\rangle$-modules
\[
 E/\operatorname{rad}H\simeq
     \bigl(\F^3/\langle(1,1,1)\rangle\bigr)\otimes E_{\mathrm{red}}.
\]
The first factor is a length-two Jordan block. If the second has
any block of length at least two, $(\tau-1)^2$ is nonzero on the
tensor product. Otherwise $\tau-1$ has rank at least two there.
Either conclusion contradicts \eqref{maxjrow}. Thus $A_0=0$,
and \eqref{ixthreegenerators} gives $H=0$ and $C=1$.

\proofpart{Brackets with a single input of degree $j$.}
We now have $[R,{}_j M]=1$ and $e_1=e_2=e_3=e$, say. We claim
\begin{equation}\label{maxjdirect}
 g_l([V,\mathcal L_j])=0\qquad(1\le l\le3).
\end{equation}
Indeed, for fixed $n\in\mathcal L_j$ let $q_i$ be the image of
the negative part of $[w_i,n]$ under $1\otimes e$. The symmetry of
$[w_i,m,w_l]$ established above now holds exactly for a lift $m$
of $n$. It gives $I_l q_i=I_i q_l$. The observation at the end of
Section~\ref{sec:19} gives $q_i=0$ and proves \eqref{maxjdirect}.
If $j=1$, \eqref{ixthreegenerators} now gives $g_l=0$ for every
$l$, hence $R=[R,M]$, impossible for $R\ne1$ in a nilpotent group.
We may suppose $j\ge2$.

\proofpart{Restriction to the centralizer of $z$.}
Set $D_+=C_{M_*}(z)$ and $D_a=D_+\cap\gamma_a(M_*)$. For every
$Q,\tau$-invariant subspace $X_-\le\Omega_1(B_j)^-$ we prove
\begin{equation}\label{maxjnegative}
 [X_-,M_*]^-=[X_-,D_+] .
\end{equation}
Here $B_j$ is abelian, and we use additive notation on its subgroup
of elements killed by three. The right side is the span $Y$ of all
$x^d-x$ for $x\in X_-$ and $d\in D_+$. It is contained in the
left side since each $d$ commutes with $z$ in its action. Also
$Y$ is $D_+$-invariant, since $(x^d-x)^e=(x^{de}-x)-(x^e-x)$
for $d,e\in D_+$.

Let $\mathfrak a$ be the augmentation ideal of $\F[M_*]$. The
spaces $H_s=[X_-,{}_s M_*]=X_-\mathfrak a^s$ for $s\ge1$ are
invariant under $M_*,Q,\tau$. We show that
\[
 H_s^-\le (Y\cap H_s)+H_{s+1}^- .
\]
The quotient $H_s/H_{s+1}$ is spanned by iterated brackets starting
with $X_-$ and followed by homogeneous elements of $\mathcal L$
of total degree $s$. One can already span it using $s$ inputs of
degree one. More generally an input of degree $d$ is well defined
in such an expression because $m-1\in\mathfrak a^d$ for
$m\in\gamma_d(M_*)$, and replacing it by a cube contributes zero
modulo $\mathfrak a^{d+1}$. Interchanging two adjacent inputs
changes the expression by one with their Lie bracket in place of
the two inputs, of the same total degree and shorter length.
Indeed $(m-1)(n-1)-(n-1)(m-1)=nm([m,n]-1)$ in the group algebra.

Take inputs homogeneous also for $z$. We prove by induction on
their number that every expression of negative sign lies in the
image of $Y\cap H_s$. If all inputs are positive, lift them by
coprime action to the corresponding $D_d$. The assertion follows
from the $D_+$-invariance of $Y$. In any other expression of negative
sign there are at least two negative inputs, since we start in $X_-$.
By induction the inputs may be reordered freely modulo the image
of $Y\cap H_s$. Put two negative inputs first. Write the starting
vector and these two inputs as
$x\otimes u,y\otimes v,z_1\otimes w$, respectively. Keep the
remaining inputs and $u,v,w$ fixed. The first bracket has values
in a trivial isotypic component, since each $H_d/H_{d+1}$ has
only trivial and natural constituents. After interchanging the two
inputs we therefore obtain
\[
 \epsilon(x,y)f(z_1)=\epsilon(x,z_1)f'(y)
\]
in the quotient by the image of $Y\cap H_s$, for linear maps
$f,f'$. Taking $x=z_1\ne0$ and $y$ independent of $z_1$ gives
$f(z_1)=0$. This proves the inductive assertion. Descending from
the last nonzero $H_s$ gives \eqref{maxjnegative}.

It follows that
\[
 X_-/(X_-\cap [X_-,D_+])\simeq
       (X_-+[X_-,M_*])/[X_-,M_*] .
\]
The section on the right is $T$-invariant and $M$ acts trivially
on it, since $M=M_*[M,L]$ and $[M,L]$ centralizes $W$.
Its norm vanishes by (A) applied to $B_j$. Thus $\tau$ is
quadratic on the space on the left.

\proofpart{Eliminating the remaining terms.}
Fix $a+b=j$ with $a,b\ge1$. If $a>r$, then $P_a=0$ by
\eqref{maxjweight}. Suppose $a\le r$ and put
\[
 X_a=\langle [v,[w,n]]\mid v,w\in V,\ n\in\gamma_b(M_*)\rangle .
\]
Since $[w,n]\in B_b$ and $V\le\gamma_r(M)$, we have
$X_a\le B_{b+r}\le B_j$. In particular $X_a$ is abelian.
For $u=[v,[w,n]]$ we have $[u,v]\in R$, where $[R,V]=1$
and $R^3=1$. Expanding $1=[v^3,[w,n]]$ gives
$u^3[u,v]^3=1$, so $X_a$ is elementary abelian. It is invariant
under $Q$ and $\tau$.

We first calculate in the group, before passing to graded spaces.
We claim that
\begin{equation}\label{maxjcentral}
 [X_a,D_a]\le R,\qquad [X_a,D_{a+1}]=1 .
\end{equation}
Write $d=[w,n]$, $u=[v,d]$ and take $m\in D_a$. Set
\[
 p=[v,m]\in C_{B_a}(z),\qquad e=[d,m]\in B_j.
\]
Then $p$ centralizes $V$ and $[p,n]\in B_j$. Expanding
$[p,n]^w=[p,n^w]$ with $n^w=nd^{-1}$ gives
\[
 [p,d]\equiv[w,[p,n]]\pmod{[R,M]}.
\]
Indeed $[p,n]$ commutes with $d$ modulo $[R,M]$ by
$[B_j,B_b]=[R,{}_b M]$, and
$[p,d]\in [B_a,\gamma_b(M)]\le B_j$ commutes with $d$ modulo
$[R,M]$ as well.
In particular $[p,d]\in R$. In the expansion of
$u^m=[vp,de]$, we have $[p,e],[u,p]\in[B_a,B_j]\le[R,M]$
and $[u,e]=1$ by abelianness of $B_j$. Consequently
\begin{equation}\label{maxjexpand}
 [u,m]\equiv [w,[p,n]]\,[v,e]\pmod{[R,M]} .
\end{equation}
This proves the first assertion of \eqref{maxjcentral}. If
$m\in D_{a+1}$, then $e,[p,n]\in B_{j+1}$ centralize $W$.
Now $[p,n]^w=[p,n^w]$ gives $[p,d]=1$ exactly. Since $p$ also
centralizes $v$, it centralizes $u=[v,d]$. Thus
$u^m=[vp,de]=u$, proving the second assertion.

For $t_0\in D_+$ we have $m^{t_0^{-1}}\in mD_{a+1}$. By
\eqref{maxjcentral}, for $u\in X_a$ we obtain
\[
 [u^{t_0},m]=[u,m^{t_0^{-1}}]^{t_0}
              \equiv [u,m]\pmod{[R,M]} .
\]
It follows that $[X_a,D_+,D_a]\le[R,M]$. In particular, taking
$X_-=X_a^-$ gives a $Q,\tau$-equivariant bilinear pairing
\begin{equation}\label{maxjfinalpair}
 \frac{X_-}{X_-\cap[X_-,D_+]}\ \times\
 \frac{D_a}{D_{a+1}D_a^3}
       \ \longrightarrow\ R/[R,M],\qquad (x,m)\longmapsto[x,m].
\end{equation}
Additivity in the first variable follows from abelianness of $B_j$,
and in the second from $[X_a,D_a]\le R$. The target has exponent
three. The second factor identifies naturally with $\mathcal L_a^+$.
In fact $D_a$ maps onto the fixed points of $z$ in
$\gamma_a(M_*)/\gamma_{a+1}(M_*)$ by coprime action, and on this
abelian group taking the positive eigenspace commutes with passage
to the quotient by cubes.

Take $c_i\in\mathcal L_a^{\chi_i}$ and let $c_{i+1}=c_i^\tau$
cyclically, which is consistent since $\tau^3$ acts trivially on
$\mathcal L_a$. The first factor in \eqref{maxjfinalpair} and
the target are both quadratic. Therefore evaluation at $c_i$ on
the negative part has the form $I_i\otimes f$ with the same
multiplicity map $f$ for all $i$. Indeed $\tau$ is trivial on the
two negative multiplicity spaces and cycles both the $I_i$ and
the $c_i$. For fixed $x\in X_-$, the three values $[x,c_i]$
in $R/[R,M]$ are consequently either all zero or all nonzero.

Now take $v=w_k$, $w=w_l$ with $k\ne l$, and take $n$ lifting
an arbitrary element of $\mathcal L_b^-$. Lift $c_i$ to
$m\in D_a$. In $U_j$ the Jacobi identity gives
\[
 e=[d,m]\equiv [[w_l,c_i],n]+[w_l,[n,c_i]].
\]
The second term vanishes under $g_k$ by \eqref{maxjdirect}. If
$i\ne l$ then the first is zero since $[w_l,c_i]=0$ in $U_a$.
Therefore \eqref{maxjexpand} gives, when $i\ne l$,
\begin{equation}\label{maxjlast}
 [u,c_i]=g_l([[w_k,c_i],n])\qquad\text{in }R/[R,M].
\end{equation}
The right side is negative. Projecting $u$ onto $X_-$ on the left
therefore preserves the equality, since $z$ fixes $c_i$.
First take $i$ different from both $k$ and $l$. The right side
is zero. Now take $i=k$. By the common multiplicity map in
\eqref{maxjfinalpair} the left side is again zero. As $c_k$ was
arbitrary and all $g_l$ have the same kernel on the negative part,
we obtain
\[
 g_l([P_a,\mathcal L_{j-a}^-])=0\qquad(1\le l\le3).
\]
Together with \eqref{ixthreegenerators} and \eqref{maxjdirect},
this says that every $g_l$ vanishes. Hence $R=[R,M]$, forcing
$R=1$ in contradiction to the choice of $j$.
\end{proof}

\subsection{Completion of the index-three argument}\label{sec:28}

\begin{proof}[Proof of Theorem~\ref{allindexthree}]
Recall that $L_h=\gamma_h(M)$ and $\widehat X$ is the inverse
image of $X$ in $\Aut(M)$. Suppose $T\to M$ fails. Take $r$
maximal such that $L_r/L_{r+1}$ has a nonquadratic simple
$X$-factor $F$. Such an $r$ exists by hypothesis, including in
the special case of $M/\Phi(M)$ since this is a quotient of
$L_1/L_2$.

Put $C=C_{L_r}(L_{r+1})$. This group is characteristic in $M$,
and $[C,M]\le C\cap L_{r+1}\le Z(C)$. The image of $C$ in
$L_r/L_{r+1}$ cannot have $F$ as a factor. Indeed, a nonquadratic
factor of $Z(C)$ gives (A), using the corresponding section of
the abelian group $Z(C)$. Here $\operatorname{Inn}(M)$ acts trivially
on each simple $\widehat X$-factor of $Z(C)$ since it is a normal
$3$-subgroup. For $C/Z(C)$ take a maximal series of
$\Aut(C)$-invariant subgroups. Its factors are elementary abelian
and simple for $\Aut(C)$. Restrict the action to $\widehat X$
and refine the series. If $F$ occurs, the norm on the corresponding
$\Aut(C)$-simple factor is nonzero since its induced operator on
$F$ is nonzero. This gives (B) with witness $C$, as $M$ acts
trivially on $C/Z(C)$. These two cases exhaust the factors of
the image of $C$.

For $b\ge r+1$ put
\[
 D_b=\{y\in L_r\mid [y,L_{r+1}]\le L_b\}.
\]
These characteristic subgroups decrease from $L_r$ to $C$.
Commutation induces a $\widehat X$-equivariant injection
\[
 D_b/D_{b+1}\ \longrightarrow\
 \operatorname{Hom}\bigl(L_{r+1}/L_{r+1}',\,L_b/L_{b+1}\bigr).
\]
Indeed values modulo $L_{b+1}$ are central, giving additivity
in both arguments, and the kernel on $D_b$ is exactly $D_{b+1}$.
Filtering $L_r/L_{r+1}$ by the images of the $D_b$ shows that
$F$ is a composition factor of one of the indicated groups of
homomorphisms.

The action on the domain of these homomorphisms need not factor
through $X$. We therefore take composition series for $\widehat X$.
All simple factors of the domain and codomain occur among those
of $L_h/L_{h+1}$ for $h>r$, by filtering the domain by the images
of the $L_h$. Thus inner automorphisms act trivially on these simple
factors, and by maximality of $r$ they are quadratic. Applying left
exactness first to $\operatorname{Hom}(L_{r+1}/L_{r+1}',-)$ along
a series of the codomain, and then to $\operatorname{Hom}(-,U_2)$
for a simple factor $U_2$ of the codomain, gives $F$ as a factor
of $U_1^*\otimes U_2$ for some such $U_2$ and a simple factor $U_1$
of the domain. Here the homomorphisms between simple factors are
$\F$-linear.

Take $\mathcal U$ to be the sum of the simple factors of the layers
$L_h/L_{h+1}$ for $h>r$. Lemmas~\ref{even} and~\ref{lift} supply
$K,L,\tau$ and $V\le L_r$ with $V\cap L_{r+1}=1$. Since
$B_1=[V,M]\le L_{r+1}$, the hypotheses on $B_1$ preceding
Theorem~\ref{maxjreduction} follow by intersecting with the series
of $L_{r+1}$ used in Lemma~\ref{lift}. If $a>r$, then
$\gamma_a(M_*)\le L_{r+1}$. Hence the $K$-invariant elementary
abelian section $\mathcal L_a$ contains none of the $\chi_i$ by
the same lemma. This verifies \eqref{maxjweight}.
Theorem~\ref{maxjreduction} now gives $T\to M$, a contradiction.
\end{proof}

\section{Compatibility of the descent rules}\label{sec:24}

\subsection{An index-three witness on a smaller subgroup}\label{sec:23}

We first deal with rule (E). The quantifier over sections in the
next lemma is important. Quadratic action on all simple factors need
not imply quadratic action on a given section.

\begin{lem}\label{actualquadratic}
Use the notation of (E). Suppose $a$ acts quadratically on every
$\widehat P$-invariant elementary abelian section of $Y_0$ centralized
by $J$. Then the same step $U\to M$ has a witness contained in $Y$
satisfying (A) or (B).
\end{lem}
\begin{proof}
Put $C=C_Y(Y_0)$. If $C$ maps onto $F$, then
$[C,J]\le C\cap Y_0\le Z(C)$. If $Z(C)$ has nonzero image, simplicity
gives a surjection onto $F$ and we have (A). Otherwise $F$ is a quotient
of $C/Z(C)$. Take a maximal series of characteristic subgroups of $C$
from $Z(C)$ to $C$. The first term with nonzero image maps onto $F$.
The corresponding simple $\Aut(C)$-section has nonzero norm,
giving (B).

We may thus suppose $C\le Y_0$. Set $R_0^*=Y_0$,
$R_{i+1}^*=[R_i^*,J]$. These groups descend to $1$, since $W\rtimes J$
is a $3$-group. They satisfy $[R_i^*,W]\le R_{i+1}^*$ because
$\operatorname{Inn}(W)\le J$. Setting
$D_i=\{y\in Y\mid [y,Y_0]\le R_i^*\}$ gives a series from $Y$ to $C$
and equivariant injections
\[
 D_i/D_{i+1}\ \longrightarrow\
  \operatorname{Hom}(Y_0/Y_0',R_i^*/R_{i+1}^*).
\]
Indeed, modulo $R_{i+1}^*$ the commutator is additive in each variable.
Some $D_i/D_{i+1}$ maps onto $F$. Filter both arguments of the Hom
group using the $R_i^*$ and refine to simple factors. Left exactness
in each variable shows that $F$ occurs in $U_1^*\otimes U_2$ for two
simple factors $U_1,U_2$ of these layers. Both are quadratic by
hypothesis.

Apply Lemma~\ref{even} to the direct sum of the simple factors of
all $R_i^*/R_{i+1}^*$. It gives $H_0=Q\rtimes\langle\bar a\rangle$
and $R_0$ as in Section~\ref{sec:9}. The kernel $L$ of this
representation of $X$ has order prime to three. Write
$\pi:\widehat X\to X$ and let $K_0$ be the preimage of $Q$ in $X$.
In $\pi^{-1}(K_0)$ choose a complement $K$ to $J$. Thus
$K\simeq K_0$ and $K/(K\cap\pi^{-1}(L))\simeq Q$. By
Schur--Zassenhaus we can adjust a lift $\tau$ of $a$ by an element
of $J$ so that $\tau$ normalizes $K$. Then $\widehat P=\langle
J,\tau\rangle$. On any $K$-invariant elementary abelian section of
$Y_0$, the action of $K$ factors through $Q$ and its constituents are
trivial or natural, by coprime action and the preceding filtration.

We give the details needed to apply the lifting argument of
Lemma~\ref{lift} with $J$ in place of the inner automorphism group.
On $F$, take the $L$-fixed space and then the $\chi_1$-space for $Q$.
It is nonzero by Lemma~\ref{even} and exactness of the two projections.
The orbit of a nonzero vector under $\tau$ gives three independent
vectors, on which $K$ acts by $\chi_1,\chi_2,\chi_3$. Lift each in
$C_Y(\ker\chi_i)$, viewing the characters as inflated to $K$.
For such a lift $y$ replace it by $y^{-1}y^r$, $r\in K\setminus
\ker\chi_i$. This preserves its image, since $-2=1$ in $\F$,
and gives a lift $w_i$ with character $\chi_i$.
The discrepancy between any two such lifts, and likewise $w_i^3$,
would transform by $\chi_i$ on the first nonzero layer
$R_h^*/R_{h+1}^*$. This is impossible, even for an element of higher
order, by taking a power of order three. The commutator $[w_i,w_l]$
for $i\ne l$ starts in $Y_0$ and would similarly transform by
$\chi_i\chi_l$, the third nontrivial linear character. These arguments
use $[R_h^*,W]\le R_{h+1}^*$. Consequently
$V=\langle w_1,w_2,w_3\rangle$ is elementary abelian,
$V\cap Y_0=1$, and $\tau$ cycles the three generators by uniqueness.

Let $B_0=\langle V^J\rangle$ and $B_{i+1}=[B_i,J]$. Then
$B_0=VB_1$, $B_1\le Y_0$ and these groups are invariant under $K$
and $\widehat P$. They are normal in $W$. If $B_0$ is abelian,
$B_0/B_1\simeq V$ gives (A). Suppose $R=B_0'\ne1$ and put
\[
 E=R/(R^3[R,J]),\qquad \mathcal B=B_0/(B_0^3R).
\]
The coinvariants of $J$ on $R/\Phi(R)$ are nonzero and $R'\le[R,J]$,
so $E\ne0$. We have $R\le B_1$. The commutator induces an alternating
bilinear pairing $\beta:\mathcal B\times\mathcal B\to E$, since $E$
has exponent three and is central in $W/(R^3[R,J])$. As $J$ fixes
$E$ pointwise,
\begin{equation}\label{adjointJ}
 \beta(u(g-1),v)=\beta(u,v(g^{-1}-1))\qquad(g\in J).
\end{equation}
Let $\mathfrak b$ be the augmentation ideal of $\F[J]$. The image of
$B_i$ is $\mathcal B\mathfrak b^i$. The images of $V$ generate
$\mathcal B$ as a right module. Moving all differences to one side in
\eqref{adjointJ}, choose $j$ maximal with
$\beta(\mathcal B\mathfrak b^j,V)\ne0$. We have $j\ge1$ because
$[V,V]=1$, and $j$ is finite by nilpotence. The induced pairing on
$C_j\times V$, where
$C_j=\mathcal B\mathfrak b^j/\mathcal B\mathfrak b^{j+1}$, is nonzero.
Both $C_j$ and $E$ are actual $\widehat P$-invariant elementary abelian
sections of $Y_0$ centralized by $J$. Thus $a$ acts quadratically
on both. Together $K,\tau$ act on them through $H_0$.

For $\mathbf g=(g_1,\ldots,g_j)\in J^j$ put
$F_{\mathbf g}(u,v)=\beta(u(g_1-1)\cdots(g_j-1),v)$ for $u,v\in V$.
Alternation and \eqref{adjointJ} give the exact relation
\begin{equation}\label{exactreverse}
 F_{\mathbf g}(u,v)=-F_{(g_j^{-1},\ldots,g_1^{-1})}(v,u).
\end{equation}
Identify $V$ with $R_0$ as in Section~\ref{sec:19}. The positive
components of $C_j,E$ are fixed by $Q$, and their negative components
are direct sums of the natural module. The positive output is zero by
the $Q$-characters. On each natural output coordinate, the two sides
of \eqref{exactreverse} have the forms $v q(u)$ and $u q'(v)$,
with $q,q'$ linear, by the calculation following \eqref{eightpair}.
Taking $u=v=I_i$ gives $q=q'$ by invertibility. Taking $u=I_i$ and
$v=I_l$ now gives $q=0$ by the last calculation in
Section~\ref{sec:19}. These products of differences span $C_j$,
a contradiction.
\end{proof}

\subsection{The common terminal subgroup}\label{sec:3}

\begin{thm}\label{Fplus}
For any nontrivial $3$-group $U$ the rules of Section~\ref{sec:1} have a unique
terminal subgroup $D_{\mathrm f}(U)\ne1$. The assignment commutes
with isomorphisms. In particular $D_{\mathrm f}(U)$ is characteristic
in $U$, and
\[
 D_{\mathrm f}(U)\le R\le U\quad\Longrightarrow\quad
 D_{\mathrm f}(R)=D_{\mathrm f}(U).
\]
\end{thm}
\begin{proof}
First consider two steps $U\to M,U\to N$ with witnesses $W,B$.
By \eqref{generation} and \eqref{common}, $W\nleq N$ holds if and
only if $B\nleq M$ holds. Suppose both occur.

If the first step uses (F$^+$), put
$a=\log_3[W:W\cap N]$ and $b=\log_3[B:B\cap M]$. Each generator $y$
of $B$ specified in \eqref{generation} satisfies $[W\cap N,y,y]=1$.
Thus $BM/M\le\mathcal P_a(U,M,W)$, whence $b<a$.
Reversing the roles gives at least $a\le b$ by the weak bound in
Section~\ref{sec:59}. This disposes of either step using (F$^+$).

The rank argument of Lemma~\ref{pair} applies to all remaining cases,
since (E) also gives a norm section. Both indices are three.
If the first step uses (E), choose $x\in B\setminus M$ with
$[N,x,x]=1$. If $Y_0\nleq N$, then $Y=(Y\cap N)Y_0$ by the index,
so $\Delta_x^2$ kills $F$, a contradiction. Thus $Y_0\le N$, and
$[Y_0,x,x]=1$. As the image of $x$ generates $\widehat P/J$, the
hypothesis of Lemma~\ref{actualquadratic} holds. Replace the witness
by the one given there. If the second step uses (E), replace its
witness in the same way using the original $W$. The new witnesses
$W_*\le W$ and $B_*\le B$ satisfy Lemma~\ref{pair}, so $W_*\le N$.
But the original $x$ then satisfies $[W_*,x,x]=1$, contradicting
\eqref{common}. In the absence of (E) Lemma~\ref{pair} applies
directly. We have proved
\begin{equation}\label{insideboth}
 W,B\le M\cap N .
\end{equation}

Next, a step with witness $W$ restricts to $W\le R\le U$ with
target $R\cap M$ whenever $R\nleq M$. Indeed, $R/(R\cap M)$ embeds
in $U/M$. Lemma~\ref{regular} preserves the norm condition.
In (C), if the new quotient has order three and the old one was
larger, there are at least three regular summands on restriction.
For (D) and (E) the quotient is unchanged. In (F$^+$) the new
$\mathcal P_b$ embeds in the old one. The conditions on generators
and commutators are preserved in all cases.

By \eqref{insideboth} the two targets therefore admit the common
successor $M\cap N$, allowing a path of length zero. Every step
strictly decreases the order and retains a nontrivial witness.
Induction on $|U|$ gives a unique nontrivial terminal subgroup,
which is preserved by isomorphisms because all rules are.
By \eqref{alwaysinside}, $Q(U)\le D_{\mathrm f}(U)$.
Every witness along any chain lies in $Q$ of its target and hence
in the terminal subgroup. If $D_{\mathrm f}(U)\le R\le U$,
intersect the entire chain with $R$ and remove repetitions. The
restriction property just proved gives a chain to the same terminal
subgroup, which proves the last assertion.
\end{proof}

We will refer to the last assertion as the restriction property.
For later use we also note that restricting a family of steps by
requiring their witnesses to lie in a fixed subgroup $H$ and their
targets to contain $H$ preserves the common-successor argument.
In this case uniqueness holds for the restricted endpoint, although
it may be larger than $D_{\mathrm f}(U)$.

\section{A minimal counterexample}\label{sec:failure}

\subsection{The local obstruction}\label{sec:4}
For $S\in\Syl_3(G)$ and $S\le L\le G$, the restriction of a
homomorphism $L\to\F$ to $S$ determines it. Its possible restrictions
are precisely the homomorphisms killing $S\cap L'$, since the image
of $S$ in $L/L'$ is the full $3$-part. We use the same fact for
coefficients in the Pr\"ufer $3$-group. We use corestriction with
trivial coefficients in degree one, so corestriction after restriction
is multiplication by the index. For background see
\cite{AKO,DGPS,Isaacs}.

\begin{lem}\label{local}
Let $1\ne D\mathrel{\mathrm{char}} S$ and put $H=N_G(D)$. Suppose
$S\cap H'<S\cap G'$. Then there is a homomorphism $\lambda:S\to\F$
extending to $H$ but not to $G$. There is a proper subgroup $M<S$
with the following properties, where $T=N_S(M)$.
\begin{enumerate}
\item $T\in\Syl_3(N_G(M))$, $C_S(M)=Z(M)$, and
$\lambda|_M$ is not invariant under $N_G(M)$.
\item Every conjugation in $G$ between subgroups of $S$ of order
greater than $|M|$ preserves $\lambda$.
\item Put $X=N_G(M)/(M C_G(M))$. The norm of $P=T/M\in\Syl_3(X)$
is nonzero on at least one factor of every $X$-invariant filtration
of $M/\Phi(M)$.
\end{enumerate}
\end{lem}
\begin{proof}
With coefficients in the Pr\"ufer $3$-group, the homomorphism groups
for $H$ and $G$ have orders $[S:S\cap H']$ and $[S:S\cap G']$.
Corestriction from the former to the latter has nonzero kernel.
Choose $\chi$ of order three in it, identify its values with $\F$ and
put $\lambda=\chi|_S$. Any extension to $G$ would restrict to $\chi$
on $H$. Applying corestriction would multiply this extension by
$[G:H]$, which is prime to three, a contradiction.

By the focal subgroup theorem \cite{Higman}, there is a $G$-conjugacy
between elements of $S$ on which $\lambda$ takes different values.
Choose a conjugation isomorphism between subgroups of $S$ failing to
preserve $\lambda$ with domain of maximum order. Both endpoints are
proper since $N_G(S)\le H$. Among the conjugates of either endpoint
lying in $S$, choose $M$ with $|N_S(M)|$ maximal. Then
$T\in\Syl_3(N_G(M))$ by conjugating a Sylow subgroup containing $T$
into $S$. When transporting each endpoint to $M$, adjust its image
by an element of $N_G(M)$ so that its normalizer in $S$ maps into
$T$. Both transports extend to strictly larger domains by the
normalizer condition in a $3$-group, and hence preserve $\lambda$.
Consequently $N_G(M)$ does not fix $f=\lambda|_M$.

Now $C_S(M)$ is a Sylow $3$-subgroup of $C_G(M)$. If $MC_S(M)>M$,
every automorphism induced by $N_G(M)$ could be adjusted by
$C_G(M)$ to extend to $MC_S(M)$, a contradiction. Thus $C_S(M)=Z(M)$
and $T/M$ identifies with a Sylow $3$-subgroup $P$ of $X$. Put
$Y=\operatorname{Stab}_X(f)$, so $P\le Y<X$.

Suppose $g\in X$ satisfies $gQg^{-1}\le P$ for $1\ne Q\le P$. Let
$T_1,T_2$ be the inverse images in $T$ of $Q,gQg^{-1}$. A lift
$\widehat g$ gives two Sylow $3$-subgroups
$\widehat gT_1\widehat g^{-1}$ and $T_2$ of $T_2C_G(M)$, since
$Z(M)$ is Sylow in $C_G(M)$. Adjusting the lift by $C_G(M)$
carries the first to the second without changing the induced
automorphism of $M$. Since $T_1>M$, maximality gives $g\in Y$.
It follows that $P$ acts freely on $X/Y$ off the point $Y$.
Indeed if $P\cap gYg^{-1}\ne1$, Sylow conjugacy in $Y$ yields
$y\in Y$ with $P\cap gyP(gy)^{-1}\ne1$, giving $gy\in Y$.

Use the left action on the dual and put $h=\sum_{gY\in X/Y}gf$,
$b=f-h$. The element $h$ is $X$-fixed, while $0\ne b$ is $Y$-fixed.
As $[X:Y]\equiv1\pmod3$, the coset sum of $b$ is zero. Choosing
representatives $g_iY$ of the free orbits, we obtain
\begin{equation}\label{orbitsum}
 0=b(v)+\sum_i(g_i b)(v\norm_P)\qquad(v\in M/\Phi(M)).
\end{equation}
If the norm vanished on every successive quotient of an invariant
filtration it would take each term into the previous one. Starting
with the zero term, \eqref{orbitsum} would then give $b=0$ by
induction. This proves the stronger assertion about every filtration.
\end{proof}

\begin{lem}\label{Qloc}
For $M$ in Lemma~\ref{local} we have $Q(S)\le M$ and $Q(S)\le Q(M)$.
\end{lem}
\begin{proof}
If $A\triangleleft S$ is abelian and $A\nleq M$, the normalizer
condition in $MA$ gives $x\in A\cap N_S(M)$ with $x\notin M$.
Then $[M,x,x]=1$, contrary to Lemmas~\ref{regular} and \ref{local}.
Each such $A$ is therefore contained in $M$ and normal in it.
\end{proof}

\proofpart{The base of the wreath product.}
Return to $S=C_3\wr C_3$ and its characteristic base $V$ from
Section~\ref{wreathintro}. Let $S$ now be Sylow in an arbitrary
finite group $G$. If $N_G(V)$ failed to control transfer, apply
Lemma~\ref{local} with $D=V$. By Lemma~\ref{Qloc} we would have
$V\le Q(S)\le M<S$, since $V$ is abelian and normal. As $[S:V]=3$,
this forces $M=V$. But $\lambda$ extends to $N_G(V)$, so
$\lambda|_M$ is invariant under $N_G(M)$, contradicting
Lemma~\ref{local}(1). This proves the claim in
Section~\ref{wreathintro} without using Theorem~\ref{main}.

\subsection{An orbit sum on a common normal subgroup}\label{sec:29}
For $H\triangleleft U$ set
$B_H(U)=\langle z\in H\mid[U,z,z]=1\rangle$. In particular
$B_H(U)=H$ if $H$ is abelian.

\begin{lem}\label{restrictedorbit}
Suppose $S\in\Syl_3(L)$, $H\triangleleft L$ and $H\le S$.
Starting at $S$, use only (A) with witness contained in $H$ and
target containing $H$. Stop at $K$ when this is no longer possible.
Then
\[
 D_{\mathrm f}(K)=D_{\mathrm f}(S),\qquad
 N_L(K)\le N_L(D_{\mathrm f}(S)).
\]
If $K^g\le S$ for $g\in L$, then $K^g=K$. Every $N_L(K)$-fixed
$v\in\operatorname{Hom}(H,\F)$ agrees on $B_H(K)$ with an $L$-fixed
$\bar v\in\operatorname{Hom}(H,\F)$.
\end{lem}
\begin{proof}
The first two assertions follow from Theorem~\ref{Fplus}.
If $K^g\le S$ and $U\to R$ is the first step whose target fails
to contain $K^g$, its witness lies in $H=H^g\le K^g$. Restricting
that step to $K^g$ and conjugating back contradicts the choice of $K$.
Thus $K^g\le K$ and equality follows.

Set $N=N_L(K)$ and let $(gv)(h)=v(h^g)$. The sum
$\bar v=\sum_{gN\in L/N}gv$ is well defined and $L$-invariant.
The only fixed point of $K$ on $L/N$ is $N$. Indeed,
$K^g\le N$ implies that some Sylow $3$-subgroup of $N$ contains both
$K^g$ and $K$, since $K\triangleleft N$. Conjugate it into $S$ by
$a\in L$. The preceding paragraph gives $K^a=K^{ga}=K$, so $g\in N$.

For an orbit off $N$ let $J=K\cap gNg^{-1}<K$. Then $H\le J$.
Take a maximal subgroup $R$ of $K$ containing $J$. We have
$R\triangleleft K$ and $[K:R]=3$, so the orbit sum is
\[
 \sum_{uJ\in K/J}u(gv)=\norm_{K/R}v_0,\qquad
 v_0=\sum_{rJ\in R/J}r(gv)\in\operatorname{Hom}(H,\F)^R.
\]
If this sum is nonzero at a generator $z$ of $B_H(K)$ with
$[K,z,z]=1$, then $W=\langle z^K\rangle$ is abelian and contained
in $H$. The form $v_0|_W$ factors through $W/(\Phi(W)[W,R])$.
The displayed sum evaluated at $z$ is the value of this form on
the norm of the image of $z$. This gives a restricted step $K\to R$,
a contradiction. Hence only the fixed point contributes on $B_H(K)$.
\end{proof}

\subsection{Increasing the normalizer}\label{sec:30}
Assume Theorem~\ref{main} fails for the construction of
Theorem~\ref{Fplus}, and choose a pair $(G,S)$ witnessing failure
with $|G|$ least. From now on, use $\lambda,M,T$ from
Lemma~\ref{local} for $D=D_{\mathrm f}(S)$, and put $O=O_3(G)$.
The minimality is over all Sylow subgroups as well as all ambient
groups. We will use the following extension property repeatedly.
If $L<G$, $R\in\Syl_3(L)$, and a homomorphism $R\to\F$ extends
to $N_L(D_{\mathrm f}(R))$, then it extends to $L$. This follows
from the focal equality for $L$. In particular $\lambda$ extends to
every proper subgroup containing $S$.

\begin{thm}\label{minimalenv}
In this minimal counterexample,
\[
 1\ne Q(S)\le H=D_{\mathrm f}(M)=D_{\mathrm f}(O)\triangleleft G,
 \qquad H\le O\le M,\qquad C_G(O)=Z(O).
\]
If $T<S$ then $D_{\mathrm f}(T)=H$. The form $f=\lambda|_O$
is not $G$-invariant, and $\operatorname{Stab}_G(f)$ is the unique
maximal subgroup containing $S$.
\end{thm}
\begin{proof}
First $O\le M$. Otherwise $N_O(M)M>M$ by the normalizer condition
in $OM$. This larger subgroup of $S$ is normalized by $N_G(M)$,
contradicting Lemma~\ref{local}(2) and the failure of invariance on $M$.

\smallskip\noindent\emph{Enlarging the domain.}
Begin with $B=M$ and $R=N_S(B)=T$. Then $\lambda|_R$ does not
extend to $N_G(B)$ because $\lambda|_M$ is not invariant there.
In general maintain this failure and the condition that $R$ contains
a conjugate $M_1$ of $M$ and $T_1=N_S(M_1)$ with $|T_1|=|T|$.
Take a Sylow $3$-subgroup of $N_G(B)$ containing $R$ and conjugate
it into $S$ by $g$. Now
\[
 R^g\le R_2=N_S(B^g)\in\Syl_3(N_G(B^g)).
\]
Since $|R|>|M|$, this transport preserves $\lambda$. An extension
from $R_2$ would give one from $R$ by conjugation. Also
$T_1^g=N_S(M_1^g)$ by maximality of $|T|$ in the conjugacy class.
After replacement we may suppose $R\in\Syl_3(N_G(B))$.

If $N_G(B)<G$, the extension property shows that $\lambda|_R$ does
not extend to $N_G(B)\cap N_G(D_{\mathrm f}(R))$. Put
$B_1=D_{\mathrm f}(R)$. If $R=S$ the original extension to
$N_G(D_{\mathrm f}(S))$ contradicts this. Thus $R<S$ and
\[
 R_1=N_S(B_1)\ \ge\ N_S(R)>R.
\]
An extension from $R_1$ to $N_G(B_1)$ would restrict to the forbidden
extension on the intersection. We still have $T_1\le R_1$, so we
can repeat. Strict increase gives a final $B\triangleleft G$.

If $T=S$, already $M\triangleleft G$ and $O=M$. Otherwise the last
replacement was $D_{\mathrm f}(R)$, up to conjugacy. As the final
subgroup is normal, it equals $D_{\mathrm f}(R)$ itself. We have
$B\le O\le M_1\le T_1\le R$, so Theorem~\ref{Fplus} gives
\[
 B=D_{\mathrm f}(M_1)=D_{\mathrm f}(T_1)=D_{\mathrm f}(O).
\]
Transport back to $M,T$ and use normality of $B$. Lemma~\ref{Qloc}
gives $Q(S)\le Q(M)\le H$ in both cases.

\smallskip\noindent\emph{The centralizer.}
Let $J=O_{3'}(G)$. The map to $G/J$ is injective on $S$ and respects
the construction. It maps $N_G(D_{\mathrm f}(S))$ onto the
corresponding normalizer in $G/J$, by Sylow conjugacy inside
$D_{\mathrm f}(S)J$. If $J\ne1$, lift the focal equality in $G/J$.
For either group $L$ in that equality before taking images, a
$3$-element in $L'(J\cap L)$ belongs to $L'$, since its image in
$L/L'$ has order prime to three. This contradicts failure in $G$,
so $J=1$.

If $C_S(O)>Z(O)$, the nontrivial normal subgroup $C_S(O)/Z(O)$ of
$S/Z(O)$ contains a central subgroup of order three. Its preimage
$\langle x,Z(O)\rangle$ is abelian and normal in $S$, with $x\notin O$,
contrary to $Q(S)\le O$. Hence $Z(O)$ is a central Sylow $3$-subgroup
of $C_G(O)$. Burnside's normal complement theorem gives a characteristic
normal $3$-complement there, which is trivial since $O_{3'}(G)=1$.

\smallskip\noindent\emph{Detection on the normal subgroup.}
If $\lambda|_O$ were invariant, then
$\mu=[G:S]^{-1}\operatorname{cor}_S^G\lambda$ would agree with
$\lambda$ on $O$, since all summands there agree. Hence
$\lambda_0=\lambda-\mu|_S$ factors through $S/O$. We have
$1<O<S$ and $O_3(G/O)=1$. Thus the inverse image of
$N_{G/O}(D_{\mathrm f}(S/O))$ is a proper subgroup containing $S$.
The extension of $\lambda_0$ to this subgroup vanishes on $O$.
Apply minimality in $G/O$ and add back $\mu$ to obtain an extension
of $\lambda$ to $G$, a contradiction. Every proper overgroup of $S$
fixes $f$ by the extension property. The stabilizer of $f$ is proper,
so it is the unique maximal overgroup.
\end{proof}

In fact $O$ is nonabelian. Otherwise Lemma~\ref{restrictedorbit}
with $H=O$ would give an invariant form agreeing with $\lambda$ on
all of $O$, contradicting Theorem~\ref{minimalenv}.

\section{The action on the normal \texorpdfstring{$3$}{3}-subgroup}

\subsection{Characteristic sections and abelian subgroups}\label{sec:31}

We work in the minimal counterexample of Theorem~\ref{minimalenv}.
Write \(O=O_3(G)\), \(X_0=G/O\), \(S_0=S/O\), and \(f=\lambda|_O\).
A bar denotes passage to \(G/O\) unless a different quotient is specified.
In particular \(C_G(O)=Z(O)\), and \(f\) is fixed by every proper
subgroup of \(X_0\) containing \(S_0\), but not by \(X_0\).

\begin{lem}\label{critA}
Choose \(A\) maximal by inclusion among the characteristic abelian
subgroups of \(O\). With \(\pi:O\to O/A\), put
\[
             E=C_O(A)\cap\pi^{-1}(\Omega_1 Z(O/A)).
\]
Then \(E\) is characteristic in \(O\) and
\[
       A\le E,\qquad [E,O]\le A,\qquad Z(E)=C_O(E)=A .
\]
An automorphism of \(O\) of order prime to three which induces the
identity on both \(A\) and \(E/A\) is the identity.
\end{lem}
\begin{proof}
The definition makes \(E\) characteristic, with \(A\le Z(E)\).
Maximality gives \(Z(E)=A\). If \(C_O(E)>A\), then \(C_O(E)/A\)
contains a subgroup of order three central in \(O/A\).
Its inverse image lies in \(E\cap C_O(E)=A\), a contradiction.
Let \(\alpha\) be the automorphism in the assertion. For \(e\in E\)
we have \(e^\alpha=ea\) with \(a\in A\) fixed by \(\alpha\).
Iteration shows \(a^{|\alpha|}=1\), so \(\alpha\) fixes \(E\)
pointwise. Now \(x,x^\alpha\) induce the same conjugation on \(E\)
for every \(x\in O\), whence \(x^\alpha\in xA\).
The same iteration proves the assertion.
\end{proof}

We use left actions for the representation theory below, replacing
a right action by the action of the inverse when necessary. A subspace
is called totally isotropic for a vector-valued alternating pairing
if the restriction of the pairing to that subspace vanishes.

\begin{lem}\label{isotype}
Suppose \(O\le U\le S\) and \(\bar U\) normalizes an abelian
\(3'\)-subgroup \(K\) of \(X_0\). If \([\bar U,K]\ne1\), there is
a step \(U\to R\) by (A), with witness in \(O\), such that
\[
        O\le R<U,\qquad C_{\bar U}(K)\le\bar R,\qquad [U:R]=3 .
\]
\end{lem}
\begin{proof}
Filter \(A\) by \(G\)-invariant subgroups with elementary abelian
factors on which \(O\) acts trivially. One can intersect \(A\) with
the upper central series of \(O\) and refine by powers of three.
Let \(K_0\) be the kernel of the action of \(K\) on all these factors.
A \(3'\)-lift of any element of \(K_0\) fixes \(A\) pointwise by
coprime action along the filtration. Such lifts exist by
Schur--Zassenhaus, applied to the inverse image of a cyclic group.
Thus \(K_0\) acts faithfully on \(E/A\), by Lemma~\ref{critA}
and \(C_G(O)=Z(O)\).

If \(\bar U\) does not centralize \(K/K_0\), take a factor \(V\)
of the filtration on which \(\bar U\) does not centralize the image
of \(B=K\). Give \(V\) the zero pairing. Otherwise
\([\bar U,K_0]\ne1\), since an action of a \(3\)-group on an abelian
\(3'\)-group which is trivial on a subgroup and the quotient is trivial.
In this case take \(V=E/A\) and \(B=K_0\).
Commutation induces an alternating bilinear map
\[
            \beta:V\times V\longrightarrow Z_*=\Omega_1(A\cap Z(O)).
\]
Indeed \(A=Z(E)\), \(E/A\) has exponent dividing three, and
\([E,E,O]=1\) by the three subgroups lemma since \([E,O]\le A\).
The pairing is \(B\)-invariant, as \(B\) acts trivially on the target.

Decompose \(V\) into its \(\F[B]\)-isotypic components.
Each component \(V_\chi\) is a vector space over a finite field \(F\)
generated over \(\F\) by the scalar values of a character
\(\chi:B\to F^\times\). This follows from the decomposition of the
commutative semisimple algebra \(\F[B]\) into fields.
The group \(\bar U\) permutes the components, and a component
stabilizer acts semilinearly on it by conjugation on the scalar field.
Distinct components can pair nontrivially only if their types are dual.
No orbit contains two distinct dual types. Otherwise duality, which
commutes with the transitive action on this orbit, would induce an
involution without fixed points on a set of odd size.

If an orbit has length greater than one, choose a nonzero vector in
one component fixed by its stabilizer in \(\bar U\). Its distinct
translates belong to distinct components, so are linearly independent
and pairwise orthogonal. Its stabilizer contains \(C_{\bar U}(K)\).

If every component is stable, the action on at least one of the scalar
fields is nontrivial, since \(\bar U\) does not centralize the image of
\(B\). Choose a nonzero \(\bar U\)-fixed vector \(v\) in that component.
For a type which is not self-dual put \(F_0=F\). For a self-dual type,
inversion on the values of \(\chi\) induces an automorphism \(\iota\)
of \(F\) of order at most two, and we put \(F_0=F^\iota\).
In the latter case the adjoint of multiplication by \(c\) is multiplication
by \(\iota(c)\), first for values of \(\chi\) by invariance and then
by linearity. Thus for \(c,d\in F_0\),
\[
                \beta(cv,dv)=\beta(v,cdv)=\beta(dv,cv).
\]
In either case \(F_0v\) is totally isotropic. The image of \(\bar U\)
on \(F_0\) is nontrivial since \([F:F_0]\le2\).
Take a normal basis generator \(c\) of \(F_0\) over its fixed field
under this image. The distinct translates of \(cv\) are linearly
independent over \(\F\), there are at least three of them, and its
stabilizer contains \(C_{\bar U}(K)\).

In both cases we have a transitive permutation basis with more than
one member. Take a maximal subgroup \(\bar R\) of \(\bar U\) containing
a point stabilizer and let \(R\) be its inverse image in \(U\).
Passing to \(\bar R\)-coinvariants gives the regular module for \(U/R\)
on the three \(\bar R\)-orbits. When \(V\) comes from \(A\), use \(A\)
as the witness for (A). When \(V=E/A\), use the inverse image in
\(E\) of the span of the permutation basis. It is normal in \(U\)
and abelian by total isotropy.
\end{proof}

\begin{thm}\label{centralnormal}
Every abelian normal subgroup of \(X_0\) is central.
\end{thm}
\begin{proof}
Let \(K\triangleleft X_0\) be abelian. It is a \(3'\)-group since
\(O_3(X_0)=1\). Let \(L\) be the inverse image of \(C_{X_0}(K)\)
in \(G\) and \(C=S\cap L\in\Syl_3(L)\).
Starting at \(S\), as long as the current group properly contains \(C\),
Lemma~\ref{isotype} gives a proper step whose target still contains \(C\).
Thus \(D_{\mathrm f}(C)=D_{\mathrm f}(S)\).
If \(L<G\), then \(\lambda|_C\) extends to \(N_L(D_{\mathrm f}(C))\)
and hence to \(L\) by minimality. Consequently \(L\) fixes \(f\).
The group \(N_G(C)\) also fixes \(f\), as it normalizes \(D_{\mathrm f}(S)\).
Now \(G=L N_G(C)\) by the Frattini argument, contrary to
Theorem~\ref{minimalenv}.
\end{proof}

\subsection{A chief factor detecting every element of the Sylow quotient}\label{sec:32}

\begin{thm}\label{criticalfactor}
There is a \(G\)-chief factor \(V=B/Z\), with \(1\le Z<B\le O\),
on which \(O\) acts trivially and
\[
                  (x-1)^2 V\ne0\qquad(1\ne x\in S_0).
\]
In particular \(C_{X_0}(V)\) is a \(3'\)-group. Furthermore
\(Q(R)\le O\) whenever \(O\le R\le S\).
\end{thm}
\begin{proof}
Choose \(Z\le O\) maximal among the normal subgroups of \(G\) on which
\(\lambda\) is \(G\)-invariant. Then \(Z<O\).
Subtract from \(\lambda\) the restriction to \(S\) of
\([G:S]^{-1}\operatorname{cor}_S^G\lambda\), obtaining a homomorphism
\(\lambda_0\) vanishing on \(Z\). Every summand in the transfer on
\(Z\) has the same value by invariance.
Choose a minimal nontrivial normal subgroup \(B/Z\) of \(G/Z\)
inside \(O/Z\). It is elementary abelian, and \(O\) centralizes it,
since a normal \(3\)-subgroup acts trivially on a simple module in
characteristic three. Maximality of \(Z\) shows that the functional
\(v\) induced by \(\lambda_0\) on \(B/Z\) is not \(G\)-invariant.

Apply Lemma~\ref{restrictedorbit} to \(G/Z,S/Z\) and the common normal
subgroup \(B/Z\). Write \(K/Z\) for the terminal subgroup of that
restricted chain. At every step \(O/Z\) remains in the target since
it acts trivially on the witness, and a nonidentity element of the
step quotient cannot act trivially there. Two steps of this restricted
kind still have a common successor by intersection, since both
witnesses lie in \(B/Z\) and both targets contain \(B/Z\).
Induction on the group order gives uniqueness. In particular
\(K\triangleleft S\).

If \(N_G(K)<G\), then \(\lambda_0\) extends to \(N_G(K)\), by the
extension property from Theorem~\ref{minimalenv} and \(S\le N_G(K)\).
Thus \(v\) is fixed by \(N_{G/Z}(K/Z)\).
Since \(B/Z\) is abelian, Lemma~\ref{restrictedorbit} makes \(v\)
invariant under \(G/Z\), a contradiction. Hence \(K\triangleleft G\),
so \(K=O\). An element outside \(O/Z\) which acts quadratically on
\(B/Z\) could never leave this chain. At the first step where it left,
the witness section would contain a regular module, contradicting
Lemma~\ref{regular}. This proves the assertion on \(S_0\).
Sylow conjugacy gives the assertion on the kernel. Finally, if
\(z\in R\) satisfies \([R,z,z]=1\), it acts quadratically on \(B/Z\).
Hence \(z\in O\), proving the assertion on \(Q(R)\).
\end{proof}

\subsection{The kernel of the action and the unique maximal overgroup}\label{sec:34}

Put \(Y_0=\operatorname{Stab}_{X_0}(f)\). This is the unique maximal
subgroup of \(X_0\) containing \(S_0\).

\begin{cor}\label{maxovergroup}
We have \(|S_0|\ge9\) and
\[
             C_{X_0}(V)=\operatorname{core}_{X_0}(Y_0)=\Phi(X_0),
             \qquad 3\nmid|\Phi(X_0)|.
\]
Set \(X_1=X_0/\Phi(X_0)\). If \(X_0\) is insoluble, then either
\(X_1\) is almost simple or it has a normal direct product of at least
two isomorphic nonabelian simple groups. In the latter case the image
of \(S_0\) permutes the factors transitively and generates \(X_1\)
together with their product.
\end{cor}
\begin{proof}
We have \(O\le M<S\) in the notation of Theorem~\ref{minimalenv}.
If \([S:O]=3\), then \(M=O\). The last part of the proof of
Lemma~\ref{local} supplies a simple factor of \(M/\Phi(M)\) on which
the norm of \(S/M\) is nonzero. This norm is the square of the
difference of a generator. Theorem~\ref{allindexthree} gives
\(S\to O\), impossible since \(D_{\mathrm f}(O)\triangleleft G\).

The functional \(v\) in Theorem~\ref{criticalfactor} is fixed by \(Y_0\),
as it is obtained by subtracting an invariant functional from \(f\)
and restricting. Its stabilizer is exactly \(Y_0\) by maximality.
Its translates span the simple module \(V^*\), so their common
stabilizer is both the core of \(Y_0\) and \(C_{X_0}(V)\).
The latter has order prime to three by Theorem~\ref{criticalfactor}.
Now \(O_3(X_0)=1\), and \(S_0\) is nontrivial and not normal.
By \cite[Theorem~3.10]{BBGT} this core equals \(\Phi(X_0)\).
The alternatives follow from \cite[Theorem~7]{BBGT}, since the
Frattini subgroup is nilpotent and the soluble alternative cannot
occur when \(X_0\) is insoluble.
\end{proof}

\section{Restrictions on local actions}

\subsection{Normalized \texorpdfstring{$3'$}{3'}-subgroups}\label{sec:35}

Starting at \(S\), use all the rules defining \(D_{\mathrm f}\), subject
to the two restrictions that the witness lie in \(O\) and the target
contain \(O\). Intersecting two targets preserves these conditions, so
the same common-successor argument gives a unique terminal subgroup \(U\).
Every automorphism of \(S\) preserving \(O\) preserves \(U\), whence
\(U\triangleleft S\). We have \(D_{\mathrm f}(U)=D_{\mathrm f}(S)\)
and \(U>O\), since \(D_{\mathrm f}(O)\triangleleft G\). Put \(P=U/O\).
We shall use both conclusions in
\begin{equation}\label{solvterminal}
\begin{gathered}
       N_G(U)\le N_G(D_{\mathrm f}(S)),\\
       O\le R<U\quad\Longrightarrow\quad
       \text{there is no step \(U\to R\) with witness in \(O\)} .
\end{gathered}
\end{equation}
In particular \(N_{X_0}(P)\) fixes \(f\). By Theorem~\ref{criticalfactor}
every witness for such a target \(R\) would in fact lie in \(Q(R)\le O\).

We isolate the part of the next argument which will also be used in
quotients of local normalizers. In the next lemma \(O,U,P\) are local
notation and need not arise from a minimal counterexample.

\begin{lem}\label{largecoprimeaction}
Let \(O\triangleleft L\) be a \(3\)-group with \(C_L(O)=Z(O)\),
let \(O\le U\le L\) be a \(3\)-subgroup and put \(P=U/O\).
Suppose \(P\) normalizes a nonabelian \(r\)-subgroup \(H\) of \(L/O\),
where \(r\ne3\) is prime. Suppose also that
\[
      H'=Z(H)=\Phi(H)=Z,\qquad Z\text{ is elementary abelian},
\]
that \(P\) centralizes \(Z\), and that \(W=H/Z\) is a nontrivial
irreducible \(\mathbb F_r[P]\)-module with nontrivial action.
If \(|P/C_P(H)|\ge9\), there is a step by (A) from \(U\) to a proper
subgroup containing \(O\), with witness in \(O\).
\end{lem}
\begin{proof}
Suppose no such step exists. Put \(P_0=C_P(H)\) and \(B=P/P_0\).
The group \(B\) acts faithfully on \(W\) by coprime action on the
Frattini quotient. Also \([H,P]=H\) by irreducibility.

\proofpart{A module with an alternating pairing.}
Take \(A,E\) from Lemma~\ref{critA}, now for the local group \(O\).
Use the filtration of \(A\) in Lemma~\ref{isotype} with \(L\) in
place of \(G\). If \(H\) acts nontrivially on some factor, let \(V\)
be such a factor and give it the zero pairing. Otherwise put \(V=E/A\).
Here \(H\) acts faithfully on \(E/A\). Indeed a \(3'\)-lift of a kernel
element fixes \(A\) pointwise by coprime action, hence centralizes \(O\)
by Lemma~\ref{critA} and lies in \(Z(O)\). Use the commutator pairing
in this case. Thus in both cases \(H\) acts nontrivially on \(V\)
and we have a \(P\)-equivariant, \(H\)-invariant alternating map
\[
                   \beta:V\times V\longrightarrow Z_*=\Omega_1(A\cap Z(O)).
\]

No \(P\)-invariant totally isotropic subspace can have a section
isomorphic to the regular module of \(P/P_1\) for a maximal subgroup
\(P_1<P\). This would give (A) with witness \(A\) or the abelian
inverse image of the subspace in \(E\), respectively.
A section with a transitive permutation basis of size greater than one
also suffices, by taking \(P_1\) to contain a point stabilizer and passing
to coinvariants as in Lemma~\ref{isotype}.

The group \(H\) acts trivially on \(V^Z\). Indeed, a nontrivial image
of \(H/Z\) there would not be centralized by \(P\), since \([H,P]=H\).
The isotypic-component argument of Lemma~\ref{isotype}, applied on
\(V^Z\) to this abelian image and the restricted pairing, would then
give the forbidden permutation basis. Let \(F\) be the field obtained
from \(\F\) by adjoining all \(r\)th roots of unity. Some nontrivial
central character \(\eta:Z\to F^\times\) therefore occurs in
\(F\otimes_{\F}V\). Its component \(V_\eta\) is \(P\)-stable.

\proofpart{The representation over a central character.}
Identify the \(r\)th roots of unity with the additive group of
\(\mathbb F_r\). The form \(\eta([x,y])\) on \(W\) is alternating,
\(P\)-invariant and nonzero since \(H'=Z\). Its radical is zero by
irreducibility. For
\[
                e_\eta=|Z|^{-1}\sum_{z\in Z}\eta(z)^{-1}z
\]
the algebra \(F[H]e_\eta\) has basis \(x_w e_\eta\), where \(x_w\)
represents \(w\in W\). For each \(w\ne0\) some element of \(H\)
acts by conjugation on this basis vector as a nonidentity scalar.
Thus the centre of the algebra is \(Fe_\eta\). Semisimplicity,
Artin--Wedderburn and the finiteness of the field give
\[
                  F[H]e_\eta\simeq\operatorname{End}_F(N),
               \qquad \dim_F N=|W|^{1/2},
\]
where \(N\) is absolutely irreducible.

The action of \(B\) on the matrix algebra lifts uniquely to a linear
action on \(N\). Each automorphism is induced by an invertible matrix
since the twisted simple module is isomorphic to \(N\). The group of
pairs consisting of an element of \(B\) and an implementing matrix
is a central extension by \(F^\times\). It splits by Schur--Zassenhaus,
and two splittings would differ by a homomorphism from a \(3\)-group to
\(F^\times\), necessarily trivial. We now have a \(P\)-equivariant
decomposition
\[
              V_\eta=N\otimes_F T,\qquad
              T=\operatorname{Hom}_{F[H]}(N,V_\eta),
\]
with \(P\) acting on \(N\) through \(B\). A nonzero fixed vector in
\(T\) gives a \(P\)-stable copy of \(N\) in \(V_\eta\).

We shall choose a subspace of this copy whose sum with all its field
conjugates is totally isotropic. The sum is direct, since the values of
\(\eta\) generate \(F\) over \(\F\). The subspace and any specified
subsection descend simultaneously. Indeed the fixed vectors in the
direct sum of the conjugates are exactly the sums
\(\sum_{\sigma\in\operatorname{Gal}(F/\F)}v^\sigma\).
This identifies the fixed space, as an \(\F[P]\)-module, with the
original space on restriction of scalars. A regular or permutation
section defined by a permuted \(F\)-basis then contains the corresponding
section over \(\F\).

\proofpart{Cyclic action.}
Suppose \(B=\langle t\rangle\) has order \(q\ge9\).
Every nonidentity element acts fixed-point-freely on \(W\setminus\{0\}\),
as its fixed space is a \(B\)-submodule. Put \(d=q/3\), \(c=t^d\).
On \(\operatorname{End}_F(N)\), the basis line at \(w=0\) gives a trivial
module and each remaining orbit of \(c\) gives a regular module.
Possible scalar factors along an orbit disappear on using one vector
and its two successive images as basis.

Write \(J_i\) for a block of length \(i\) for the cyclic group of order
three. If \(N|_{\langle c\rangle}\) has \(a\) blocks \(J_1\) and \(b\)
blocks \(J_2\), its endomorphism space has \((a+b)^2\) nonfree blocks.
Indeed the blocks are self-dual, \(J_2\otimes J_2=J_3\oplus J_1\),
and tensoring with the regular module gives a free module.
Thus \(a+b=1\). On restricting a block of \(t\) of length \(k\)
to \(c\), the chains split according to the residue of the position
modulo \(d\), since \(c-1=(t-1)^d\).
If \(2\le k\le2d\) there are \(\min(k,d)\ge2\) nonfree chains.
If \(2d<k<q\) there are \(q-k\) such chains.
The action of \(t\) on \(N\) is nontrivial, since it is nontrivial on
the endomorphism algebra. Hence \(N\) has a block of length
\(k\ge q-1\ge8\).

Set \(\delta=t-1\), choose a generator \(v\) of this block and put
\[
       L_0=\langle\delta^{k-3}v,\delta^{k-2}v,\delta^{k-1}v\rangle_F .
\]
The values of \(\beta\) between all the conjugate copies of \(N\)
lie in \(F\otimes_{\F} Z_*^{P_0}\), since \(P_0\) fixes those copies
pointwise. On this target the difference \(\delta_*\) of \(t\)
satisfies \(\delta_*^2=0\). Otherwise the final three places of a block
of length at least three in \(Z_*^{P_0}\) give (A) with witness \(A\)
and target the inverse image of \(\langle t^3\rangle\) under \(U\to B\).
For vectors in any two conjugate copies we have
\begin{equation}\label{coprimeadjoint}
       \beta(\delta x,y)=\delta_*\beta(x,t^{-1}y)
                           +\beta(x,(t^{-1}-1)y).
\end{equation}
This follows from equivariance. Move the \(k-3\) differences from
the first variable using \eqref{coprimeadjoint}. Every surviving
term adds at least \(k-4\) differences to the second variable,
since \(t^{-1}-1=-t^{-1}\delta\). There were already at least
\(k-3\) differences there, and \(2k-7\ge k\).
Thus the sum of the conjugates of \(L_0\) is totally isotropic.
After descent we obtain the forbidden regular section of degree three.

\proofpart{Orthogonal decomposition for noncyclic \(B\).}
First we show that \(B\) has a normal elementary abelian subgroup
\(D\) of order nine. Take a maximal abelian normal subgroup \(C\).
It is self-centralizing, since otherwise a subgroup of order three
in \(C_B(C)/C\) central in \(B/C\) would give a larger one.
If \(C\) is noncyclic, take a \(B\)-stable plane in \(\Omega_1(C)\),
using a complete invariant flag. Otherwise \(C=\langle a\rangle\)
has order \(3^s\) and \(B/C\) is a nontrivial cyclic \(3\)-subgroup
of \(\Aut(C)\), with \(s\ge2\). The inverse image of its subgroup
of order three is \(C\langle x\rangle\triangleleft B\), where
\(a^x=a^{1+u3^{s-1}}\) with \(3\nmid u\).
Thus \(x^3\in C_C(x)=C^3\). Since \((xa^m)^3=x^3a^{3m}\),
we can arrange that \(x^3=1\). The elements of order dividing three
in \(C\langle x\rangle\) now form \(\langle a^{3^{s-1}},x\rangle\).
This subgroup is characteristic in the inverse image and hence
normal in \(B\).

Let \(W_1,\ldots,W_e\) be the isotypic components of \(W\) over
\(\mathbb F_r[D]\). They form a transitive \(B\)-set.
A single component would give a faithful irreducible representation
of \(D\), embedding it in the multiplicative group of a field.
Hence \(e\ge3\). The form given by \(\eta\) pairs only dual types.
As before, distinct dual types cannot occur in the same orbit of
odd length. The \(W_i\) are therefore mutually orthogonal and
nondegenerate. For their inverse images \(H_i\) in \(H\) we have
\([H_i,H_j]\le\ker\eta\) for \(i\ne j\). Thus \(H/\ker\eta\) is
the central product of the images of the \(H_i\).

The preceding matrix algebra argument for \(H_i\) supplies an
absolutely irreducible module \(N_i\) of central character \(\eta\)
and dimension \(|W_i|^{1/2}\), and
\[
                         N\simeq\bigotimes_{i=1}^e N_i .
\]
Each factor group acts in its own coordinate. Their common central
subgroup acts by the same scalars, so this is a representation of
the central product, of the required dimension \(|W|^{1/2}\).

Write \(B_i\) for the stabilizer of \(W_i\) in \(B\).
Lift the action of \(B_1\) on \(N_1\) as above.
For each \(i\) take \(b_i\in B\) carrying \(W_1\) to \(W_i\), with
\(b_1=1\), and obtain \(N_i\) by transport from \(N_1\).
For \(b\in B\), transport coordinate \(i\) to coordinate \(bi\) by the
matrix of \(b_{bi}^{-1}bb_i\in B_1\) on \(N_1\).
The multiplication rule gives an action of \(B\) which implements
the prescribed conjugation on \(H\). Uniqueness of the lift identifies
this with the action on \(N\).

\proofpart{A totally isotropic permutation section.}
An element of order three in \(Z(B)\) has no nonzero fixed point on
\(W\), by faithful irreducibility. It preserves each \(W_i\) since it
centralizes \(D\). Consequently \(B_i\) acts nontrivially on \(W_i\)
and on \(N_i\), as is seen on the basis lines of
\(\operatorname{End}_F(N_i)\).
Take a nonzero \(B_1\)-fixed vector \(u_1\) in \([N_1,B_1]\) and
\(v_1\in N_1\) whose image in \(N_1/Fu_1\) is nonzero and fixed by
\(B_1\). Both choices are possible by the fixed point property of
\(3\)-groups in characteristic three.
Transport them to the other coordinates as \(u_i,v_i\).
The span \(L_0\) of
\[
           u=\bigotimes_i u_i,\qquad
           v^{(i)}=u_1\otimes\cdots\otimes u_{i-1}\otimes v_i
                      \otimes u_{i+1}\otimes\cdots\otimes u_e
\]
is \(B\)-stable, \(u\) is fixed and the images of the \(v^{(i)}\)
modulo \(Fu\) form a transitive permutation basis.
Independence follows by completing each pair \(u_i,v_i\) to a basis.

Only conjugates with inverse central characters can pair.
Take two such conjugates \(\sigma,\rho\), possibly equal.
Every invariant scalar pairing between \(N^\sigma,N^\rho\) is
a scalar multiple of the tensor product of the invariant pairings
between the respective \(N_i^\sigma,N_i^\rho\). Indeed these factors
are absolutely irreducible and dual, by uniqueness for their
central characters. Apply this observation to each coordinate of
\(\beta\). The factor pairings are \(B_i\)-invariant since the
one-dimensional space of pairings admits no nontrivial action by a
\(3\)-group over \(F\). Thus \(u_i^\sigma\in[N_i^\sigma,B_i]\)
pairs to zero with the fixed vector \(u_i^\rho\).
For any two of the displayed generators, at most two coordinates
involve a conjugate of some \(v_i\). Since \(e\ge3\), some coordinate
pairs two conjugates of \(u_i\), giving zero.
Hence the sum of the conjugates of \(L_0\) is totally isotropic.
Descent gives the forbidden permutation section, proving the lemma.
\end{proof}

\begin{thm}\label{solvpprime}
In the minimal counterexample, every \(3'\)-subgroup of \(X_0\)
normalized by \(P\) fixes \(f\). Moreover
\[
        O_{3'}(X_0)=\Phi(X_0)=C_{X_0}(V),\qquad
        O_3(X_1)=O_{3'}(X_1)=1 ,
\]
and \(X_0\) is not \(3\)-soluble.
\end{thm}
\begin{proof}
Choose a minimal \(P\)-invariant \(3'\)-subgroup \(H\) not fixing
\(f\), if one exists. Every \(P\)-invariant abelian \(3'\)-subgroup
is centralized by \(P\) by Lemma~\ref{isotype} and
\eqref{solvterminal}. Since \(C_{X_0}(P)\) fixes \(f\), the group
\(H\) is nonabelian. For each prime \(r\) dividing \(|H|\), the number
of Sylow \(r\)-subgroups is prime to three, so \(P\) stabilizes one.
Such a choice for every prime generates \(H\) by divisibility.
Minimality therefore forces \(H\) to be an \(r\)-group.

The module \(H/\Phi(H)\) is irreducible under \(P\), since otherwise
complete reducibility would give two proper \(P\)-invariant subgroups
generating \(H\). The action is nontrivial by coprime action,
so \([H,P]=H\). Every characteristic abelian subgroup of \(H\)
is centralized by \(P\), hence by \([H,P]\), since \(x,x^p\)
induce the same action on it for \(x\in H,p\in P\).
If \(H\) has class \(c\ge3\), this makes the abelian characteristic
subgroup \(\gamma_{c-1}(H)\) central, a contradiction. Thus \(H\)
has class two. Write \(Z=Z(H)\). If \(H/Z\) has exponent \(r^e\)
with \(e\ge2\), the subgroup \(H^{r^{e-1}}\) is characteristic,
abelian and noncentral. This is impossible, so \(\Phi(H)\le Z\).
Irreducibility and \(P\)-centrality of \(Z\) give \(\Phi(H)=Z\).
The subgroup of \(r\)-multiples of \(H/H'\) is fixed by \(P\).
It also equals its commutator with \(P\), by applying multiplication
by \(r\) to \([H/H',P]=H/H'\), so it is trivial. We obtain
\begin{equation}\label{solvspecial}
               H'=Z=\Phi(H),\qquad H/Z\text{ elementary abelian}.
\end{equation}
Also \(Z\) is elementary abelian, since \([x,y]^r=[x^r,y]=1\).
This structural argument used only the nontrivial irreducible action
on the Frattini quotient and centralization by \(P\) of characteristic
abelian subgroups.

By Lemma~\ref{largecoprimeaction} and \eqref{solvterminal},
\(B=P/P_0\) has order three, where \(P_0=C_P(H)\).
Let \(R\) be the inverse image of \(P_0\) in \(U\) and \(L\) the
inverse image of \(HP\) in \(G\). Then \(R\triangleleft L\),
\(U\in\Syl_3(L)\), and \(L/R=H\rtimes B\).
The functional \(v=\lambda|_R\) on \(R/\Phi(R)\) is \(B\)-fixed
but not \(H\)-fixed, since its restriction to \(O\) is \(f\).
Its stabilizer \(Y\) in \(H\rtimes B\) contains
\(N_{H\rtimes B}(B)=C_H(B)B\). Indeed \(C_H(B)=C_H(P)\) lifts
to elements normalizing \(U\), which preserve \(\lambda|_U\)
by \eqref{solvterminal}. Thus \(B\) acts freely off the base point
on \((H\rtimes B)/Y\). If \(B\le gYg^{-1}\), Sylow conjugacy
gives \(y\in Y\) with \(gy\in N_{H\rtimes B}(B)\), whence \(g\in Y\).

Subtracting the sum of the coset translates from \(v\) now gives a
nonzero functional whose coset sum is zero. By the orbit argument
at the end of Lemma~\ref{local}, \(R/\Phi(R)\) has a simple factor
on which the generator of \(B\) is not quadratic.
In particular \(U/R\) maps faithfully to \(\operatorname{Out}(R)\),
so \(C_U(R)=Z(R)\). Its image is Sylow in the image of \(L\) there.
Theorem~\ref{allindexthree} gives \(U\to R\), contradicting
\eqref{solvterminal} since \(Q(R)\le O\).
This proves the first assertion.

Let \(K=O_{3'}(X_0)\). Since \(K\) fixes \(f\), normality gives
\(K\le\operatorname{core}_{X_0}(Y_0)\). Corollary~\ref{maxovergroup}
gives equality. If \(O_3(X_0/K)\ne1\), let \(J\) be its inverse image
and \(T=S_0\cap J\in\Syl_3(J)\). Then \(1\ne T\triangleleft S_0\)
and \(J=KT\). The Frattini argument gives \(X_0=K N_{X_0}(T)\).
The normalizer is proper since \(O_3(X_0)=1\), and contains \(S_0\),
so it also fixes \(f\), a contradiction.
Thus \(O_3(X_1)=1\), and \(O_{3'}(X_1)=1\) by the choice of \(K\).
The nontrivial group \(X_1\) therefore cannot be \(3\)-soluble,
proving the last assertion.
\end{proof}

\subsection{Weak closure and the size of \texorpdfstring{$P$}{P}}\label{sec:36}

\begin{thm}\label{weakfinal}
The subgroup \(P\) is weakly closed in \(S_0\) with respect to \(X_0\),
\(Y_0\) is the unique maximal subgroup of \(X_0\) containing \(P\), and
\[
                  \langle P,P^g\rangle=X_0\qquad(g\notin Y_0).
\]
If \(P\le Z(S_0)\), then \(Y_0\) is strongly \(3\)-embedded in \(X_0\).
Furthermore \(|P|\ge9\), with equality if \(P\) is cyclic.
\end{thm}
\begin{proof}
Suppose \(U^g\le S\). Then \(O\le U^g\).
At the first step of the restricted chain of Section~\ref{sec:35}
whose target did not contain \(U^g\), the witness would be contained
in \(O\). Restricting the step to \(U^g\) and conjugating back gives
a forbidden step in \eqref{solvterminal}. This uses the restriction
property of the full set of rules, with the automorphism data in (E)
transported along with the witness. Hence \(U^g=U\), proving weak closure.

Let \(U\le L<G\) and choose \(J\in\Syl_3(L)\) containing \(U\).
Take \(g\) with \(J^g\le S\). Then \(g\in N_G(U)\), and
\(D_{\mathrm f}(S)\le U\le J^g\), so
\(D_{\mathrm f}(J^g)=D_{\mathrm f}(S)\) by Theorem~\ref{Fplus}.
Consequently \(\lambda|_{J^g}\) extends to
\(N_{L^g}(D_{\mathrm f}(J^g))\) and hence to \(L^g\) by minimality.
Both \(L^g\) and \(g\) fix \(f\), so \(L\) fixes \(f\).
This proves the uniqueness assertion.
If \(P^g\le Y_0\), choose \(y\in Y_0\) with \(P^{gy}\le S_0\).
Then \(gy\in N_{X_0}(P)\le Y_0\), whence \(g\in Y_0\).
The assertion on generation follows.
If \(P\le Z(S_0)\) and \(1\ne J_0\le S_0\cap S_0^g\), both \(P,P^g\)
normalize \(J_0\). As \(O_3(X_0)=1\), this normalizer is proper and
\(g\in Y_0\). Applying Sylow conjugacy on each side to a \(3\)-subgroup
of \(Y_0\cap Y_0^g\) proves strong \(3\)-embedding.

\proofpart{A faithful completely reducible module.}
Take the direct sum \(\mathcal V\) of the \(G\)-composition factors of
\(A\) and \(E/A\) from Lemma~\ref{critA}, refining the filtration of
\(A\) in Lemma~\ref{isotype}. Every factor is an \(X_0\)-module.
A nonidentity \(3'\)-element in the kernel on \(\mathcal V\) would have
a \(3'\)-lift acting trivially on \(A,E/A\) by coprime action along
composition series. This contradicts Lemma~\ref{critA} and
\(C_G(O)=Z(O)\). Thus the kernel is a \(3\)-group and hence trivial.

\proofpart{Excluding order three.}
Suppose \(P=\langle t\rangle\) has order three. Then \(t\) acts
quadratically on every summand of \(\mathcal V\).
For factors of \(A\) this follows from (A). If there is a nonquadratic
factor of \(E/A\), refine a maximal chain of characteristic subgroups
of \(E\) between \(A\) and \(E\) to a \(G\)-composition series.
On some simple \(\Aut(E)\)-section the square of \(t-1\) is nonzero.
Since \(A=Z(E)\) and \([E,O]\le A\), rule (B) gives \(U\to O\),
contradicting \eqref{solvterminal}.

Some simple summand has insoluble image \(J=X_0/N\), since
\(\mathcal V\) is faithful and \(X_0\) is insoluble.
If \(N\nleq Y_0\), then \(NS_0=X_0\) by uniqueness, making \(J\)
a \(3\)-group. Hence \(N\le\operatorname{core}_{X_0}(Y_0)=\Phi(X_0)\)
and \(3\nmid |N|\). For \(g\notin Y_0\), the images of \(t,t^g\)
generate \(J\) and are quadratic on a faithful irreducible module.
By \cite[Lemma~2.1]{Chermak}, \(J\) is isomorphic to
\(\mathrm{SL}_2(3^n)\) or \(\mathrm{SL}_2(5)\).
Since \(|J|_3=|S_0|\ge9\), only the first possibility with \(n\ge2\)
remains.

Weak closure passes to the images in \(J\). If \(P^g\le S_0N\),
one can conjugate \(P^g\) into \(S_0\) by an element of \(N\)
using Sylow conjugacy in \(NS_0\), and then use weak closure in \(X_0\).
But on the upper unitriangular subgroup of \(\mathrm{SL}_2(3^n)\)
the diagonal torus acts by all nonzero squares on the parameter.
There are \((3^n-1)/2>2\) such squares, so each subgroup of order
three can be moved to another within the same Sylow subgroup.
This contradiction proves \(|P|\ge9\).

\proofpart{The cyclic case.}
Suppose \(P=\langle t\rangle\). On every \(U\)-invariant elementary
abelian section of \(A\) with trivial \(O\)-action, \(t\) is quadratic.
Otherwise the last three places of a long block give (A) with target
the inverse image of \(\langle t^3\rangle\). In particular \(t\) is
quadratic on \(\Omega_1(A\cap Z(O))\).
If \(E/A\) has a block of length \(k\ge7\), its last three places
are totally isotropic by \eqref{coprimeadjoint}, since \(2k-7\ge k\).
Their inverse image in \(E\) gives (A) with the same target.
Thus the blocks on \(E/A\) have length at most six, and
\((t-1)^6=0\) on \(\mathcal V\). Faithfulness gives \(t^9=1\),
which proves the assertion.
\end{proof}

\subsection{A permutation submodule}\label{sec:37}

\begin{thm}\label{nineorbit}
The restriction of \(V^*\) to \(S_0\) contains a transitive permutation
module of degree at least nine. In particular \(\dim_{\F} V\ge9\).
\end{thm}
\begin{proof}
Use the vector \(v\in V^*\) with stabilizer \(Y_0\) from
Corollary~\ref{maxovergroup}. In the left action of \(S_0\) on
\(X_0/Y_0\) only \(Y_0\) is fixed. Indeed \(S_0\le gY_0g^{-1}\)
implies \(gY_0g^{-1}=Y_0\) by uniqueness, and \(Y_0\) is self-normalizing
by maximality and its proper core.

There is no orbit of length three. Otherwise
\(J=S_0\cap gY_0g^{-1}\) has index three in \(S_0\) and in a Sylow
\(3\)-subgroup \(R\) of \(gY_0g^{-1}\) containing \(J\).
As \(J\ne1\) and \(O_3(X_0)=1\), its normalizer is proper.
This normalizer contains \(S_0,R\), so it lies in \(Y_0\).
Uniqueness of the maximal overgroup of \(R\) gives
\(gY_0g^{-1}=Y_0\), a contradiction.
The sum \(\sum_{gY_0}gv\) is zero since \(V^*\) is simple nontrivial.
The fixed point contributes \(v\ne0\), so some orbit \(\mathcal O\)
of size at least nine has nonzero sum. The map
\[
            \F[\mathcal O]\longrightarrow V^*,\qquad e_{gY_0}\mapsto gv
\]
is injective. A nonzero kernel would contain a nonzero fixed vector,
whereas the fixed space is spanned by the sum of the basis vectors.
\end{proof}

\subsection{Normalizer quotients}\label{sec:38}

Set \(K=\Phi(X_0)=O_{3'}(X_0)\) and write \(P_1,S_1,Y_1\)
for the images of \(P,S_0,Y_0\) in \(X_1=X_0/K\).
The subgroups \(P_1\le S_1\) are isomorphic to \(P\le S_0\).
As in the proof of Theorem~\ref{weakfinal}, \(P_1\) is weakly closed
in \(S_1\). Every proper subgroup containing \(P_1\) lies in \(Y_1\),
by taking its inverse image. Since \(Y_1\) has trivial core,
\begin{equation}\label{normalproduct}
          1\ne L\triangleleft X_1\quad\Longrightarrow\quad LP_1=X_1.
\end{equation}

\begin{thm}\label{reltest}
Let \(D\) be any \(3\)-subgroup of \(X_0\) normalized by \(P\) and
\(\widehat P=PD/D\). In \(N_{X_0}(D)/D\) the following hold.
\begin{enumerate}
\item \(\widehat P\) centralizes each abelian \(3'\)-subgroup it normalizes.
\item \(\Phi(\widehat P)\) centralizes every \(3'\)-subgroup normalized
by \(\widehat P\).
\end{enumerate}
The second assertion holds also for \(X_1,P_1\) in place of \(X_0,P\).
\end{thm}
\begin{proof}
Conjugate \(PD\) into \(S_0\). By weak closure the conjugating element
normalizes \(P\). Write \(R\) for the inverse image of \(D\) in \(G\)
and \(U'=UR\le S\), so that \(\widehat P=U'/R\).
Since \(O\le R\), we have \(C_G(R)=Z(R)\).
Any step \(U'\to J\) with \(R\le J<U'\) has its witness in
\(Q(J)\le O\) by Theorem~\ref{criticalfactor}. Thus it restricts to
a step from \(U\) with \(U/(U\cap J)\simeq U'/J\), contradicting
\eqref{solvterminal}. Lemma~\ref{isotype} applies to \(N_G(R)\)
with \(R\) in place of \(O\), since its proof needs only normality and
the centralizer condition. This proves the first assertion.

Suppose \(H\) is an \(r\)-subgroup normalized by \(\widehat P\),
where \(r\ne3\). Decompose \(H/\Phi(H)\) into irreducible
\(\mathbb F_r[\widehat P]\)-summands. For a summand \(W\) choose
a minimal \(\widehat P\)-stable subgroup \(J\) of its inverse image
mapping onto \(W\). Then \(J/\Phi(J)\simeq W\), since otherwise the
kernel of the induced surjection would have an invariant complement
whose inverse image contradicts minimality.
For a trivial summand \(\widehat P\) centralizes \(J\) by coprime action.
For a nontrivial summand, \(J\) is nonabelian by the first assertion,
every characteristic abelian subgroup of \(J\) is centralized by
\(\widehat P\), and \([J,\widehat P]=J\).
The argument giving \eqref{solvspecial} shows that
\(J'=Z(J)=\Phi(J)\) is elementary abelian.
If \(|\widehat P/C_{\widehat P}(J)|\ge9\), apply
Lemma~\ref{largecoprimeaction} to \(N_G(R),R,U',J\).
It gives a forbidden step. Thus
\begin{equation}\label{localJorder}
              [\widehat P:C_{\widehat P}(J)]=3
               \qquad\text{for a nontrivial summand}.
\end{equation}
This proves that \(\Phi(\widehat P)\) centralizes \(H/\Phi(H)\),
and hence \(H\). For a general \(3'\)-subgroup choose an invariant
Sylow subgroup for each prime divisor as before. They generate it.

Finally let \(D_1\le X_1\) be a \(3\)-subgroup normalized by \(P_1\).
Choose a \(P\)-stable Sylow \(3\)-subgroup \(D\) of its inverse image,
which is possible as the number of choices is prime to three.
It maps isomorphically onto \(D_1\). Sylow conjugacy in \(DK\)
allows any lift of an element of \(N_{X_1}(D_1)\) to be corrected by
an element of \(K\) to normalize \(D\). Consequently
\[
        N_{X_0}(D)/D \longrightarrow N_{X_1}(D_1)/D_1
\]
is onto with \(3'\)-kernel. The inverse image of a \(3'\)-subgroup
is a \(3'\)-group. Apply the second assertion to it and project,
using that a surjection of finite \(3\)-groups maps Frattini subgroups
onto Frattini subgroups.
\end{proof}

An abelian subgroup in the last quotient may have a nonabelian
inverse image. The next argument handles this case. We record explicitly
the index-three application used here and below.

\begin{lem}\label{indexthreelocal}
Suppose \(O\le R<U'\le S\), \([U':R]=3\), \(R\triangleleft L\le G\)
and \(U'\in\Syl_3(L)\). Assume \(U'=UR\).
Every elementary abelian \(L\)-chief factor inside \(R\) is quadratic
for \(U'/R\).
\end{lem}
\begin{proof}
Here \(C_{U'}(R)=Z(R)\), so \(U'/R\) embeds as a Sylow subgroup
of the image of \(L\) in \(\operatorname{Out}(R)\).
A nonquadratic factor would occur in a refinement of the lower
central series of \(R\), by the Jordan--H\"older theorem for groups
with operators. Apply the lower central series argument in
Theorem~\ref{allindexthree}, starting with the last term whose quotient
has a nonquadratic simple factor. This gives \(U'\to R\).
The witness is in \(Q(R)\le O\), so restriction to \(U\) contradicts
\eqref{solvterminal}.
\end{proof}

\begin{cor}\label{outerD}
Let \(D_1\) be a \(3\)-subgroup of \(X_1\) normalized by \(P_1\).
If \(A_1\le N_{X_1}(D_1)/D_1\) is an abelian \(3'\)-group normalized
by \(P_1D_1/D_1\), then
\[
                        [P_1D_1/D_1,A_1]=1 .
\]
\end{cor}
\begin{proof}
Choose \(D\) as in the last paragraph of Theorem~\ref{reltest},
and conjugate \(PD\) into \(S_0\) by an element of \(N_{X_0}(P)\),
transporting \(D_1,A_1\) at the same time.
Use the notation \(R,U',\widehat P\) of that proof.
Let \(A_2\) be the full inverse image of \(A_1\) in \(N_{X_0}(D)/D\).
It is a \(3'\)-group. For each prime dividing its order, choose a
\(\widehat P\)-stable Sylow subgroup. For every irreducible summand
of the corresponding Frattini quotient take a minimal lift \(J\)
as in Theorem~\ref{reltest}. These lifts generate the chosen
Sylow subgroup. For trivial summands \(\widehat P\) centralizes \(J\).
For a nontrivial one we have \([J,\widehat P]=J\), and
\(P_2=C_{\widehat P}(J)\) has index three by \eqref{localJorder}.
We prove that the image of \(J\) in \(A_1\) is trivial.

Let \(R_2\) be the inverse image of \(P_2\) in \(U'\) and \(L\)
the inverse image of \(J\widehat P\) in \(N_G(R)\).
Then \(R_2\triangleleft L\), \(U'\in\Syl_3(L)\),
\(U'=UR_2\), and \(L/R_2\simeq J\rtimes C_3\).
The faithful \(X_1\)-module \(V\) is an \(L\)-invariant section
of \(O\le R_2\). On every simple \(L\)-factor of \(V\), \(R_2\)
acts trivially. Hence \(J\) acts through its image in \(A_1\),
since lifts of elements in the projection kernel have image in
\(D_1\) in \(X_1\), and \(R\le R_2\) maps onto \(D_1\).
If the image of \(J\) in \(A_1\) is nontrivial, take a Hall \(3'\)-complement
to \(R_2\) in the inverse image of \(J\) under \(L\to L/R_2\).
It acts nontrivially on \(V\) by faithfulness, hence on a simple
\(L\)-factor by coprime action. Extend scalars to an algebraic closure
and decompose this factor into weight spaces for the abelian image
of \(J\). Any nontrivial weight has orbit of length three under the
complementary \(C_3\), since a fixed weight would kill
\([J,\widehat P]=J\). The generator therefore has nonzero quadratic
difference on this factor, also over the ground field. This contradicts
Lemma~\ref{indexthreelocal} applied to \(R_2,U',L\).
\end{proof}

\section{Reduction to almost simple groups}

\subsection{Alternating groups and a projective linear group}\label{sec:39}

\begin{cor}\label{largealt}
In the almost simple alternative of Corollary~\ref{maxovergroup},
if \(X_1\) is alternating, it must be \(A_6\).
\end{cor}
\begin{proof}
By \cite[Theorem~2(i)]{BBGT} at the prime three, the other possibilities
are \(A_{3^n+1}\) and \(A_9\), subject to the conditions there.
Realize the Sylow group on \(m=3^{n-1}\) or \(m=3\) blocks of size
three, respectively, with one extra fixed point in the first case.
The base \(D_1=C_3^m\) is normalized by \(P_1\).
In \(N_{X_1}(D_1)/D_1\) the products of transpositions internal to an
even number of blocks form an elementary abelian \(2\)-group invariant
under \(P_1D_1/D_1\). Corollary~\ref{outerD} gives centralization.
The block permutation action on this even-weight space is faithful
for \(m\ge3\), since fixing every two-element subset forces the
identity. Hence \(P_1\le D_1\).
The unique maximal overgroup of \(S_1\) is the extra point stabilizer
in the first case and the partition stabilizer in the second.
The setwise stabilizer of the first block is proper and contains \(P_1\),
but can move the extra point in the first case and destroy the partition
of the other two blocks in the second. This contradicts uniqueness.
\end{proof}

\begin{cor}\label{pglfour}
We cannot have \(X_1\simeq\operatorname{PGL}_3(4)\).
\end{cor}
\begin{proof}
Let \(\omega\) generate \(\mathbb F_4^\times\), and use a basis
\(e_0,e_1,e_2\) indexed modulo three. Define
\(de_i=\omega^i e_i\) and \(se_i=e_{i+1}\).
Their projective images generate an elementary abelian group \(D_1\)
of order nine, since \(ds=\omega sd\). It lies in
\(\mathrm{PSL}_3(4)\), whose \(3\)-part is nine, while
\(|\operatorname{PGL}_3(4)|_3=27\).

In the projective group \(C_{X_1}(D_1)=D_1\).
For a lift centralizing \(d,s\) up to scalars, correct the two scalars
by powers of \(d,s\). A matrix commuting with both is scalar.
Put \(N_1=N_{X_1}(D_1)\). The action of \(N_1/D_1\) preserves the
nondegenerate alternating commutator form on matrix lifts, so embeds
in \(\mathrm{SL}_2(3)\). The matrix \(\operatorname{diag}(\omega,1,1)\)
fixes \(d\) and takes \(s\) to a nontrivial power of \(d\) times \(s\)
up to scalars. The invertible matrix \((\omega^{ij})_{0\le i,j\le2}\)
interchanges \(d,s\) and inverts one. Together these actions give
elementary transvections in both directions, so
\(N_1/D_1\simeq\mathrm{SL}_2(3)\).
Choose \(D_1\le S_1\), so \(D_1=S_1\cap\mathrm{PSL}_3(4)\).
By \eqref{normalproduct}, \(P_1\) projects onto the outer quotient,
and \(|P_1D_1/D_1|=3\).

Take \(D,R,U'\) as in Section~\ref{sec:38}. We can take \(D\)
inside \(S_0\) by the isomorphism \(S_0\simeq S_1\).
The map \(L=N_G(R)\to N_1\) is onto and its induced map
\(L/R\to N_1/D_1\) has \(3'\)-kernel.
Thus \(U'\in\Syl_3(L)\) and \([U':R]=3\).
Lemma~\ref{indexthreelocal} applies, so every simple \(L\)-factor of
\(V\) is quadratic. These factors are modules for \(N_1/D_1\),
since \(V\) is an \(X_1\)-module and \(D_1\) acts trivially on
the simple factors.

Lift the normal quaternion subgroup of \(N_1/D_1\) isomorphically
to \(Q\le N_1\) by Schur--Zassenhaus.
Over \(\F\) the irreducible \(Q\)-types are the four linear characters
and the natural two-dimensional module, as follows also by summing
squares of the degrees. The three nontrivial linear characters are
permuted cyclically by an element of order three in
\(\mathrm{SL}_2(3)\), so their occurrence would contradict quadratic
action. Semisimplicity on \(Q\) therefore gives
\[
                      C_V(x)=C_V(x^2)\qquad(x\in Q,\ |x|=4).
\]
On the natural module \(x^2\) acts as \(-1\), and on the trivial
module both elements act trivially.

All elements of order four in \(X_1\) are conjugate, since a lift with
fourth power one exists and must have a single unipotent block of size
three. Hence the equality holds for all of them.
Returning to matrix indices \(1,2,3\), put
\[
             x_c=1+e_{12}+e_{23}+ce_{13},\qquad z=1+e_{13},
                       \qquad c\in\mathbb F_4 .
\]
Since \(x_c^2=z\), all \(x_c\) fix \(C_V(z)\) pointwise, and so do
their quotients \(1+ce_{13}\), forming a four-group \(J\).
Its nonidentity elements are conjugate, so their fixed spaces
all equal \(C_V(J)\). Every linear character of \(J\) kills some
nonidentity element, so complete reducibility forces \(J\) to act
trivially. This contradicts faithfulness.
\end{proof}

\subsection{A single component}\label{sec:40}

\begin{thm}\label{onecomponent}
The group \(X_1\) is almost simple. With \(T\) its socle, \(X_1=TP_1\)
and \(X_1/T\) is a \(3\)-group.
\end{thm}
\begin{proof}
By Corollary~\ref{maxovergroup} and Theorem~\ref{solvpprime}
it suffices to exclude a normal subgroup
\(L=T_1\times\cdots\times T_m\) with \(m>1\) isomorphic nonabelian
simple factors permuted transitively by \(S_1\).
Equation~\eqref{normalproduct} implies transitivity of \(P_1\) too.
Put
\[
 D_1=S_1\cap L=\prod_i R_i,\qquad R_i\in\Syl_3(T_i),\qquad
 N_L(D_1)/D_1=\prod_i H_i,\quad H_i=N_{T_i}(R_i)/R_i .
\]
All the \(R_i\) are nontrivial since \(O_{3'}(X_1)=1\).
By Guralnick, Malle and Navarro \cite[Corollary~1.2]{GMN},
a nontrivial Sylow subgroup of odd order in a nonabelian simple group
is not self-normalizing. Each \(H_i\) is therefore a nontrivial
\(3'\)-group.

Choose a prime \(r\mid |H_1|\). The stabilizer of \(T_1\) in \(P_1\)
fixes a Sylow \(r\)-subgroup of \(H_1\), since the number of such
subgroups is prime to three. Transport its nontrivial centre \(A_1\)
to the other \(H_i\) by \(P_1\), obtaining subgroups \(A_i\)
independent of the choices of transporters.
Then \(\prod_i A_i\) is an abelian \(3'\)-subgroup of
\(N_{X_1}(D_1)/D_1\) normalized by \(P_1D_1/D_1\).
Corollary~\ref{outerD} gives pointwise centralization, impossible
for a transitive permutation of more than one nontrivial factor.
This proves almost simplicity. The last assertion follows from
\eqref{normalproduct}.
\end{proof}

\subsection{Linear groups of degree two in cross characteristic}\label{sec:41}

We now use the classification in \cite[Theorem~2]{BBGT}. We follow
the conventions for exceptional isomorphisms in
\cite[Remark~9.2(a)]{BBGT}. Throughout,
\(Y_1\) is the unique maximal subgroup containing \(S_1\), and it
contains every proper subgroup containing \(P_1\).

\begin{thm}\label{cycpsl}
If \(T=\mathrm{PSL}_2(q)\) with \(3\nmid q\), the only possibility
left by the following argument is \(q=8\), \(X_1=T\rtimes C_3\).
\end{thm}
\begin{proof}
By \cite[Table~B]{BBGT} in this realization of the socle,
\(3\mid q+1\) and \(Y_1\) is the normalizer of a nonsplit torus.
A Sylow \(3\)-subgroup of \(T\) is cyclic. Put \(d=(2,q-1)\).

\proofpart{The simple group.}
Assume \(X_1=T\). Then \(P=\langle t\rangle\) has order nine by
Theorem~\ref{weakfinal}. Its proof shows that the Jordan blocks of
\(t\) on the faithful completely reducible module \(\mathcal V\)
have length at most six. Hence
\[
                         (t^3-1)^2=(t-1)^6=0 .
\]
We show that two conjugates of the image of \(t^3\) generate \(T\).

View \(F=\mathbb F_{q^2}\) as a plane over \(\mathbb F_q\).
Put \(P_1\) in the projective image of the norm-one group and choose
a norm-one element \(c\) of order nine mapping to a generator of
\(P_1\). Use the same letter for multiplication by \(c\).
Consider the \(\mathbb F_q\)-linear transformation
\[
       a(z)=\alpha z+\beta z^q,\qquad
       \operatorname{Tr}(\alpha)=\operatorname{Tr}(\alpha^q c)=-1,\qquad
       \operatorname{Nm}(\beta)=\operatorname{Nm}(\alpha)-1 ,
\]
with trace and norm to \(\mathbb F_q\). The two trace conditions are
independent since \(c\notin\mathbb F_q\), and the norm is onto.
In the coordinates \((z,z^q)\) over \(F\) the matrix has rows
\((\alpha,\beta)\) and \((\beta^q,\alpha^q)\). Thus \(\det a=1\)
and both \(a\) and \(b=a^{-1}c\) have trace \(-1\).
Their characteristic polynomial is \(X^2+X+1\), so both have order
three. Their images are conjugate to the image of \(t^3\), as every
subgroup of order three is conjugate to the unique such subgroup of
\(S_1\) and the torus normalizer induces inversion.

The product of the images generates \(P_1\). If the two images
generated a proper subgroup, both would belong to \(Y_1\), and hence
to its torus since the quotient has order two. Their product would
then have order at most three. Thus they generate \(T\).
Lift them to conjugates of \(t^3\) in \(X_0\). These generate \(X_0\)
because they do so modulo \(\Phi(X_0)\).
As in Theorem~\ref{weakfinal}, some simple summand of \(\mathcal V\)
has insoluble image with kernel in \(\Phi(X_0)\).
Both generators act quadratically, so by \cite[Lemma~2.1]{Chermak}
the image is \(\mathrm{SL}_2(3^n)\) or \(\mathrm{SL}_2(5)\).
Neither contains an element of order nine, whereas the image of
\(t\) has order nine.

\proofpart{Field automorphisms.}
If \(X_1>T\), only field automorphisms of \(3\)-power order occur
in the outer image. Write \(q=q_0^3\). Let \(C\) be the nonsplit
torus in \(T\) of order \((q+1)/d\). We may take \(S_1\) in
\(N_{X_1}(C)\), since these tori are conjugate and \(N_T(C)\)
contains a Sylow \(3\)-subgroup of \(T\).
By \(TP_1=X_1\), some \(s\in P_1\) maps to a generator of the outer
subgroup of order three. On \(C\) it acts by the power \(\pm q_0\)
or its inverse. Indeed \(z\mapsto z^{q_0}\) on \(F\) gives the
semilinear map, and a linear torus normalizer can only preserve or
invert the torus. Since \(q_0\equiv-1\pmod3\), the sign must be
negative for a \(3\)-element, which centralizes the subgroup of
order three. Applying Corollary~\ref{outerD} with \(D_1=1\)
to the \(3'\)-part of \(C\) gives \(|C|_{3'}\mid q_0+1\).
But
\[
           |C|_{3'}=\frac{(q_0+1)_{3'}}{d}
                         \frac{q_0^2-q_0+1}{3},
           \qquad (q_0^2-q_0+1)_3=3 .
\]
The odd integer \((q_0^2-q_0+1)/3\) must divide \(d\), so it equals
one. Thus \(q_0=2\) and \(q=8\).
\end{proof}

\subsection{The Frattini kernel and the field extension of \texorpdfstring{$\mathrm{PSL}_2(8)$}{PSL(2,8)}}
\label{sec:42}

\begin{lem}\label{oddcent}
The Hall subgroup of odd order of \(K=\Phi(X_0)\) is central in \(X_0\).
For \(F=O_2(K)\) we have \(F'\le Z(X_0)\).
Every nontrivial irreducible \(\mathbb F_2[P]\)-summand of \(F/\Phi(F)\)
has dimension two and admits a \(P\)-invariant lift \(Q_8\)
on which \(P\) induces a group of order three.
\end{lem}
\begin{proof}
The group \(K\) is nilpotent. For \(r\mid |K|\) take a minimal
\(P\)-invariant lift \(J\) of a nontrivial irreducible summand in
the Frattini quotient of \(O_r(K)\) as in Theorem~\ref{reltest}
with \(D=1\). Then \(P_2=C_P(J)\) has index three in \(P\),
\(J'=Z(J)=\Phi(J)\) is elementary abelian, and \([J,P]=J\).
Let \(R_2\) be the inverse image of \(P_2\) in \(U\) and \(L\)
the inverse image of \(JP\) in \(G\), so \(L/R_2=J\rtimes C_3\).
By Lemma~\ref{indexthreelocal} every simple \(L\)-factor of \(R_2\)
is quadratic. On at least one such factor \(J\) acts nontrivially.
Indeed \(O\le R_2\), and the faithful module \(\mathcal V\) of
Section~\ref{sec:36} is a sum of sections of \(O\).
Restriction to \(L\) and refinement preserve nontrivial \(J\)-action
on some factor by coprime action.

In the image on this factor the element of order three is outside
the normal \(3\)-core. Otherwise it would centralize the image of the
normal \(r\)-subgroup \(J\), contrary to \([J,P]=J\).
By \cite[Lemma~2.4(a)]{Chermak} this image contains
\(\mathrm{SL}_2(3)\), so \(r=2\).
For odd \(r\), coprime action therefore gives centralization of
\(O_r(K)\) by \(P\). The conjugates of \(P\) generate \(X_0\),
since their normal closure contains \(P\) and cannot be contained
in \(Y_0\) by Theorem~\ref{weakfinal}. This proves the first assertion.
If \(F\) has class \(c\ge3\), then \(\gamma_{c-1}(F)\) is abelian
normal in \(X_0\) and hence central by Theorem~\ref{centralnormal},
a contradiction. Thus \(F\) has class at most two, and \(F'\)
is central in \(X_0\) by the same theorem.

The nontrivial irreducible \(\mathbb F_2[C_3]\)-module has dimension
two. Consequently the lift \(J\) for \(r=2\) is generated by two
elements, and its derived subgroup is generated by their commutator,
of order two. Thus \(|J|=8\), and the existence of an automorphism
of order three forces \(J\simeq Q_8\).
\end{proof}

\begin{lem}\label{threedirections}
Suppose \(P\simeq C_3^2\). There cannot be three \(P\)-invariant
quaternion subgroups \(J_i\simeq Q_8\) of \(F=O_2(K)\) with a common
centre and with three distinct lines as the kernels of the respective
actions of \(P\).
\end{lem}
\begin{proof}
By Lemma~\ref{oddcent} the commutator of distinct \(J_i,J_j\)
induces a \(P\)-invariant bilinear pairing of \(J_i/Z(J_i)\) and
\(J_j/Z(J_j)\) with central values. The simple modules have different
kernels, so the pairing is zero. Thus \(J=\langle J_1,J_2,J_3\rangle\)
is the central product of the three quaternion groups. Indeed an
element of the kernel of the multiplication map from the direct product
commutes with each factor and so belongs to the centre.

Let \(z_0\) be their common central involution. If \(z_0\) acts
nontrivially on a layer of \(A\) from Lemma~\ref{isotype}, take
that layer and the zero pairing. Otherwise take \(E/A\) and the
commutator pairing with values in \(\Omega_1(A\cap Z(O))\).
The involution acts nontrivially there by faithfulness of
\(\mathcal V\). In this second case \(J\) acts trivially on each
layer of \(A\). Otherwise its abelian image, a quotient of
\(J/\langle z_0\rangle\), would not be centralized by \(P\),
since \([J,P]=J\). The isotypic-component argument of
Lemma~\ref{isotype} would give a step by (A).
Thus the pairing here is also \(J\)-invariant.

On the \((-1)\)-eigenspace of \(z_0\), the unique simple \(J\)-type
is the tensor product \(N_1\otimes N_2\otimes N_3\) of the natural
modules of the three factors. This follows from the list of quaternion
types used in Corollary~\ref{pglfour}. Each action of \(P\) on \(N_i\)
is realized by a cyclic group of order three in \(\mathrm{SL}_2(3)\).
As in Lemma~\ref{largecoprimeaction}, taking a fixed vector in the
multiplicity space gives a \(P\)-stable copy of this tensor product.
The pairing there is the product of the three determinant forms
times a fixed vector, by absolute irreducibility on each factor.

Choose bases \(u_i,v_i\) in which \(s\in P\) fixes \(u_i\) and takes
\(v_i\) to \(v_i+\ell_i(s)u_i\).
Rescaling basis vectors, we can take \(\ell_3=\ell_1+\ell_2\).
Suppress tensor signs and put
\[
            m=u_1v_2v_3+v_1u_2v_3-v_1v_2u_3,\qquad e=u_1u_2u_3.
\]
Writing \(a=\ell_1(s)\), \(b=\ell_2(s)\) and \(\Delta_s=s-1\), we get
\[
\begin{aligned}
 \Delta_s m&=a v_1u_2u_3+b u_1v_2u_3+(a+b)u_1u_2v_3+(a-b)^2e,\\
 \Delta_s^2m&=2(a-b)^2e .
\end{aligned}
\]
The pairing of \(m\) with \(\Delta_s m\) vanishes, as its linear
terms give \(a+b-(a+b)\). All the differences also pair to zero
with one another. Hence \(M=\F[P]m\) is totally isotropic.
For \(P_2=\ker(\ell_1-\ell_2)\), the space \([M,P_2]\) is spanned by
\(v_1u_2u_3+u_1v_2u_3-u_1u_2v_3\), since this vector is fixed by \(P\).
The image of \(e\) in \(M/[M,P_2]\) is nonzero, so this quotient
contains a regular module for \(P/P_2\). Its abelian witness, either
the inverse image of \(M\) in \(E\) or \(A\) itself, gives a step
by (A), contrary to \eqref{solvterminal}.
\end{proof}

\begin{thm}\label{psleight}
The group \(X_1\) cannot be \(\mathrm{PSL}_2(8){:}3\).
\end{thm}
\begin{proof}
Let \(a\) generate the norm-one group of \(\mathbb F_{64}\) over
\(\mathbb F_8\), acting by multiplication, and realize a field
automorphism \(t\) by the fourth power map. We may take
\[
       S_1=\langle a,t\rangle,\qquad |a|=9,\quad |t|=3,
             \qquad tat^{-1}=a^4,\quad z=a^3 .
\]
Use the same notation in \(S_0\simeq S_1\).
The group \(P_1\) maps onto the outer quotient and has order at least
nine. If cyclic of order nine it is \(\langle a^i t\rangle\) for
\(3\nmid i\). The eighth power map induces inversion on \(a\)
and commutes with \(t\), moving this subgroup to another subgroup
of \(S_1\), contrary to weak closure. Thus \(P_1=S_1\) or
\(P_1=\langle z,t\rangle\), since \((a^i t)^3=a^{3i}\).

\proofpart{The Frattini kernel.}
If \(P=S_0\), then \(z\in\Phi(P)\) centralizes \(K\) by
Theorem~\ref{reltest}. If \(P=\langle z,t\rangle\) and \(z\)
does not centralize \(K\), Lemma~\ref{oddcent} and coprime action
give a quaternion lift with action kernel not containing \(z\).
Conjugate this lift by \(1,a,a^2\). Conjugation by \(a\) fixes \(z\)
and multiplies \(t\) by a nontrivial power of \(z\), giving three
different kernels. The three centres coincide since they lie in
\(F'\le Z(X_0)\). This contradicts Lemma~\ref{threedirections}.

The normal closure of \(z\) in \(X_0\) therefore centralizes \(K\)
and maps onto \(T\). Its last derived subgroup \(D\) is perfect,
\(D/(D\cap K)\simeq T\), and \(D\cap K\le Z(D)\).
The multiplier of \(T\) is trivial \cite[entry for \(\mathrm L_2(8)\)]{Atlas},
so \(D\simeq T\). Since \(D\langle t\rangle\) maps onto the
Frattini quotient, it equals \(X_0\), and comparison of orders gives
\(K=1\).

\proofpart{The simple modules.}\label{L28modules}
The \(3\)-regular classes of \(X_1\) are \(1,2\mathrm A,7\mathrm A\).
Indeed inversion and field automorphisms act transitively on the
nontrivial eigenvalues of elements of order seven in \(T\).
Thus there are three simple modules over an algebraic closure \(k\)
of \(\F\). Besides the trivial module, one is the seven-dimensional
augmentation module of the nine-point projective line modulo
the constants. It is already absolutely irreducible on
\(B=2^3{:}7\le T\), a point stabilizer. On restriction to the
translation group its seven nontrivial characters occur once each
and are permuted transitively by the complement.

The third module is \(\operatorname{Ind}_B^{X_1}\theta\) for a
nontrivial linear character of the quotient of order seven. Its
dimension is \(27\) and it is projective since \(3\nmid |B|\).
Mackey's formula, using the three field automorphism cosets and the
two Bruhat double cosets in each, gives endomorphism dimension one.
Indeed on the torus of order seven one compares the powers
\(\pm1,\pm2,\pm4\), and only the identity double coset contributes.
The module is therefore indecomposable projective and simple.
For a group algebra the head and socle of an indecomposable projective
module are isomorphic by symmetry of the algebra. If it were not simple,
the map through the head to the socle would give a nonzero noninvertible
endomorphism. The three dimensions are distinct, so Frobenius fixes
each isomorphism class and each module is defined over \(\F\).
See also the
\href{https://brauer.maths.qmul.ac.uk/Atlas/v3/matrep/L28d3G1-f3r7B0}{degree seven}
and \href{https://brauer.maths.qmul.ac.uk/Atlas/v3/matrep/L28d3G1-f3r27B0}{degree twenty-seven}
entries of \cite{AtlasRep}.

\proofpart{Regular sections.}
The projective module restricts to a free module on \(S_1\) and hence
on \(P_1\). For the seven-dimensional module number the points by the
cycle of \(a\), with a fixed point of \(t\) as origin.
The module is
\[
          x\F[x]/(x^8),\qquad x=a-1,\qquad
          t:x\longmapsto x+x^3+x^4 .
\]
For \(P_1=S_1\) the section \((x^3)/(x^6)\) is regular modulo
\(\langle z,t\rangle\). For \(P_1=\langle z,t\rangle\) put \(m=x\).
Then
\[
 (z-1)^2m=x^7,\quad (t-1)m=x^3+x^4,\quad
 (z-1)(t-1)m=(t-1)^2m=x^6+x^7 .
\]
Consequently \((t-1)\F[P_1]m\) is spanned by \(x^3+x^4,x^6+x^7\)
and misses \(x^7\). The quotient of \(\F[P_1]m\) by this subspace
contains a regular module for \(P_1/\langle t\rangle\).

\proofpart{Returning to \(O\).}
Every simple factor of \(A\) is trivial, since either nontrivial type
would give (A) by the preceding calculation.
By faithfulness of \(\mathcal V\), \(E/A\) has a nontrivial simple
factor. Choose a minimal \(X_1\)-submodule \(W\) containing such a
factor. Then \(W\) has a nontrivial simple quotient \(W/W_0\) with
all composition factors of \(W_0\) trivial. It has no trivial quotient,
since its kernel would contradict minimality.
If \(\beta(W,W)\ne0\), project the span of the values onto a simple
quotient. This quotient comes from \(A\), hence is trivial.
The resulting nonzero invariant alternating form vanishes on
\(W\times W_0\), since \(\operatorname{Hom}_{X_1}(W,W_0^*)=0\).
It induces a nonzero invariant alternating form on the odd-dimensional
simple module \(W/W_0\). Its radical must be zero, impossible.
Thus \(W\) is totally isotropic. Its abelian inverse image in \(E\)
and the regular section of the simple quotient give (A), again a
contradiction.
\end{proof}

\subsection{The other classical groups in cross characteristic}\label{sec:44}

\begin{thm}\label{classcross}
Among the classical groups in \cite[Table~B]{BBGT} whose defining
characteristic differs from three, only the socle
\(\mathrm{PSU}_3(8)\) remains.
\end{thm}
\begin{proof}
The notation \(r_i\) in that table requires \(q\) to have multiplicative
order \(i\) modulo \(r\). At \(r=3\) only \(i=1,2\) occur.
After Theorems~\ref{cycpsl} and~\ref{psleight}, the remaining entries
to check are the linear and unitary groups of degree three,
\(\mathrm{Sp}_6(2)\) and \(\Omega_7(q)\).
By Theorem~\ref{onecomponent} the outer quotient is a \(3\)-group.

\proofpart{Degree three.}
Write \(\varepsilon=1\) in the linear case and \(-1\) in the unitary
case, so \(3\mid q-\varepsilon\). Corollary~\ref{pglfour} excludes
the exceptional entry \(\operatorname{PGL}_3(4)\).
In the other cases \(Y_1\) stabilizes an unordered decomposition
into three lines, mutually orthogonal in the unitary case.
We may take \(S_1\) in this monomial group.
In particular \(S_1\) normalizes
\[
              A=\{\operatorname{diag}(a,b,(ab)^{-1})
                           \mid a,b\in C_{(q-\varepsilon)_{3'}}\},
\]
using norm-one scalars in the unitary case. This is the \(3'\)-part
of the diagonal group of determinant one. It maps isomorphically
into \(T\), since the projective kernel has order three.
If \((q-\varepsilon)_{3'}>1\), take \(a\ne1\).
The position of the unique entry equal to one in
\(\operatorname{diag}(a,a^{-1},1)\) and in each of its cyclic
permutations must be fixed by \(P_1\), by Corollary~\ref{outerD}
with \(D_1=1\). Indeed \(P_1\) centralizes the projective image of
\(A\), and the diagonal lifts in \(A\) are unique. The assertion
therefore holds also for semilinear elements.

Now a single line stabilizer contains \(P_1\) but is proper and
not contained in \(Y_1\). In the linear case use an elementary
transvection on the other two coordinates. In the unitary case
take a matrix on them with columns \((a,b)^{\mathsf T}\) and
\((-b^q,a^q)^{\mathsf T}\), choosing \(ab\ne0\) and
\(a^{q+1}+b^{q+1}=1\) by surjectivity of the norm.
This contradicts uniqueness.
If \(q-\varepsilon\) is a power of three, then \(q\) is even.
The field-degree conditions in Table~B leave only \(q=2^{3^a}\)
with \(a\ge1\) and \(\varepsilon=-1\), after the nonsimple small
parameters are discarded. For \(u=2^{3^{a-1}}\) we have
\(q+1=(u+1)(u^2-u+1)\). If \(a\ge2\), the second factor exceeds
three and has \(3\)-part three. Thus \(q=8\).

\proofpart{The symplectic group.}
There is no outer automorphism of order three of \(\mathrm{Sp}_6(2)\).
Decompose the natural module into three mutually orthogonal
nondegenerate symplectic planes. A rotation of order three on each
plane gives \(D_1=C_3^3\), which together with a cyclic permutation of
the planes generates a Sylow group \(S_1\) of order \(3^4\).
In \(N_T(D_1)/D_1\) the independent inversions on the three planes
give an \(S_1\)-invariant \(C_2^3\). By Corollary~\ref{outerD},
\(P_1\) cannot permute the three inversions, so \(P_1\le D_1\).
Each plane stabilizer must lie in \(Y_1\). Therefore \(Y_1\) contains
every transvection \(t_v:x\mapsto x+(x,v)v\) supported on at most
two planes. If \(v=v_1+v_2+v_3\) has all components nonzero, choose
\(w_2\) on the second plane with \((w_2,v_2)=1\).
Set \(a=v_1+w_2\) and \(b=v_2+w_2+v_3\). Then \(t_a t_b t_a=t_v\).
Thus \(Y_1\) contains all symplectic transvections, which generate \(T\),
a contradiction.

\proofpart{The odd orthogonal group.}
Here \(q\) is odd and \(q\equiv-1\pmod3\).
Decompose the natural space orthogonally into three isometric anisotropic
planes and a nonsingular line \(L\). The field degree is odd, so the
decomposition can be taken over the prime field.
The \(3\)-parts of the plane rotation groups \(C_{q+1}\), together
with a cyclic permutation of the planes, give a Sylow subgroup of
\(T\), since
\[
              |T|_3=((q^2-1)(q^4-1)(q^6-1))_3=3(q+1)_3^3 .
\]
The outer \(3\)-group consists of field automorphisms, so \(S_1\)
can be taken to preserve the decomposition. By Table~B the stabilizer
of \(L\) is \(Y_1\), with \(L^\perp\) of minus type in dimension six.

The transformations acting as \(-1\) on two of the three planes and
as the identity elsewhere, together with the identity, form an
\(S_1\)-invariant \(C_2^2\) in \(T\). Indeed they are commutators
in \(\mathrm{SO}_7(q)\) of negation on one plane and the interchange
of two planes. Corollary~\ref{outerD} forces \(P_1\) to preserve
each plane. A plane stabilizer is proper but contains
\(\Omega_5(q)\) on the orthogonal complement, which does not
preserve \(L\). This is again impossible.
\end{proof}

\subsection{Tori and root groups in the exceptional cases}\label{sec:45}

\begin{thm}\label{exceptionaltorus}
If \(T=G_2(q)\) with \(q>2\), or \(T={}^3D_4(q)\), then
\[
          T=G_2(8),\quad |X_1:T|\mid3,\qquad
          \text{or}\qquad X_1=T={}^3D_4(8).
\]
\end{thm}
\begin{proof}
Write \(q=p^f\). By \cite[Propositions~7.3, 7.4 and Table~C]{BBGT},
\(p\ne3\) and \(f\) is a power of three, possibly one.
Choose \(\epsilon\in\{1,-1\}\) with \(q\equiv\epsilon\pmod3\).
Use \(\mathrm{SL}_3^\epsilon(q)\) to denote \(\mathrm{SL}_3(q)\)
and \(\mathrm{SU}_3(q)\), respectively. The relevant overgroup data are
\[
\begin{array}{c|l}
 T&Y_1\cap T\\ \hline
 G_2(q)&\mathrm{SL}_3^\epsilon(q).2\\
 {}^3D_4(q)&\text{a group of order }2(q^2+\epsilon q+1)
                                  |\mathrm{SL}_3^\epsilon(q)|.
\end{array}
\]
For the second row see also \cite[Sections~12.2.2, 15.4.2 and
Appendix~C.1]{Schulte}. The outer groups are cyclic of orders \(f\)
and \(3f\), generated by field automorphisms
\cite[Propositions~11.14 and 15.9]{Schulte}. See also
\cite[Propositions~4.8 and 5.4]{Schulte16}.

\proofpart{A convenient torus.}
Use the simply connected algebraic group \(\mathbf G\), its root
groups \(X_\alpha\) and a standard maximal torus \(\mathbf B\).
Write \(\rho_m\) for the standard Frobenius map raising parameters
to the \(m\)th power. For \(G_2\) set \(\tau=1\).
For \(D_4\) let \(\tau\) cycle the outer nodes \(1,3,4\), with
central node \(2\). Both Weyl groups contain \(-1\).
Take a representative \(n\) of \(\epsilon\,1\) defined over the
prime field by using the standard representatives of simple
reflections. Put
\[
 F_0=\tau\rho_q,\qquad F=\operatorname{Int}(n)F_0,\qquad
 T=\mathbf G^F,\qquad B=\mathbf B^F ,
\]
where \(\operatorname{Int}(n)(x)=nxn^{-1}\).
The inner twist does not change the isomorphism type of the fixed
point group. For Lang--Steinberg and the torus construction see
\cite[Theorem~1.4.8 and paragraph~1.6.19]{GeckMalle}.
The finite fixed point groups of the simply connected groups in
these cases are centreless.

The simple coroots give coordinates on \(\mathbf B\), and \(F\)
raises these coordinates to the power \(\epsilon q\) and permutes
them by \(\tau\). Thus
\[
\begin{array}{c|c|c}
 T&B&|T|_3\\ \hline
 G_2(q)&C_{q-\epsilon}^2&3(q-\epsilon)_3^2\\
 {}^3D_4(q)&C_{q-\epsilon}\times C_{q^3-\epsilon}&9(q-\epsilon)_3^2 .
\end{array}
\]
The last column uses the order formulae and
\((q^3-\epsilon)_3=3(q-\epsilon)_3\).
Lang--Steinberg on \(\mathbf B\) gives
\[
              N_{\mathbf G}(\mathbf B)^F/B\simeq W(\mathbf G)^\tau .
\]
In both cases the right side is dihedral of order twelve.
For \(D_4\) it is generated by the reflection at the central node
and the product of the other three simple reflections.
Indeed the projected roots in the plane fixed by \(\tau\) form
a \(G_2\) root system, and the indicated elements induce its simple
reflections. The action is faithful because the plane meets the
interior of the positive chamber. The displayed normalizer therefore
contains a Sylow \(3\)-subgroup of \(T\).

The map \(\rho_p\) commutes with \(F\) and preserves \(\mathbf B\).
It still induces the same outer generator after twisting. To see this,
choose \(g^{-1}F_0(g)=n\). Under conjugation by \(g\) from
\(\mathbf G^F\) to \(\mathbf G^{F_0}\), the two field maps differ by
the inner automorphism induced by \(g\rho_p(g)^{-1}\in\mathbf G^{F_0}\).
Thus, transporting \(P_1,Y_1\) as well, we may take
\[
              S_1\le X_1\cap\langle N_{\mathbf G}(\mathbf B)^F,\rho_p\rangle .
\]

\proofpart{Two torus coordinates.}
If a prime \(r\ne3\) divides \(q-\epsilon\), then
\(A=\{b\in B\mid b^r=1\}\simeq C_r^2\).
As \(P_1\) preserves \(B\), Corollary~\ref{outerD} with \(D_1=1\)
gives \([P_1,A]=1\). For \(1\ne a\in A\) the centralizer in \(X_1\)
is proper since \(T\) is centreless, so uniqueness gives
\begin{equation}\label{toruscentral}
                   C_T(a)\le Y_1\cap T\qquad(1\ne a\in A).
\end{equation}

Suppose first that \(T=G_2(q)\). Choose perpendicular roots
\(\alpha,\beta\), one long and one short. Their sum and difference
are not roots, and the two rank-one groups
\(\langle X_{\pm\alpha}\rangle,\langle X_{\pm\beta}\rangle\)
commute. Each root has a nontrivial kernel on \(A\), since a finite
subgroup of a field's multiplicative group is cyclic. Hence the fixed
point groups of both rank-one groups lie in \(Y_1\cap T\) by
\eqref{toruscentral}, possibly using different \(a\)'s.
Each is isomorphic to \(\mathrm{SL}_2(q)\), as \(F\) preserves the
root pair and the inner twist in type \(A_1\) can be removed by
Lang--Steinberg. Since \(q>3\), both groups are perfect and thus
lie in \(\mathrm{SL}_3^\epsilon(q)\).

Consider the resulting action of the direct product on the natural
three-dimensional module over an algebraic closure.
Each factor acts nontrivially on some simple constituent. Otherwise
its image is upper unitriangular in a suitable basis and trivial
by perfectness. A simple module of the direct product is an external
tensor product. If both factors act nontrivially on one constituent,
its dimension is at least \(2\cdot2\). If on different constituents,
their total dimension is at least \(2+2\). Both are impossible.

Suppose next that \(T={}^3D_4(q)\). Choose \(1\ne a\in A\)
with \(\alpha_1(a)=1\). The roots at all three outer nodes are
trivial on \(a\), since \(F\) permutes the three root pairs and
fixes \(a\). The product of the three rank-one groups is
\(\mathrm{SL}_2^3\), with fixed point group \(\mathrm{SL}_2(q^3)\).
Indeed the first coordinate determines the others and satisfies
the fixed point condition for \(F^3\), again an inner twist.
By \eqref{toruscentral}, \(q^2-\epsilon q+1\) divides \(|Y_1\cap T|\).
This integer exceeds one, is odd and prime to three, and is coprime
to each of
\[
            q,\qquad q^2-1,\qquad q^3-\epsilon,\qquad q^2+\epsilon q+1 .
\]
This contradicts the order in the table above.

\proofpart{The field size.}
Thus \(q-\epsilon\) is a power of three. Then \(q\) is even and
\(\epsilon=-1\) since \(f\) is odd. If \(f\ge9\), put \(b=2^{f/3}\).
The factor \(b^2-b+1\) of \(q+1\) has \(3\)-part three but exceeds
three. This leaves \(q=2,8\).

If \(T={}^3D_4(8)\), the Sylow \(19\)-subgroup \(B_{19}\) of \(B\)
has order nineteen. The dihedral quotient of order twelve acts on
it through its abelianization, hence by the identity or inversion.
The map \(\rho_2\) normalizes \(N_{\mathbf G}(\mathbf B)^F\).
An element of \(P_1\) with outer component represented by \(\rho_2^j\)
therefore acts on \(B_{19}\) by the power \(\pm2^j\).
Corollary~\ref{outerD} gives centralization, and the order of two
modulo nineteen is eighteen. Thus \(9\mid j\).
The outer order of \(\rho_2\) is nine, so \(TP_1=X_1\) gives \(T=X_1\).

\proofpart{A local quotient in \({}^3D_4(2)\).}
Put \(I=\{1,3,4\}\) and return to \(F_0=\tau\rho_2\).
Here \(X_1=T\rtimes J\), where \(J=1\) or \(J=\langle\tau\rangle\).
We have \(C_T(\tau)\simeq G_2(2)\) by \cite[Proposition~15.11]{Schulte}
and \cite[Proposition~5.5]{Schulte16}.
Put
\[
     \alpha=\alpha_2,\qquad
     \beta=\alpha_2+\sum_{i\in I}\alpha_i,\qquad \theta=\alpha+\beta .
\]
These are the three positive roots of an \(A_2\) subsystem, and
\(\theta\) is the highest root of \(D_4\).
Let \(\mathbf H\) be generated by the six corresponding root groups,
and put \(\mathbf Z=\ker\alpha\cap\ker\beta\le\mathbf B\).
The two simple coroots of this subsystem generate a direct summand
of the coroot lattice, so \(\mathbf H\simeq\mathrm{SL}_3\).
To verify that \(\mathbf Z\) is connected, the two roots in the
fundamental weight basis have coordinate matrix
\[
                      \begin{pmatrix}-1&2&-1&-1\\1&-1&1&1\end{pmatrix}.
\]
The first two columns give determinant \(-1\), so the two roots
generate a direct summand of the weight lattice as well.
Thus \(\mathbf Z\) is a two-dimensional torus centralizing
\(\mathbf H\), and \(\mathbf Z\cap\mathbf H=Z(\mathbf H)\).

Let \(n_*\) be the product of the standard reflection representatives
at the three outer nodes. It interchanges the simple root groups of
\(\mathbf H\). Put \(F_*=\operatorname{Int}(n_*)F_0\), and temporarily
realize \(T\) as \(\mathbf G^{F_*}\).
In the product of the three outer rank-one groups, \(n_*\) belongs
to the diagonal \(\mathrm{SL}_2\). The change of model by
Lang--Steinberg can therefore be made in this connected diagonal
group, preserving the action of \(\tau\). Put
\[
           H=\mathbf H^{F_*}\simeq\mathrm{SU}_3(2),
                      \qquad C=(\mathbf H\mathbf Z)^{F_*}.
\]
On the rational character space of \(\mathbf Z\) the three outer
roots sum to zero and any two form a basis.
The element \(n_*\) acts as \(-1\) there and \(\tau\) cycles the
three roots. Hence
\[
             |\mathbf Z^{F_*}|=\det(1+2\tau)=1-2+4=3 .
\]
This fixed group equals \(Z(H)\). The quotient by \(\mathbf Z\)
has adjoint type \(A_2\), and connectedness of \(\mathbf Z\) gives
surjectivity on fixed points. Therefore
\[
               C/Z(H)\simeq\mathrm{PGU}_3(2),\qquad |C|=3\cdot216=648 .
\]
In particular \(|C|_3=|T|_3=81\).

In an orthonormal basis over \(\mathbb F_4\) take \(d,s\) as in
Corollary~\ref{pglfour}. Their projective images generate an elementary
abelian group \(D_0\) of order nine, self-centralizing in
\(\mathrm{PGU}_3(2)\) by the same scalar correction.
Both \(\operatorname{diag}(\omega,1,1)\) and \((\omega^{ij})_{0\le i,j\le2}\)
are unitary, since the latter has orthogonal columns of norm \(3=1\).
They normalize \(D_0\) and induce the same generators of
\(\mathrm{SL}_2(3)\). As \(9\cdot24=216\), \(D_0\) is normal in
\(\mathrm{PGU}_3(2)\).

Let \(D\) be its inverse image in \(C\).
Since \(d,s\) have determinant one, \(D\le H\), and
\(C/D\simeq\mathrm{SL}_2(3)\).
The graph automorphism \(\tau\) fixes \(\mathbf H\) pointwise,
as it fixes the six roots and signs of root parameters coincide
in characteristic two. It preserves \(\mathbf Z\).
It follows that \(J\) centralizes \(D\) and acts trivially on \(C/D\),
the latter by faithfulness of the action on \(D_0\). Thus
\[
         L_1=CJ,\qquad D_1=DJ\triangleleft L_1,\qquad
                         L_1/D_1\simeq\mathrm{SL}_2(3).
\]
Take \(S_1\le L_1\). If \(P_1\le D_1\), the proper subgroup
\(C_T(\tau)J\) contains \(P_1\) and has order divisible by seven.
But \(|Y_1\cap T|=1296\), contradicting uniqueness.
Hence \(P_1D_1/D_1\) is a Sylow subgroup of order three of \(L_1/D_1\).

\proofpart{Squares of elements of order four.}
Let \(Q\) be a Sylow \(2\)-subgroup of \(H\). It has order eight
and maps isomorphically onto the normal quaternion group of \(L_1/D_1\).
We claim that the faithful \(X_1\)-module \(V\) satisfies
\begin{equation}\label{trialityfixed}
                      C_V(x)=C_V(x^2)\qquad (x\in Q,\ |x|=4).
\end{equation}
Indeed, \(D_1\le S_1\) since it is a normal \(3\)-subgroup of \(L_1\).
Lift \(D_1\) to the isomorphic subgroup \(\widehat D\le S_0\),
let \(R\) be the inverse image of \(\widehat D\) in \(G\), and put
\(U'=UR\). In \(N_G(R)\) take the inverse image \(L\) of \(L_1\).
The surjection in Theorem~\ref{reltest} has \(3'\)-kernel modulo \(R\),
so \([U':R]=3\) and \(U'\in\Syl_3(L)\).
Lemma~\ref{indexthreelocal} makes all simple \(L\)-factors of \(V\)
quadratic. They factor through \(L_1/D_1\). As in
Corollary~\ref{pglfour}, restriction to \(Q\) involves only the
trivial and natural modules. Semisimplicity gives \eqref{trialityfixed}.

Let \(\mathbf R\) be generated by the positive root groups whose
roots have positive coefficient at \(\alpha_2\), and put
\(\mathbf Z_2=X_\theta\). The product \(\mathbf L\simeq\mathrm{SL}_2^3\)
of the outer rank-one groups normalizes \(\mathbf R\) and centralizes
\(\mathbf Z_2\). The preceding change of model was in \(\mathbf L\),
so it preserves both groups. In the \(F_*\)-model choose
\(Q=(\mathbf H\cap\mathbf R)^{F_*}\), the upper unitriangular
subgroup of order eight of \(\mathrm{SU}_3(2)\). Its commutator
subgroup lies in \(X_\theta^{F_*}\), so every \(x\in Q\) of order
four has \(x^2=z=x_\theta(1)\). In the \(F_0\)-model we still have
\(x\in R_0=\mathbf R^{F_0}\) and \(x^2=z\).

We show that the conjugates of \(x\) under
\(L_0=\mathbf L^{F_0}\simeq\mathrm{SL}_2(8)\) generate \(R_0\).
The eight roots of \(\mathbf R\) other than \(\theta\) are
\[
                      \alpha_2+\sum_{i\in J_0}\alpha_i
                               \qquad(J_0\subseteq I).
\]
Thus \(\mathbf R/\mathbf Z_2\) is a vector group of dimension eight.
The positive root group at an outer node \(i\) adds a multiple of
each coordinate omitting \(i\) to the corresponding coordinate
containing \(i\), and the negative root group acts in the reverse
direction. Indeed the relevant root strings have just these two
members, so the Chevalley commutator formula has coefficient
\(\pm1\), equal to one in characteristic two.
This is the tensor product of three natural two-dimensional modules.
The automorphism \(\tau\) cycles the factors and \(\rho_2\) squares
the parameters. On taking fixed points and extending scalars,
the action on \(R_0/\langle z\rangle\) is therefore
\[
                    g\longmapsto g\otimes g^{(2)}\otimes g^{(4)}
                               \qquad(g\in\mathrm{SL}_2(8)),
\]
where the superscripts are entrywise powers.
Surjectivity on fixed points follows from connectedness of
\(\mathbf Z_2\). The extension of scalars recovers all eight
coordinates by the normal basis theorem on each coordinate cycle.

This module is absolutely irreducible. For an upper unitriangular
matrix with entry \(t\in\mathbb F_8\), the expansion of the tensor
product uses the eight distinct powers \(0,\ldots,7\).
Interpolation gives each coefficient matrix, in particular the
upper matrix unit acting in any one factor alone. Lower unitriangular
matrices similarly give the lower matrix units. Together they generate
the full matrix algebra. The nonzero image of \(x\) therefore has
conjugates spanning \(R_0/\langle z\rangle\), and \(x^2=z\) proves
the generation assertion.

By \eqref{trialityfixed} and \([L_0,z]=1\), these conjugates fix
\(C_V(z)\) pointwise, so \(R_0\) fixes this space pointwise.
In the \(F_0\)-model, \(\mathbf H^{F_0}\simeq\mathrm{SL}_3(2)\),
and the nonidentity elements of the four-group
\(\langle x_\alpha(1),z\rangle\le R_0\) are conjugate rank-one
transvections in this group. Each has fixed space \(C_V(z)\).
Every linear character of the four-group is trivial on some
nonidentity element, so semisimplicity forces the whole four-group
to act trivially, contrary to faithfulness. This excludes both
\({}^3D_4(2)\) and its outer extension.
\end{proof}

\subsection{Rank one in defining characteristic and the remaining possibilities}
\label{sec:46}

\begin{thm}\label{shortlist}
In the minimal counterexample \(X_1\) belongs to the following table.
In the first three rows \(q=3^f\).
\[
\begin{array}{l|c}
  X_1 & \dim_{\F} V\\ \hline
  \mathrm{PSL}_2(q),\quad f\ge2 & q\\
  \mathrm{PSU}_3(q),\quad f\ge1 & q^3\\
  {}^2G_2(q),\quad f\ge3\text{ odd} & q^3\\
  T=\mathrm{PSU}_3(8),\quad X_1/T\text{ a }3\text{-group} & \ge18\\
  G_2(8),\quad G_2(8){:}3,\quad {}^3D_4(8),\quad J_3 & \ge18
\end{array}
\]
In each of the first three rows \(V\) is the Steinberg module in
characteristic three, regular on \(S_1\).
If \(\dim_{\F}V<18\), then \(X_1=A_6\simeq\mathrm{PSL}_2(9)\),
\(S_0=P\simeq C_3^2\) and \(\dim_{\F}V=9\).
\end{thm}
\begin{proof}
Apply Theorem~\ref{onecomponent} and \cite[Theorem~2]{BBGT}.
Corollary~\ref{largealt} leaves only \(A_6\) among the alternating
groups, and Theorem~\ref{classcross} deals with the classical groups
in cross characteristic. In \cite[Tables~C and D]{BBGT}, for \(r=3\)
the entries other than the small Ree groups require consideration of
\(G_2(q),{}^3D_4(q)\) and \(J_3\). For the first two apply
Theorem~\ref{exceptionaltorus}. The group \(G_2(2)'\) is
\(\mathrm{PSU}_3(3)\), and the small parameter \({}^2G_2(3)'\)
is \(\mathrm{PSL}_2(8)\).
The socles in the last two rows all have order divisible by nineteen.
Use \(8^3+1=513\) for the unitary group, \(8^6-1\) for the other
two groups of Lie type and \cite[entry for \(J_3\)]{Atlas} for
the sporadic group. The multiplicative order of three modulo nineteen
is eighteen, since \(3^9\equiv-1\) and \(3^6\not\equiv1\pmod{19}\).
Faithfulness on \(V\) therefore forces dimension at least eighteen.

For the rank-one groups in the first three rows let
\(D_1=S_1\cap T\in\Syl_3(T)\). The natural actions are on the projective
line, the isotropic lines of the unitary space, and the Ree point set.
The point stabilizer is \(N_T(D_1)\), and \(D_1\) acts regularly on
the remaining points. The relevant data are
\[
\begin{array}{c|cc}
             T& |D_1| & N_T(D_1)/D_1 \\ \hline
   \mathrm{PSL}_2(q)&q&C_{(q-1)/2}\\
   \mathrm{PSU}_3(q)&q^3&C_{q^2-1}\\
   {}^2G_2(q)&q^3&C_{q-1}.
\end{array}
\]
For the first row these are translations and square multipliers.
For the unitary group take the antidiagonal Gram matrix. The upper
unitriangular subgroup consists of matrices
\[
          \begin{pmatrix}1&u&v\\0&1&-u^q\\0&0&1\end{pmatrix},
           \qquad u,v\in\mathbb F_{q^2},\quad v+v^q=-u^{q+1}.
\]
Its last columns represent all isotropic lines other than the
first coordinate line exactly once. The diagonal subgroup consists
of \(\operatorname{diag}(a,a^{q-1},a^{-q})\), with \(a\in\mathbb F_{q^2}^\times\).
For the Ree group see \cite[Section~4.5, in particular (4.53)]{WilsonFSG}
and the \href{https://cage.ugent.be/~hvm/artikels/32.pdf\#page=13}
{coordinates of De Smet and Van Maldeghem}~\cite{DeSmet}.
In each case the point stabilizer is transitive on the remaining
\(|D_1|\) points, so a second point stabilizer inside it has order
prime to three. This proves regularity of \(D_1\) on those points.

If \(X_1>T\), then \(P_1\) maps onto an outer \(3\)-group by
\(X_1=TP_1\). Choose a member with outer image of order three.
The outer \(3\)-automorphisms in all three cases are field automorphisms.
On the indicated cyclic quotient this element acts by the power
\(3^{f/3}\) or its inverse in the first and third rows, and by
\(3^{2f/3}\) or its inverse in the second row.
Indeed a standard field automorphism preserves the unipotent group,
and any other representative of the same outer element preserving
that group differs by an element of \(N_T(D_1)\), which acts trivially
on its abelian quotient. Each of the indicated exponents minus one
is positive and strictly smaller than the order of the cyclic quotient.
The resulting nontrivial action contradicts Corollary~\ref{outerD}
applied to the \(P_1D_1/D_1\)-invariant abelian \(3'\)-subgroup
\(N_T(D_1)/D_1\). Thus \(X_1=T\).

Now \(Y_1=N_T(D_1)\) and \(S_1=D_1\). Set \(\Omega=T/Y_1\).
The functional \(v\) of Corollary~\ref{maxovergroup} gives a
surjection \(\F[\Omega]\to V^*\), and the constant vector maps to zero.
Since \(|\Omega|=|D_1|+1\), the permutation module is the direct sum
of its constants and its augmentation module \(L\).
If \(\infty\) is the fixed point of \(D_1\), then
\(e_y-e_\infty\), for \(y\ne\infty\), give a regular basis of
\(L|_{D_1}\). Every nonzero \(T\)-submodule of \(L\) contains the
\(D_1\)-fixed line, spanned by \(\sum_{y\ne\infty}e_y\).
Differences of translates of this vector give all point differences,
so \(L\) is simple. The same proof works after scalar extension.
We conclude \(V^*\simeq L\), and the standard dot product on \(L\)
is nondegenerate, giving \(V\simeq L\). This is the rank-one
Steinberg module. The final assertion follows from \(|P|\ge9\).
\end{proof}

\subsection{The Frattini extension over \texorpdfstring{$A_6$}{A6}}\label{sec:47}

\begin{lem}\label{A6cover}
If \(X_1=A_6\), then \(X_0\) is \(A_6\) or \(\mathrm{SL}_2(9)\).
\end{lem}
\begin{proof}
The group \(X_0\) is perfect since its derived group maps onto \(X_1\)
and \(K=\Phi(X_0)\). By Lemma~\ref{oddcent} it remains to prove
that \(F=O_2(K)\) is central in \(X_0\).
The quotient \(L=F/Z(F)\) is abelian and the action factors through
\(A_6\). Also \(Z(F)\le Z(X_0)\) by Theorem~\ref{centralnormal}.
If \(xZ(F)\) is a fixed point, the map \(g\mapsto[x,g]\)
is a homomorphism from the perfect group \(X_0\) to \(Z(F)\).
It is trivial, so \(C_L(X_0)=1\).

If \(L\ne1\), take a simple submodule \(W\) of \(\Omega_1(L)\).
It is nontrivial as a module. The commutator pairing
\(W\times L\to\Omega_1(Z(F))\) is nonzero. Compose with a suitable
\(\mathbb F_2\)-linear functional to obtain a nonzero invariant pairing
and hence a surjection \(L\to W^*\). By nilpotence, \(K\) also maps
onto \(W^*\) equivariantly. Write \(K_0\) for the kernel.
The extension
\[
        1\longrightarrow W^*\longrightarrow X_0/K_0
                 \longrightarrow A_6\longrightarrow1
\]
cannot split, since the inverse image of a complement would be a
proper subgroup supplementing \(K\).

The group \(A_6\) has five \(2\)-regular classes. Its four nontrivial
absolutely simple modules in characteristic two are the modules
\href{https://brauer.maths.qmul.ac.uk/Atlas/v3/matrep/A6G1-f2r4aB0}{\(4a\)},
\href{https://brauer.maths.qmul.ac.uk/Atlas/v3/matrep/A6G1-f2r4bB0}{\(4b\)},
\href{https://brauer.maths.qmul.ac.uk/Atlas/v3/matrep/A6G1-f4r8aB0}{\(8a\)}
and \href{https://brauer.maths.qmul.ac.uk/Atlas/v3/matrep/A6G1-f4r8bB0}{\(8b\)}
of \cite{AtlasRep}. Each entry gives second cohomology of dimension
zero. Scalar extension commutes with cohomology, so
\(H^2(A_6,W^*)=0\), a contradiction. We conclude \(L=1\),
and \(F\) is central by Theorem~\ref{centralnormal}.
Finally \(A_6\) has cyclic multiplier of order six and double cover
\(\mathrm{SL}_2(9)\) \cite[entry for \(A_6\)]{Atlas}.
Since \(3\nmid |K|\), the two asserted possibilities follow.
\end{proof}

\section{Representations of \texorpdfstring{$\mathrm{SL}_2(9)$}{SL(2,9)} and its central quotient}
\label{sec:48}

We record the facts about the modules for
$X=\mathrm{SL}_2(9)$ and $X=\mathrm{PSL}_2(9)$ that will be used below.
Write $k=\F[i]$, where $i^2=-1$, and put $\alpha=1+i$, of order eight.
Use the matrices
\[
 u(s)=\begin{pmatrix}1&s\\0&1\end{pmatrix},\qquad
 w=\begin{pmatrix}0&1\\-1&0\end{pmatrix},\qquad
 t=\operatorname{diag}(\alpha,\alpha^{-1}).
\]
We use the same symbols for their projective images. Take $P=\{u(s):s\in k\}$.
Matrices act on columns. When passing from right conjugation to a left module
we let $g$ act by conjugation on the right by $g^{-1}$.

\subsection{Simple modules and the Steinberg module}
For $0\le a,b\le 2$ write
\[
 L_{ab}=\operatorname{Sym}^a(k^2)\otimes
              \big(\operatorname{Sym}^b(k^2)\big)^{(3)},
\]
where the twist cubes the matrix entries. For the projective group take just
the pairs with $a+b$ even. These are all the absolutely simple modules.
Here are details of the verification.

In a monomial basis in the two factors, the coefficient of the pure $e_1$
monomial in the image under $u(s)$ of a monomial with $e_2$-degrees $r,l$
is $s^{r+3l}$. These exponents are distinct and belong to $[0,8]$.
Interpolation at the nine values of $s$ shows that the $P$-fixed space
is precisely the pure $e_1$ line. Every nonzero submodule contains this
line. Applying $w$ gives the pure $e_2$ line, and interpolation on its
$P$-orbit now gives the whole space, since the relevant binomial
coefficients are nonzero. This works over any extension field.
The weights of $t$ on the fixed lines are $a+3b$ modulo eight. The only
coincidence is between $00$ and $22$, of different dimensions.

For completeness, the trace functions of pairwise nonisomorphic simple
modules over an algebraic closure are linearly independent, by the
decomposition of the group algebra modulo its radical into a product
of full matrix algebras. The trace of a group element equals that of its
$3'$-part, since its $3$-part acts unipotently on each eigenspace of
the $3'$-part. There are nine semisimple classes in $\mathrm{SL}_2(9)$.
For each trace different from $\pm 2$, the trace determines one
$\mathrm{GL}_2(9)$-class of matrices of determinant one, and the determinant
on the centralizer is surjective, being a field norm in the nonsplit case.
The other semisimple elements are $\pm 1$. This proves exhaustiveness.
Frobenius interchanges $a,b$. The scalar extension of each simple
$\F[X]$-module to $k$ is the sum of the distinct terms in one Frobenius
orbit, by the matrix algebra decomposition over finite fields and
separability.

Write $V$ for the $\F$-form of $V_k=L_{22}$. On $V_k$ the coefficient
from the pure $e_2$ monomial to the pure $e_1$ monomial in $u(s)$ is $s^8$.
Its sum over $k$ is nonzero. On every other simple module all matrix
entries of $u(s)$ have degree at most seven in $s$, so the sum vanishes.
In particular, $V$ is regular on $P$ by Lemma~\ref{regular} and projective
over $\F[X]$, by averaging a $P$-linear splitting over the cosets of $P$.
It is the augmentation submodule of the permutation module on the
projective line. Indeed, the $P$-fixed line is fixed by the point
stabilizer $\langle P,t\rangle$, so the permutation module maps onto $V$.
The constants form the kernel and are an orthogonal complement of the
augmentation submodule. This also proves $V\simeq V^*$.

\subsection{A test for bilinear maps}
Set $x=u(1)-1$, $y=u(i)-1$, and let $I=(x,y)$ be the augmentation ideal
of $\F[P]$ or its scalar extension. Thus $x^3=y^3=0$, $xy=yx$ and
$I^4$ is spanned by $x^2y^2=\norm_P$.
For $D\le\operatorname{Hom}_k(V_k,E)$ let $\mathcal T(D)$ consist of the
bilinear maps $F:V_k\times V_k\to E$ for which $F(v,-)$ and $F(-,v)$
belong to $D$ for every $v$. No equivariance of $F$ is imposed.

\begin{lem}\label{q9slices}
Let $E=L_{ab}\ne V_k$ and let $D$ be an $X$-submodule of
$\operatorname{Hom}_k(V_k,E)$. If $I^3D=0$, then $\mathcal T(D)=0$.
For $E=L_{10}$ or $L_{01}$ the same conclusion holds if $I^4D=0$.
\end{lem}
\begin{proof}
Let $D_d$ be the largest $X$-submodule annihilated by $I^d$ in this
Hom space. The following are dimensions over $k$.
\[
\begin{array}{c|rrrr}
 ab&\dim D_3&\dim\mathcal T(D_3)&\dim D_4&\dim\mathcal T(D_4)\\ \hline
 00&0&0&0&0\\
 20&3&0&8&0\\
 11&6&0&20&72\\
 10&0&0&8&0\\
 21&8&0&26&36
\end{array}
\]
The other pairs follow by Frobenius. We specify the elimination giving
the table, also implemented in the supplementary file
\texttt{q9cert.js}. Use the displayed matrices $u(1),u(i),w$, which
generate $X$ since they give both root groups. On the symmetric square
use
\[
 \rho_2(u(s))=\begin{pmatrix}1&s&s^2\\0&1&2s\\0&0&1\end{pmatrix},
 \qquad \rho_2(w)=\begin{pmatrix}0&0&1\\0&-1&0\\1&0&0\end{pmatrix}.
\]
On the Hom space use the matrices
$R(g)=\rho_{22}(g^{-1})^{\mathsf T}\otimes\rho_{ab}(g)$ obtained with
the indicated twists. Evaluate $x,y$ in this representation. Begin with
the rows of $x^2y,xy^2$ for $d=3$ and of $x^2y^2$ for $d=4$.
Reduce the rows over $k$. For each independent row admitted to the basis,
adjoin its three right translates by the generator matrices, processing
new independent rows in the same way until none remain. The nullspace
of the resulting matrix $R_d$ is exactly $D_d$, by invariance and
maximality. Its dimension is $9\dim E-\operatorname{rank} R_d$.
For the other two columns form an array $(v_{rs})_{1\le r,s\le9}$
of unknown vectors of length $\dim E$. Impose $R_d$ on the concatenation
of the nine vectors in each row and on that in each column, in index
order. Subtract the rank of the combined system from $81\dim E$.
This gives the two dimensions of $\mathcal T(D_d)$ and proves the
assertions by inclusion.
\end{proof}

We will also use this test over $\F$. After extension of scalars,
project the output and the space of maps onto each absolutely simple
summand of the output. A nonzero bilinear map has at least one nonzero
projection. For a simple output over $\F$ all the projections are
conjugate under Frobenius.

\subsection{Lifting a chief factor and taking adjoints}
Suppose in the minimal counterexample for $D_{\mathrm f}$ that
$X_1\simeq A_6$. By Lemma~\ref{A6cover} we have $X_0=X$ of one of the two
types just considered. Theorem~\ref{weakfinal} gives $|P|\ge9=|S/O|$,
so that $U=S$ and $P=S/O$. By Theorem~\ref{shortlist} the module $V$
occurs as a $G$-chief factor in $O$. Choose $W\triangleleft G$, $W\le O$,
minimal by inclusion among subgroups containing such a factor. Then
\begin{equation}\label{q9head}
 W/W_0\simeq V,\qquad W_0=W^3[W,O],\qquad
 W_0\text{ has no }G\text{-chief factor isomorphic to }V .
\end{equation}
Indeed, minimality places the factor at the top of a chief series for
$W$ and the quotient map factors through $W/(W^3[W,O])$. By projectivity
this surjection splits. The preimage in $W$ of a splitting summand still
has a chief factor $V$, so it is all of $W$. The same argument applies
to any projective simple $\F[X_0]$-module occurring in $O$.

Set $B_0=W$, $B_{j+1}=[B_j,O]$ and $C_j=B_j/(B_j^3 B_{j+1})$.
We have $[B_1,W]\ne1$. Otherwise every $z\in W$ satisfies $[O,z,z]=1$,
and the nonzero norm on $V$ permits a step from $S$ to $O$ by (C),
contrary to \eqref{solvterminal}. In particular $W'\ne1$.

Let $\pi:W'\to E_0$ be a simple $G$-quotient, that is, a surjection
onto a simple $\F[X]$-module factoring through $W'/(W'^3[W',O])$.
Such quotients exist, since a $3$-group acting on the nonzero space
$W'/\Phi(W')$ has nonzero coinvariants. Write $\mathcal W=W/(W'W^3)$.
Modulo $\ker\pi$ the commutator induces an alternating bilinear pairing
$\beta:\mathcal W\times\mathcal W\to E_0$, since $W'$ is central there
and has exponent three. It is $O$-invariant. In right module notation,
for $m\in O$ this gives the adjoint identity
\begin{equation}\label{q9adj}
 \beta(d(m-1),e)=\beta(d,e(m^{-1}-1)).
\end{equation}
Choose $j$ maximal with $\pi([B_j,W])\ne0$. The image of $B_l$ in
$\mathcal W$ is spanned by $d(m_1-1)\cdots(m_l-1)$ for $m_i\in O$,
by the defining recursion for $B_l$. In particular \eqref{q9adj}
and maximality give $\pi([B_j,B_1])=0$. We obtain a nonzero
$X$-equivariant pairing $C_j\times V\to E_0$. Let $D_\pi$ denote
the image of $C_j$ in $\operatorname{Hom}_{\F}(V,E_0)$.

For $\mathbf m=(m_1,\ldots,m_j)$ and lifts $d,e\in\mathcal W$ of $v,v'\in V$
put
\[
 F_{\mathbf m}(v,v')=\beta(d(m_1-1)\cdots(m_j-1),e).
\]
Changing the lift of $v$ introduces differences of length $j+1$ and
changing the lift of $v'$ has the same effect by \eqref{q9adj}.
Thus $F_{\mathbf m}$ is well defined and bilinear. Moving all differences
to the other side gives
\[
 F_{\mathbf m}(v,v')=-F_{(m_j^{-1},\ldots,m_1^{-1})}(v',v).
\]
Both one-variable maps belong to $D_\pi$ for every choice of the other
variable, and some $F_{\mathbf m}$ is nonzero by the spanning assertion.

\subsection{Simple quotients of the exterior square}
When $j=0$, the pairing gives a quotient $\bigwedge^2 V\to E_0$.
Every simple quotient of this exterior square has scalar extension
$L_{20}\oplus L_{02}$. To see this, take the basis $e_a$, $a\in k$,
of the augmentation submodule given by subtracting the basis vector of
the point at infinity from that of $a$. Then $P$ acts by translation
and $t^2$ sends $e_a$ to $e_{-a}$. The $P$-fixed space of $\bigwedge^2 V$
is spanned by the sums
\[
 z_g=\sum_{a\in k}e_a\wedge e_{a+g}\quad (g\in k^\times).
\]
Indeed each nonzero difference up to sign gives an orbit of length nine,
which is oriented by choosing the sign of $g$. We have
$t^2z_g=z_{-g}=-z_g$. Take the dual embedding
$E_0^*\hookrightarrow(\bigwedge^2 V)^*\simeq\bigwedge^2 V$ before taking
$P$-fixed spaces. This avoids any assumption of right exactness of
fixed points. The centre acts trivially on $E_0$, and on a $P$-fixed
line in $L_{ab}$ the eigenvalue of $t^2$ is $(\alpha^2)^{a+3b}$.
Among the projective simple modules only $L_{20},L_{02}$ give $-1$.
They are self-dual and interchanged by Frobenius, proving the assertion.

\section{Exclusion of the third Janko group}
\label{sec:51}

In this section we return to the general notation $X_0=G/O$,
$K=\Phi(X_0)$, $X_1=X_0/K$. We will use both characteristic subgroups
$A,E$ of Lemma~\ref{critA}. The first step identifies the Sylow subgroup
which acts on the corresponding sections.

\subsection{Local structure}
\begin{lem}\label{j3local}
If $X_1=J_3$, then $X_0=X_1$ and $P=S/O\in\Syl_3(J_3)$.
For $Z=Z(P)$ and $D=P'$ we have
\[
 Z=\gamma_3(P)\simeq C_3^2,\qquad D=\Phi(P)\simeq C_3^3 .
\]
There is a $c\in D\setminus Z$ such that
$C_{J_3}(c)=\langle c\rangle\times H$ with $H\simeq A_6$ and
$Z\in\Syl_3(H)$.
\end{lem}
\begin{proof}
First let $Q$ be the image of $S/O$ in $J_3$, and write $Z=Z(Q)$.
We use the local data in the
\href{https://arxiv.org/pdf/0802.2333\#page=19}{proof of Theorem~3.4}
of Maginnis and Onofrei~\cite{MOJ3}, the
\href{https://brauer.maths.qmul.ac.uk/Atlas/v3/spor/J3/}{ATLAS entry for $J_3$}
\cite{Atlas,AtlasRep} and the
\href{https://www.math.rwth-aachen.de/homes/Thomas.Breuer/ctbllib/ctbltoc/data/J3.html}{character table library entry for $J_3$}
\cite{CTblLib}. Specifically, $|Q|=3^5$, $Z\simeq C_3^2$,
$Q/Z$ is extraspecial of order $27$ and exponent three, and $N_{J_3}(Q)$
is maximal with $N_{J_3}(Q)/Q$ cyclic of order eight.
The classes of elements of order three are $3A,3B$. The centralizer
of an element of $3A$ is $3\times A_6$. All nonidentity elements of $Z$
belong to $3B$ and have centralizer of order $243$, hence centralizer $Q$.

Take a complement $T_8$ of order eight in $N_{J_3}(Q)$. It acts freely
on $Z\setminus\{1\}$, hence irreducibly on $Z$. We have
$\gamma_3(Q)\le Z$ since $Q/Z$ has class two, and equality follows
from irreducibility, since $Q'\nleq Z$. Thus $Z\le Q'$ and the structure
of $Q/Z$ gives $D=Q'=\Phi(Q)$ with $|D/Z|=3$. In particular $D$ is
abelian. For $a,b\in Q$ we have $a^3\in Z$ and
$1=[a^3,b]=[a,b]^3[a,b,a]^3$. Thus every commutator has order dividing
three and $D$ is elementary abelian.
For $c\in D\setminus Z$ the map $aD\mapsto[c,a]$ carries $Q/D$ onto
$Z=[D,Q]$ and is an isomorphism. Hence $C_Q(c)=D$. As $T_8$-modules,
$Q/D$ and $Z$ differ only by the scalar character on $D/Z$, so $Q/D$
is also faithful and irreducible. Indeed twisting an eigenvalue of
order eight by a sign preserves its order.

If $c\in 3B$, then $Q_1=C_{J_3}(c)$ is a Sylow $3$-subgroup containing $Z$.
Consequently $Z(Q_1)\le C_{J_3}(Z)\cap C_{J_3}(c)=D$, so
$Z(Q_1)\cap Z\ne1$. The centralizer of any nonidentity element of the
intersection gives $Q_1=Q$, a contradiction. Thus $c\in 3A$.
Choose $c$ fixed by the subgroup $T$ of order four in $T_8$.
This is possible by coprime action, since $T$ acts trivially on $D/Z$.
Then $Z=[Z,T]\le C_{J_3}(c)'=H\simeq A_6$. It has the required order.

The image $P_1$ of $P$ is invariant under $N_{J_3}(Q)$ by weak closure
in Theorem~\ref{weakfinal}. Indeed every element of this normalizer
lifts to $N_{X_0}(S/O)$ by Sylow conjugacy in the preimage of $Q$.
If $P_1\le D$, it lies in $C_{J_3}(c)$. This contradicts uniqueness
of the maximal overgroup of $P_1$, since $N_{J_3}(Q)$ is maximal and
has order prime to five, whereas $5$ divides $|C_{J_3}(c)|$.
Thus $P_1\nleq D$, whence $P_1=Q$ by irreducibility on $Q/D$ and
$D=\Phi(Q)$. As $K$ is a $3'$-group, $P=S/O$.
Theorem~\ref{reltest}, applied with the normalized $3$-subgroup equal
to $1$, gives $[\Phi(P),K]=1$. Thus the image of $C_{X_0}(K)$ is a
nontrivial normal subgroup of $J_3$ and so equals $J_3$. Since
$K=\Phi(X_0)$, we have $C_{X_0}(K)=X_0$, and likewise $X_0'=X_0$.
The Schur multiplier of $J_3$ has order three~\cite{Atlas}, forcing
$K=1$.
\end{proof}

\subsection{An augmentation ideal calculation}
\begin{lem}\label{j3ninth}
Let $P$ be as in Lemma~\ref{j3local}, and let $I$ be the augmentation
ideal of $\F[P]$. Suppose a finite-dimensional right $\F[P]$-module $M$
has no section isomorphic to a regular module inflated from a quotient
of $P$ of order three. Then $MI^9=0$. In particular the cube of the
augmentation ideal of $\F[Z]$ annihilates $M$.
For the generators $x,y$ chosen below put
$z_1=[x,[x,y]]$, $z_2=[y,[x,y]]$.
If $M(z_1-1)=0$, then also $MI^7=0$ and $M(z_2-1)^2=0$.
\end{lem}
\begin{proof}
Choose $x,y$ lifting a basis of $P/D$ in which some generator of $T_8$
sends $xD,yD$ to $yD,xyD$, respectively. This is possible by the faithful
irreducible action, since the roots of $s^2-s-1$ are primitive elements
of $\mathbb F_9$. Write $X,Y$ for the images of $x-1,y-1$ in $I/I^2$,
and in the graded algebra $\bigoplus_{n\ge0} I^n/I^{n+1}$ put
\[
 C=XY-YX,\qquad Z_1=XC-CX,\qquad Z_2=YC-CY.
\]
We use the following relations, with algebra commutators.
\begin{equation}\label{j3rels}
 \begin{gathered}
 X^3=-Z_1-Z_2,\qquad Y^3=Z_1-Z_2,\\
 [X,Z_i]=[Y,Z_i]=0,\qquad C^3=Z_1^3=Z_2^3=0 .
 \end{gathered}
\end{equation}
Indeed, if $g-1\in I^a$ and $h-1\in I^b$, then
$[g,h]-1\equiv(g-1)(h-1)-(h-1)(g-1)\pmod{I^{a+b+1}}$.
Thus $C,Z_1,Z_2$ come from $[x,y],z_1,z_2$ and satisfy the second
line by Lemma~\ref{j3local}. Since $[x,y]$ generates $D/Z$,
the commutator isomorphism in that lemma shows that $z_1,z_2$
generate $Z$. The image of $Z$ under $z\mapsto z-1\bmod I^4$ in
$I^3/I^4$ is either zero or has basis $Z_1,Z_2$, by irreducibility.
In the former case $x^3,y^3\in Z$ gives the first line immediately.
In the latter write $X^3=aZ_1+bZ_2$. The chosen generator of $T_8$
sends $Z_1,Z_2$ to $-Z_2,-Z_1-Z_2$. Hence
$Y^3=-bZ_1-(a+b)Z_2$. Applying the generator again and comparing with
$(X+Y)^3=X^3+Y^3+Z_1-Z_2$ gives $a=b=-1$.

Consider the nonzero $\F$-valued functions on the words of length $n$
in $X,Y$, up to multiplication by a nonzero scalar. Write
$f_X(w)=f(Xw)$, $f_Y(w)=f(Yw)$. Begin with the set $\mathcal T_2$ of
all $40$ lines of functions for $n=2$. For $3\le n\le9$ define
$\mathcal T_n$ by the following three tests.
\begin{enumerate}
\item Each of $f_X,f_Y$ is zero or represents a member of
$\mathcal T_{n-1}$.
\item The linear extension of $f$ vanishes on each relation
in \eqref{j3rels} multiplied on the left and right by arbitrary words
bringing its total degree to $n$.
\item If $f_X,f_Y$ are independent, the span of
\[
 (f(XXw), f(XYw), f(YXw), f(YYw)),\qquad |w|=n-2,
\]
contains no $(a^2,ab,ab,b^2)$ with $(a,b)\ne(0,0)$.
\end{enumerate}

To verify necessity, let $m\in MI^i$, let $\lambda$ be a linear
functional vanishing on $MI^{i+n+1}$, and put $f(w)=\lambda(mw)$
with $x-1,y-1$ substituted for $X,Y$. We show inductively that
every nonzero such $f$ represents a line in $\mathcal T_n$.
The first test follows on replacing $m$ by $m(x-1),m(y-1)$, and
the second follows from the graded relations. If the two prefix
functions are independent, $m(x-1),m(y-1)$ are independent modulo
$MI^{i+2}$. In particular $\operatorname{Ann}_{\F[P]}(m)\le I^2$,
since every element of nonzero augmentation is a unit.
Represent any member of this annihilator modulo $I^3$ by a homogeneous
quadratic $q(X,Y)$. Then $\lambda(mq(X,Y)w)=0$ for every $w$ of
length $n-2$. Failure of the third test would give $q(a,b)=0$ for
every such $q$, for a fixed nonzero $(a,b)$. Map $P$ onto
$\langle g\rangle\simeq C_3$ by $x\mapsto g^a$, $y\mapsto g^b$.
The induced algebra map kills $I^3$ and sends $q$ to
$q(a,b)(g-1)^2=0$. Thus the map kills the annihilator of $m$ and
gives a surjection of $m\F[P]$ onto the inflated regular module,
a contradiction.

The recursion gives
\[
\begin{array}{c|rrrrrrrr}
 n&2&3&4&5&6&7&8&9\\ \hline
 |\mathcal T_n|&40&252&479&114&28&12&12&0
\end{array}.
\]
For reproducibility, normalize the first nonzero coordinate to one
and order words lexicographically, with $X$ first. Concatenate two
vectors from the preceding stage, allowing their negatives and zero,
and keep only normalized nonzero concatenations. It suffices to check
the relations starting at the first letter, as all others were tested
on the two shorter vectors. For the last test compare ranks in dimension
four before and after adding each of the four specified lines. The
supplementary file \texttt{j3verify.js} implements this calculation.
Emptiness in degree nine gives $MI^9=MI^{10}$ by taking $i=0$ and all
functionals as above. Nilpotence of $I$ now gives $MI^9=0$. Since
$Z=\gamma_3(P)$, every $z-1$ with $z\in Z$ lies in $I^3$.

If $M(z_1-1)=0$, add $Z_1=0$ to the second test. It holds in every
position because $z_1-1$ annihilates the whole module. In degrees
$2$ through $7$ the respective counts become
\[
 40,\quad87,\quad63,\quad17,\quad4,\quad0 .
\]
For each of the four remaining lines in degree six the same computation
gives $f(Z_2^2)=0$. First the degree seven test yields $MI^7=0$.
Then every functional is allowed in degree six with $i=0$.
Since $(z_2-1)^2$ is represented by $Z_2^2$ modulo $I^7$, we get
$M(z_2-1)^2=0$.
\end{proof}

\subsection{Restriction to the subgroup of type \texorpdfstring{$A_6$}{A6}}
\begin{lem}\label{j3stein}
Every nontrivial simple right $\F[J_3]$-module $M$ satisfies $MI^9\ne0$.
\end{lem}
\begin{proof}
Suppose $MI^9=0$. Extend scalars to $k=\overline{\mathbb F}_3$ and take a
nontrivial absolutely simple constituent $L$. Write $J$ for the augmentation
ideal of $k[Z]$. Since $Z=\gamma_3(P)$, we have $LJ^3=0$.
In $H\simeq A_6\simeq\mathrm{PSL}_2(9)$ of Lemma~\ref{j3local} the
augmentation module $\mathrm{St}$ of the action on ten points is simple
and projective, and is regular on $Z$, by Section~\ref{sec:48}. Thus
$L|_H$ has no composition factor $\mathrm{St}$.

Let $b$ be the Brauer character of $L$, put $d=b(1)$, denote its values
on elements of orders $2,4$ by $b_2,b_4$, and let $s_j$ denote the sum
of its values on the two classes of order $j$ for $j=5,19$. The two
classes of order five in $H$ are represented by an element and its square,
and fuse to distinct classes in $J_3$, by the power map in the ordinary
table. The permutation character minus one has values $1,1,-1$ on
elements of orders $2,4,5$, respectively, and vanishes on the
$3$-singular elements. By orthogonality for projective and Brauer
characters the multiplicity of $\mathrm{St}$ in $L|_H$ is
\[
 m=\frac{9d+45b_2+90b_4-72s_5}{360}.
\]
Using the ordinary table for $J_3$ and the
\href{https://www.math.rwth-aachen.de/~MOC/decomposition/tex/J3/J3mod3.pdf}{decomposition matrix in characteristic three}
from the GAP Character Table Library~\cite{CTblLib,GAP} gives the
following table for the nontrivial absolutely simple modules.
\[
\begin{array}{c|r|r|r|r|r|r}
 d&\text{number}& b_2&b_4&s_5&s_{19}&m\\ \hline
18&2&2&-2&1&-2&0\\
84&2&4&0&-2&-3&3\\
153&2&-7&1&1&2&3\\
324&1&4&4&-2&2&10\\
934&1&6&-2&-2&6&24\\
1215&2&15&3&0&-2&33\\
2754&1&-14&-2&-2&-2&67
\end{array}
\]
The file \texttt{j3verify.js} gives the ordinary character inputs
and the row combinations for $d,b_2,b_4,s_5,s_{19}$. These five values
for each irreducible, including the trivial one, can also be obtained
directly in GAP by the following commands.
\begin{verbatim}
b := BrauerTable(CharacterTable("J3"),3);;
o := OrdersClassRepresentatives(b);;
List(Irr(b), f -> List([1,2,4,5,19], j ->
    Sum(Filtered([1..Length(o)], r -> o[r]=j), r -> f[r])));
\end{verbatim}
As $m=0$, we have $d=18$.

\proofpart{Freeness on a central subgroup of order three.}
Use the normalizer $19:9$ listed in the same character table library.
Let $R$ be its cyclic subgroup of order $19$ and $\langle a\rangle$
a cyclic complement of order nine, with $a\in P$ after conjugation.
We have $\dim L^R=(18+9s_{19})/19=0$. The complement permutes the
nontrivial linear characters of $R$ freely. Choosing a basis in one
weight space per orbit and translating it shows that $L$ is free over
$k[\langle a\rangle]$. In particular $z=a^3\in Z$ acts on $L$ with
six blocks of length three. Put $X_z=z-1$. Since $LJ^3=0$,
\[
 LX_z\le LJ\le\ker X_z^2=LX_z,\qquad
 LX_z^2\le LJ^2\le\ker X_z=LX_z^2 .
\]
Thus $G_i=LJ^i/LJ^{i+1}$ for $0\le i\le2$ each have dimension six,
multiplication by $X_z$ induces isomorphisms between consecutive
layers, and $G_2=L^Z$. The same assertions hold for the dual module,
since inversion preserves $J$.

\proofpart{The constituents on $H$.}
Write $B=N_H(Z)=Z\rtimes T$ with $T$ the split torus of order four,
whose involution $\iota$ inverts $Z$. By Section~\ref{sec:48} the
absolutely simple $H$-modules are the trivial module, the two
three-dimensional modules $L_{20},L_{02}$, the four-dimensional
module $C_4=L_{11}$ and $\mathrm{St}$. On elements of orders two and
four the values of the three-dimensional characters are $-1,1$ and
those of the four-dimensional character are $0,-2$, as follows from
the torus weights. Solving for the multiplicities using $d,b_2,b_4$
gives respectively $3,1,3$ trivial, three-dimensional and
four-dimensional composition factors of $L|_H$, counting the two
three-dimensional types together.

There is no submodule $C_4$ of $L|_H$. Indeed, in $C_4$ identify
$Z$ with the upper root group with parameters $s\in\mathbb F_9$.
On a lowest weight vector $v$ the tensor product action gives
\[
 v(u(s)-1)^2=2s^4v_+
\]
for a highest weight vector $v_+$. Here $s^4$ is the norm form of
$\mathbb F_9/\F$, of rank two even after extending the coefficients
to $k$ (it is $a^2+b^2$ for $s=a+bi$). If $C_4\le L$, the same tensor
action gives $vJ^2=kvX_z^2$ of dimension one. For each $y\in Z$
we have $v(y-1)X_z\in kvX_z^2$. By the isomorphism $G_1\to G_2$,
\[
 v(y-1)\equiv t_y vX_z\pmod{LJ^2},\qquad t_y\in k.
\]
The map $y\mapsto t_y$ is $\F$-linear since the product of two
differences is in $J^2$. Multiplying by $y-1$, using commutativity
in $k[Z]$ and $LJ^3=0$, now gives $v(y-1)^2=t_y^2 vX_z^2$.
This would express the norm form as a scalar multiple of the square
of a linear form, a contradiction. Applying the argument to the dual
and using self-duality of $C_4$ excludes a quotient $C_4$ as well.

\proofpart{Comparison of induced modules.}
Freeness on $\langle z\rangle$ excludes a trivial direct summand
of $L|_H$. Thus every homomorphism to the trivial module kills the
sum of all trivial submodules. Since the trivial composition
multiplicity is three,
\[
 \dim\operatorname{Hom}_H(L,k)+\dim\operatorname{Hom}_H(k,L)\le3.
\]
Passing to the dual if necessary, take
$a_0=\dim\operatorname{Hom}_H(L,k)\le1$.

The involution $\iota$ interchanges the signs of the eigenspaces
under the isomorphisms $G_i\to G_{i+1}$, since it sends $X_z$ to
$-X_z$ modulo $J^2$. If the plus eigenspace on $G_0$ has dimension
$r$, the value $b_2=2$ gives $r+(6-r)+r=10$, so $r=4$.
By Frobenius reciprocity and
$\operatorname{Ind}_B^H k=k\oplus\mathrm{St}$, the trivial $T$-character
has multiplicity $a_0$ in $G_0$. The only other character of $T$
trivial on $\iota$ is the character $\epsilon$ of order two.
Inflate $\epsilon$ to $B$. Then
\[
 \dim\operatorname{Hom}_H(L,\operatorname{Ind}_B^H\epsilon)
       =4-a_0\ge3.
\]
On the other hand, $Y=\operatorname{Ind}_B^H\epsilon$ has socle
and head each isomorphic to one copy of $C_4$. Indeed, among the
fixed lines of $Z$ on the simple modules, precisely that for $C_4$
has $T$-character $\epsilon$. Apply Frobenius reciprocity and use
self-duality of $Y,C_4$. The socle is contained in the kernel of the
head map, since a splitting would leave a nonzero complementary
summand with its own socle. The section between them has dimension
two and trivial composition factors. Every map $L\to Y$ has image
in the kernel of the head map, and projection to the two-dimensional
section is injective on this space of maps, since
$\operatorname{Hom}_H(L,C_4)=0$. The dimension is therefore at most
$2a_0\le2$, a contradiction.
\end{proof}

\subsection{Application to the characteristic subgroups}
\begin{thm}\label{j3critical}
In the minimal counterexample, $X_1$ is not isomorphic to $J_3$.
\end{thm}
\begin{proof}
Suppose otherwise and identify $X_0=X_1$ by Lemma~\ref{j3local}.
If $A$ from Lemma~\ref{critA} has a nontrivial simple factor, then
Lemmas~\ref{j3ninth} and~\ref{j3stein} give in that factor a regular
section inflated from a quotient of $P$ of order three. With the inverse
image in $S$ of the kernel of that quotient as target, the abelian
subgroup $A$ witnesses a descent by (A), contradicting \eqref{solvterminal}.
Therefore the target of the commutator pairing
\[
 \beta:(E/A)\times(E/A)\longrightarrow \Omega_1(A\cap Z(O))
\]
has trivial $J_3$-action, since an action trivial on the composition
factors has $3$-group image. Here $[E,O]\le A=Z(E)$ gives
$[E,E]\le Z(O)$ by the three subgroups lemma, and the exponent bound
follows from $E^3\le A$. By the faithfulness argument in the proof of
Theorem~\ref{weakfinal}, $E/A$ has a nontrivial simple factor.
Choose a $J_3$-submodule $Y$ minimal among those with such a factor,
and a maximal proper submodule $Y_0$ of $Y$. Then $Y/Y_0$ is nontrivial
simple, $Y_0$ has only trivial factors and hence trivial action, and
$Y$ has no trivial quotient. Consequently $\beta(Y,Y_0)=0$. If
$\beta(Y,Y)=0$, the preimage of $Y$ in $E$ is abelian and the same
two lemmas applied to $Y/Y_0$ again give a descent by (A). Thus
$\beta$ induces a nonzero invariant alternating pairing on $V=Y/Y_0$.

Take the generators $z_1,z_2$ of $Z$ from Lemma~\ref{j3ninth} and put
\[
 V_1=V(z_1-1)^2=V(1+z_1+z_1^2).
\]
This is a $P$-submodule, since $z_1$ is central in $P$. The operator
$1+z_1+z_1^2$ is self-adjoint for $\beta$ and has square zero, so
$\beta(V_1,V_1)=0$. Lifting $V_1$ first to $Y$ and then to $E$ gives
an abelian normal subgroup of $S$. Thus by (A) and \eqref{solvterminal},
$V_1$ has no regular section inflated from a quotient of order three
of $P$. As $V_1(z_1-1)=0$, Lemma~\ref{j3ninth} gives
\[
 V\norm_Z=V(z_1-1)^2(z_2-1)^2=0.
\]
In particular no absolutely simple constituent of $V$ after scalar
extension has a factor $\mathrm{St}$ upon restriction to $H$, since
$\mathrm{St}$ is regular on $Z$. By the character table calculation
in Lemma~\ref{j3stein}, only the two modules of dimension $18$ are possible.

Both are self-dual. With the numbering of the decomposition matrix
used above, their Brauer characters on the $3$-regular elements are
\[
\begin{aligned}
 &\chi_1+2\chi_2+2\chi_3-2\chi_4-\chi_5+\chi_7,\\
 &\chi_1+2\chi_2+2\chi_3-\chi_4-2\chi_5+\chi_8 .
\end{aligned}
\]
The ordinary characters $\chi_2,\chi_3$ are complex conjugates and
$\chi_1,\chi_4,\chi_5,\chi_7,\chi_8$ are real valued, so both expressions
are real valued. A nonzero invariant alternating form on either simple
module would be nondegenerate. On restriction to $H$, however, every
nondegenerate alternating module has even trivial composition multiplicity.
Indeed, take a simple submodule. If the form on it is nondegenerate,
the submodule is nontrivial and one splits off its orthogonal complement.
Otherwise it is totally isotropic. Passing to its perpendicular space
modulo that submodule removes a pair of dual factors. Induction proves
the parity assertion. This contradicts the trivial multiplicity three
computed above.

Finally, a simple module over a finite field extends to a direct sum of
pairwise nonisomorphic Galois conjugate simple modules over the algebraic
closure. Since the two possibilities are self-dual, different summands
cannot pair with one another. On each summand every invariant alternating
form vanishes by the preceding argument. Applying this to each scalar
coordinate of $\beta$ contradicts $\beta\ne0$.
\end{proof}

\section{A rank bound for the groups over the field of order nine}
\label{sec:54}

Return to the case $X_1\simeq A_6$ and the notation of
Section~\ref{sec:48}. In particular $X=X_0$ is $\mathrm{PSL}_2(9)$
or $\mathrm{SL}_2(9)$, and $P=S/O$. Write $Q=Q(O)$.

\begin{thm}\label{q9rankstrong}
For each $G$-invariant elementary abelian section $C$ of $Q$ on which
$O$ acts trivially, $I^3C=0$. Moreover, there is a single $1\ne a\in P$
such that the sum of the ranks of $(a-1)^2$ on the factors of any
$G$-chief series of $Q$ is at most two.
\end{thm}
\begin{proof}
As $Q$ is generated by the $z\in O$ satisfying $[O,z,z]=1$, we have
$\norm_P C=0$ by rule (C) and \eqref{solvterminal}. With the same
witness $Q$, a step to $O$ by (F) is also impossible. By
\eqref{rank9rule} there exist $x_0\in S\setminus O$ and $L\le Q$ with
\[
 [L,x_0,x_0]=1,\qquad [Q:L]\le9.
\]
The normal $3$-subgroup $O$ acts trivially on every chief factor.
Thus \eqref{rank9total} proves the total rank assertion for $a=x_0O$.
The same estimate applied to the single section $C$ gives
$\operatorname{rank}((a-1)^2|_C)\le2$. We may choose coordinates so
that $a=u(1)$, since conjugation by $\operatorname{diag}(c,1)$ gives
the automorphism $u(s)\mapsto u(cs)$ for $c\ne0$. With
$x=u(1)-1$ and $y=u(i)-1$ as before, $I^3$ is generated by $x^2y,xy^2$.
Conjugation by $t$ sends $u(1)$ to $u(-i)$, so $x^2$ and $y^2$ have
the same rank on each $X$-submodule.

\proofpart{The negative eigenspace of the central involution.}
In the case of $\mathrm{SL}_2(9)$ split $C$ according to the action
of $-1$ and put $D=x^2C_-$ on the negative summand.
If $I^3C_-\ne0$, then $ID=x^2IC_-\ne0$, since otherwise conjugation
would give $y^2IC_-=0$ as well. We have $ID<D$ by nilpotence.
Now $t^2$ inverts $P$ and preserves $x^2$, hence preserves $D$ and
$ID$. On $C_-$ its square acts as $-1$. Since $s^2+1$ is irreducible
over $\F$, both $ID$ and $D/ID$ have even dimension, forcing
$\dim D\ge4$, a contradiction.

\proofpart{The summand for the projective group.}
Let $C_+$ be the positive summand, or $C$ itself in the projective case.
It has no factor $V$ since the norm annihilates it. In the notation of
Section~\ref{sec:48} each of $L_{20},L_{02},L_{11}$ has rank one
for $x^2$, directly from the displayed matrices and the tensor product.
Rank is at least the sum of the ranks on the composition factors.
Since $L_{20},L_{02}$ occur in pairs, either both are absent or $L_{11}$
is absent.

Write $H_0=\mathrm{PSL}_2(9)$ and use the projective images of $t,w$.
In $\F[H_0]$ put
\[
 e_1=\frac18\sum_{l=0}^3 t^l(1-w),\qquad
 e_2=\frac14\sum_{l=0}^3(-1)^lt^l .
\]
These are idempotents since $t^4=w^2=1$ and $wtw^{-1}=t^{-1}$.
The first projects onto the common eigenspace $t=1,w=-1$, and vanishes
on the trivial module and $L_{11}$, whose torus weights are $\pm2,\pm4$.
The second projects onto the eigenspace $t=-1$, and vanishes on the
trivial module and $L_{20},L_{02}$, whose weights are $0,\pm2$ or
$0,\pm6$. Thus some $e_l$ vanishes on every composition factor of
$C_+$. Being both nilpotent and idempotent there, it vanishes on $C_+$.

\proofpart{Two ideal inclusions.}
For $l=1,2$ let $J_l$ be the two-sided ideal generated by
$\norm_P,e_l$ in $\F[H_0]$. The ranks over $\F$ are
\[
\begin{array}{c|cc}
 l&\dim J_l&\dim(J_l+\langle x^2y,xy^2\rangle_{\F})\\ \hline
 1&324&324\\
 2&341&341
\end{array}.
\]
The calculation is given by \texttt{q9rank.js}. To reproduce it,
use matrices of determinant one modulo sign as the group algebra basis.
Starting at the identity and multiplying on the right by $u(1),u(i),w$
until closure gives $360$ elements. Record left and right multiplication
by each generator as permutations. Start with the two rows for
$\norm_P,e_l$. For each independent row retained by elimination
modulo three, reduce its six permutation images and process every new
independent row in the same way. The final row space is precisely $J_l$.
Appending the rows
\[
 x^2y=\sum_{b\in\F}(u(b+i)-u(b)),\qquad
 xy^2=\sum_{b\in\F}(u(ib+1)-u(ib))
\]
leaves its rank unchanged. Thus both ideals contain $I^3$. Since
one of the ideals annihilates $C_+$, we have $I^3 C_+=0$ as required.
\end{proof}

\section{Eliminating the two groups with quotient \texorpdfstring{$A_6$}{A6}}
\label{sec:55}

Keep $V,W,W_0,B_j,C_j$ of Section~\ref{sec:48} and $Q=Q(O)$.
Let $H$ be the four-dimensional simple $\F[X]$-module with
$H_k=L_{11}$, and in the double cover case let $N$ be the
four-dimensional simple module with $N_k=L_{10}\oplus L_{01}$.
The central involution acts as $-1$ on $N$.

\begin{thm}\label{q9pslelim}
The group $X=G/O$ cannot be $\mathrm{PSL}_2(9)$. If
$X=\mathrm{SL}_2(9)$, then the following conditions hold.
\begin{enumerate}
\item The $G$-chief factors in $Q$ include exactly two copies of $H$,
and all others are trivial or isomorphic to $N$.
\item We have $1\ne W'\le Z(Q)$, and every simple quotient of
$W'/(W'^3[W',O])$ is isomorphic to $N$.
\end{enumerate}
\end{thm}
\begin{proof}
We first locate the two copies of $H$.
Since $[B_1,W]\ne1$, choose $h\ge1$ maximal with
$R_h=[B_h,W]\ne1$. Then $[B_{h+1},W]=1$, so every $z\in B_h$
satisfies $[O,z,z]=1$. Hence $R_h\le B_{h+1}\le B_h\le Q$.
Take a simple quotient $E_h$ of $R_h/(R_h^3[R_h,O])$. It exists by
the coinvariant argument used in Section~\ref{sec:48}.
The three subgroups lemma gives $[B_h,B_1]\le [R_h,O]$. The
commutator, followed by projection to $E_h$, therefore gives a
nonzero $X$-equivariant pairing
\begin{equation}\label{q9lastpair}
 C_h\times V\longrightarrow E_h,\qquad C_h=B_h/(B_h^3B_{h+1}).
\end{equation}
Indeed its values are central modulo $[R_h,O]$, and its two arguments
may be taken modulo $B_{h+1}$ and $B_1$, respectively, and modulo cubes.
Extending scalars and restricting the first variable along a composition
series gives an absolutely simple factor $D$ of $(C_h)_k$ and a summand
$D'$ of $(E_h)_k$ such that $V_k$ embeds in $\operatorname{Hom}_k(D,D')$.
For this, take the first nonzero restriction to a term of an ascending
series after projecting the output to a suitable summand. The two
factors come from disjoint sections of $Q$ since $R_h\le B_{h+1}$.

By Theorem~\ref{q9rankstrong}, the simple factors of $Q$ are trivial,
$N$, $H$ or the module with scalar extension $L_{20}\oplus L_{02}$.
In fact for $1\ne a\in P$ the ranks of $(a-1)^2$ on $L_{22},L_{21},L_{12}$
are $3,2,2$, respectively, and the latter two occur in pairs. These ranks
follow from the matrices of Section~\ref{sec:48}, taking $a=u(1)$
by a diagonal change of basis. If $D,D'$ have negative central sign,
they are each two-dimensional and the Hom space has dimension only four.
Different signs cannot occur since $V_k$ has positive sign. For positive
sign, one rational factor of type $L_{20}\oplus L_{02}$ contributes
the full rank two, leaving only a trivial positive factor for the
other variable, again impossible by dimension. Hence $D=D'=L_{11}$
and $E_h\simeq H$. These two copies of $H$ account for the full rank
in Theorem~\ref{q9rankstrong}. We call the one in $C_h$ the upper
copy and that in $R_h$ the lower copy.

\proofpart{The action of $W$ on $Q$.}
Take a $G$-chief series $Q=Q_0>\cdots>Q_m=1$ passing through the
subgroups defining the two sections just used, including $B_h$.
Let the copies of $H$ occur at $Q_a/Q_{a+1}$ and $Q_b/Q_{b+1}$,
where $a<b$. Set
\[
 K_s=\{z\in W:[Q_l,z]\le Q_{l+s}\text{ for all }l\},\qquad
 Q_l=1\quad(l\ge m).
\]
These are $G$-invariant subgroups with $K_1=W$ and $K_m=C_W(Q)$.
There are embeddings of $G$-modules
\begin{equation}\label{q9shift}
 K_s/K_{s+1}\hookrightarrow
 \bigoplus_{0\le l<m-s}\operatorname{Hom}_{\F}
           (Q_l/Q_{l+1},Q_{l+s}/Q_{l+s+1}) \qquad(1\le s<m).
\end{equation}
The maps send $z$ to $q\mapsto[q,z]$ on the indicated layers.
Since $O$ acts trivially on each layer, the commutator identities
give additivity in both variables modulo the next term. The common
kernel is $K_{s+1}$ by definition.

By \eqref{q9lastpair}, $W$ does not centralize $Q$. At the first
nonzero factor $K_s/K_{s+1}$ we have $K_s=W$, and the embedding makes
the factor a nonzero quotient of $W/(W^3[W,O])=V$. On the right of
\eqref{q9shift} only the Hom space between the two copies of $H$ can
have a factor $V$, and there is exactly one such factor. Indeed
\[
 \operatorname{End}_k(L_{11})
  \simeq L_{00}\oplus L_{20}\oplus L_{02}\oplus L_{22}
\]
by splitting each natural tensor square into the symmetric and
alternating squares. Every other Hom space, on taking the absolutely
simple summands of its two arguments, has dimension less than nine
or negative central sign. Thus the first nonzero factor occurs at
$s=b-a$, $B_1\le K_{b-a+1}$, and $W/C_W(Q)$ has just one copy of $V$.
The same argument applied to any $G$-invariant section of $Q$ containing
at most one copy of $H$ shows that $W$ centralizes that section. A
nontrivial action would again require $V$ at the first nonzero factor.

In particular for $F=Q_{a+1}$ we have $[Q,W]\le F$ and $[F,W]=1$,
and hence $[Q,W']=1$ by the three subgroups lemma. Also $C_O(Q)\le Q$.
Indeed, otherwise $C_O(Q)Q/Q$ meets $Z(O/Q)$ nontrivially. Choose
$z\in C_O(Q)\setminus Q$ with $[O,z]\le Q$. This gives $[O,z,z]=1$,
contrary to $z\notin Q$. Consequently $W'\le C_O(Q)=Z(Q)$.
Moreover $B_1$ has no chief factor $V$, by \eqref{q9head}.

\proofpart{Simple quotients of $W'$.}
Take any simple quotient $\pi:W'\to E_0$ as in Section~\ref{sec:48}
and choose $j$ maximal with $\pi([B_j,W])\ne0$. If $j=0$, then $E_0$
is a quotient of $\bigwedge^2 V$, so its scalar extension is
$L_{20}\oplus L_{02}$ by Section~\ref{sec:48}. This contradicts the
list of factors of $Q$. Hence $j\ge1$. The nonzero equivariant pairing
$C_j\times V\to E_0$ constructed using \eqref{q9adj} excludes trivial
$E_0$, since it would give a quotient $V^*\simeq V$ of a section of
$B_1$. If $j=h$, we have $B_j\le Q$, so that $I^3C_j=0$ by
Theorem~\ref{q9rankstrong}. The nonzero bilinear map $F_{\mathbf m}$
of Section~\ref{sec:48} has both sets of one-variable maps in the image
$D_\pi$ of $C_j$ in $\operatorname{Hom}_{\F}(V,E_0)$. This contradicts
Lemma~\ref{q9slices} after scalar extension. Consequently
\begin{equation}\label{q9pi}
 1\le j<h,\qquad R_h\le\ker\pi .
\end{equation}

\proofpart{Exclusion of $E_0\simeq H$.}
Suppose $E_0\simeq H$ and put $K_\pi=\ker\pi$. By \eqref{q9pi},
$W'$ contains both copies of $H$ and $K_\pi$ contains just one.
Hence $[K_\pi,W]=1$. Both $W'$ and $B_h$ are contained in $Q$ and
each contains both copies of $H$, so $W'\cap B_h$ contains both as
well. Here the multiplicities for two normal subgroups add up to
those for their product and intersection, by the isomorphism theorem.
The pairing \eqref{q9lastpair} remains nonzero upon restriction to
the image of $W'\cap B_h$ in its first variable. Otherwise the first
variable would factor through a section of $B_h/(W'\cap B_h)$ with
no factor $H$, excluded by the dimension argument for
\eqref{q9lastpair}. In particular $[W',W]\ne1$.

Take a simple $G$-quotient $E$ of $[W',W]$, on which $O$ acts
trivially. Since $[W',O]\le K_\pi$ and $[K_\pi,W]=1$, the three
subgroups lemma gives $[W',B_1]\le[[W',W],O]$. Thus commutation
induces a nonzero equivariant pairing
\[
 H\times V\longrightarrow E,\qquad (u,v)\longmapsto M(v)u .
\]
By the same dimension and central sign argument, $E\simeq H$.
Also $[W',W]\le K_\pi$, so $\gamma_4(W)=1$.
Let $p:\mathcal W=W/(W'W^3)\to V$ be the natural quotient, and let
$\beta:\bigwedge^2\mathcal W\to H$ be the commutator followed by $\pi$.
In the quotient $E$ the Hall--Witt identity gives
\[
 M(p(a))\beta(b,c)+M(p(b))\beta(c,a)+M(p(c))\beta(a,b)=0
 \qquad(a,b,c\in\mathcal W).
\]
Fix $a\in\ker p$. If also $b\in\ker p$, varying $p(c)$ gives
$\beta(a,b)=0$, since the common kernel of all $M(v)$ is a proper
$X$-submodule of $H$ and hence zero. Thus $\beta(a,b)=f_a(p(b))$
for some linear $f_a:V\to H$, and we have
\[
 M(v)f_a(w)=M(w)f_a(v)\qquad(v,w\in V).
\]
The image of $u\mapsto(v\mapsto M(v)u)$ in
$\operatorname{Hom}_{\F}(V,H)$ is a copy of $H$ and is killed by
$I^3$. Indeed $H_k=L_{11}$ is a tensor product of two natural modules
on each of which the product of any two root group differences is
zero. The displayed symmetric bilinear map has both sets of
one-variable maps in this image. Lemma~\ref{q9slices} forces it to
vanish, whence $f_a=0$ by the common kernel assertion. It follows
that $\beta$ factors through $\bigwedge^2 V$, which has no quotient
$H$ by Section~\ref{sec:48}. This contradiction leaves only
$E_0\simeq N$ and excludes the projective group.
\end{proof}

\subsection{The double cover}
\begin{thm}\label{q9both}
In the minimal counterexample for $D_{\mathrm f}$, neither
$\mathrm{PSL}_2(9)$ nor $\mathrm{SL}_2(9)$ can be $G/O$.
In particular $X_1\not\simeq A_6$.
\end{thm}
\begin{proof}
It remains to exclude the double cover in Theorem~\ref{q9pslelim}.
Take a simple quotient $E_0=N$ of $W'$ and the corresponding $j$
in \eqref{q9pi}. Extend scalars to $k=\mathbb F_9$ and project the
output of $C_j\times V\to E_0$ onto $L_{10}$. Write
$D\le\operatorname{Hom}_k(V_k,L_{10})$ for the resulting image of
$(C_j)_k$. By the adjoint argument and Frobenius conjugacy of the
two output summands, $\mathcal T(D)\ne0$. Hence
\[
 I^4D\ne0
\]
by Lemma~\ref{q9slices}. Observe also that neither $L_{10}$ nor
$L_{01}$ can be a submodule of $\operatorname{Hom}_k(V_k,L_{10})$.
Such an embedding of $L$ would induce an embedding of $V_k$ in
$\operatorname{Hom}_k(L,L_{10})$, of dimension four.

Keep the chief series $Q_l$ and indices $a,b,h$ of
Theorem~\ref{q9pslelim}. In particular $Q_a\le B_h\le W$ because the
upper $H$ occurs in $C_h$. The argument for sections with at most
one copy of $H$ gives
\[
 [Q_{a+1},W]=1,\qquad [Q,W]\le Q_b.
\]
Since $j\ge1$, we have $B_j\le B_1\le K_{b-a+1}$, and therefore
$[Q_a,B_j]\le Q_{b+1}$.

\proofpart{Quadratic actions of two lifts.}
As in Theorem~\ref{q9rankstrong}, choose $x_0\in S\setminus O$
and $L\le Q$ with $[Q:L]\le9$ and $[L,x_0,x_0]=1$. The two copies
of $H$ each contribute one to the right side of \eqref{rank9total}.
The full index has thus been accounted for at these two layers.
More explicitly, the indices of the images of $L\cap Q_l$ in
$Q_l/Q_{l+1}$ multiply to $[Q:L]$ and each of the two indicated
indices is at least three. Every other image is therefore surjective.
Applying this first above $Q_a$ and then below $Q_b/Q_{b+1}$ gives
\[
 Q=LQ_a,\qquad Q_{b+1}\le L.
\]
Consequently the double commutators with $x_0$ vanish on the groups
$Q/Q_a$ and $Q_{b+1}$ themselves. Choose a lift $\widehat t\in N_G(S)$
of a torus element such that $y_0=x_0^{\widehat t}$ satisfies
$x_0O=u(s)$ and $y_0O=u(is)$ for some $s\ne0$. This is possible since
$i$ is a square in $k$ and $S$ is the full preimage of $P$. Both
sections are $G$-invariant, so the double commutators with $y_0$ vanish
there as well. We do not require $x_0,y_0$ to commute in $S$.

\proofpart{Two commutator maps.}
Put
\[
 A_0=(Q/Q_a)/\Phi(Q/Q_a),\qquad A_1=\Omega_1(Q_{b+1}\cap W).
\]
Here $Q_{b+1}\cap W\le Z(W)$, so $A_1$ is elementary abelian.
For $z\in B_j$, the map $q\mapsto[q,z]$ gives the two components of a
$G$-equivariant group homomorphism
\begin{equation}\label{q9split}
 B_j\longrightarrow
 \operatorname{Hom}_{\F}(A_0,Q_b/Q_{b+1})
 \ \oplus\ \operatorname{Hom}_{\F}(Q_a/Q_{a+1},A_1).
\end{equation}
For the first component work modulo $Q_{b+1}$. The inclusions
$[Q,B_j]\le Q_b$, $[Q_b,O]\le Q_{b+1}$ and $[Q_a,B_j]\le Q_{b+1}$
give a homomorphism from $Q/Q_a$ to an elementary abelian group,
hence a map from $A_0$. For the second, take $q\in Q_a$. The values
belong to $Q_{b+1}\cap W$, which centralizes both $Q_a$ and $B_j$
as both lie in $W$. Since $[Q_{a+1},B_j]=1$, this homomorphism factors
through $Q_a/Q_{a+1}$ and its values have order dividing three.
The same centrality conditions give additivity in $z$ in both components.

Let $J$ be the kernel of \eqref{q9split}. We have $[Q,J]\le Q_{b+1}$
and $[Q_a,J]=1$. Intersect $J$ with the filtration \eqref{q9shift}.
Only terms with source index less than $a$ and target index greater
than $b$ can contribute. Thus all absolutely simple factors of
$J/C_J(Q)$ come from Hom spaces between modules of types
$L_{00},L_{10},L_{01}$. Of these spaces, only those with one trivial
and one natural or twisted natural argument have negative central
sign, giving just $L_{10},L_{01}$. Since $C_J(Q)\le Q$, the same
restriction holds for every negative constituent of $J$.
Consider now the image of $J$ in $C_j$, extend scalars and map it
into $D$. If this image were nonzero, a simple submodule of it would
be of type $L_{10}$ or $L_{01}$, as the centre has negative sign
on $D$. This was excluded at the start of the proof. Thus $D$ is
a quotient of the scalar extension of the image in \eqref{q9split}.

\proofpart{Vanishing of the norm.}
Write $\delta=x_0-1$, $\eta=y_0-1$ on these modules. On $A_0,A_1$
and their duals we have $\delta^2=\eta^2=0$ by the first step and
inverse transposition. On $H_k=L_{11}$ we have the additional identity
$\delta\eta=0$. Indeed, write $e,f$ for the operators given by the
matrix unit $e_{12}$ on the first and second natural factors,
respectively. Then $e^2=f^2=0$ and $ef=fe$. For $r\in k$ we have
$u(r)-1=re+r^3f+r^4 ef$, and hence
\[
 (u(s)-1)(u(is)-1)=(i^3+i)s^4ef=0.
\]
This holds on $H_k^*$ as well by self-duality.

Each summand on the right of \eqref{q9split} is a tensor product of
$A_0^*$ or $A_1$ with $H$ or $H^*$. For the diagonal action the
difference on a tensor product takes the form
\[
 \delta\otimes 1+1\otimes\delta+\delta\otimes\delta
\]
and likewise for $\eta$. In the expansion of $\delta^2\eta^2$, every
term using $\delta$ twice or $\eta$ twice on the $A_0^*$ or $A_1$
side vanishes, since like letters are consecutive there. Each other
term uses both $\delta$ and $\eta$, in that order, on the $H$ or
$H^*$ side and also vanishes. Thus $\delta^2\eta^2$ annihilates
the entire target of \eqref{q9split}. On the resulting quotient $D$
the group $O$ acts trivially and $u(s),u(is)$ generate $P$, so this
operator is $\norm_P$. This contradicts $I^4D\ne0$. The final assertion
now follows from Lemma~\ref{A6cover}.
\end{proof}

\section{Ranks of second differences on chief factors}\label{sec:56}

Let $k=\overline{\F}$. For a $3$-element $x$ acting on a space $D$
in characteristic three put
\[
 r_x(D)=\operatorname{rank}\bigl((x-1)^2|_D\bigr).
\]
For a projective representation over $k$ we use the unique unipotent
representative of $x$. Indeed, if $x$ has order $3^e$, then the
$3^e$th power of any representative is scalar, and this scalar has a
unique $3^e$th root in $k$.

We continue in the minimal counterexample for $D_{\mathrm f}$.
Recall that $X_0=G/O$, $K=\Phi(X_0)$ is a $3'$-group,
$X_1=X_0/K$, $S_0=S/O$, and $S_1$ is the image of $S_0$ in $X_1$.
Put $P=U/O$ and $d=\log_3|P|$. There is a \emph{single} element
$x\in P$ of order three such that
\begin{equation}\label{Fbudget}
                   \sum_D r_x(D)\le d .
\end{equation}
Here $D$ runs with multiplicity through all the absolutely simple
constituents over $k$ of the $G$-chief factors of $Q(O)$.

To see this, take $Q(O)$ as a potential witness for $U\to O$.
It is nontrivial, characteristic in $O$, and has the required
generators. By \eqref{solvterminal} the sufficient condition (F)
contained in (F$^+$) of Section~\ref{sec:59} fails. Thus for some
$y\in U\setminus O$ there is an $L\le Q(O)$ with
$[Q(O):L]\le3^d$ and $[L,y,y]=1$. Apply \eqref{rank9total} along
a $G$-chief series. Each chief factor is centralized by $O$, and
rank is unchanged by extension of scalars and at least the sum of
the ranks on successive factors of an invariant series. This gives
\eqref{Fbudget} with $x=yO$. Replacing a $3$-element by its cube
cannot increase the rank since $(x^3-1)^2=(x-1)^6$. We may thus
take $|x|=3$, and its image in $X_1$ still has order three.

\subsection{Two chief factors and the Frattini subgroup}

\begin{lem}\label{Fpair}
Suppose $X_1=T$ is one of the first three groups in
Theorem~\ref{shortlist}, and write $n=|S_0|$. There are absolutely
simple constituents $D,E$ from two distinct positions in a
$G$-chief series of $Q(O)$ such that
\[
 k\otimes_{\F} V\lhook\joinrel\longrightarrow
     \operatorname{Hom}_K(D,E),\qquad
 r_x(D)+r_x(E)\le d\le\log_3 n .
\]
The injection is $X_0$-equivariant for the conjugation action on
the space of homomorphisms.
\end{lem}

\begin{proof}
By Theorem~\ref{shortlist}, $V$ is the Steinberg module, of dimension
$n$. It is absolutely simple and regular on $S_0$. In particular
it is projective for $X_0$, since projectivity is detected on a
Sylow subgroup. Choose $W\le O$ minimal among normal subgroups
of $G$ having $V$ as a chief factor. Minimality puts $V$ at the
top of a chief series of $W$, so $W/(W^3[W,O])$ maps onto $V$.
As in \eqref{q9head}, projectivity splits this map and the preimage
of the splitting summand must be $W$. Thus
$W/(W^3[W,O])\simeq V$. If $[W,O,W]=1$, rule (C) applies to
$W$ since $|P|\ge9$ and the indicated section contains the regular
$P$-module. This contradicts \eqref{solvterminal}.

Set $B_0=W$, $B_{j+1}=[B_j,O]$, and choose $h\ge1$ maximal with
$R_h=[B_h,W]\ne1$. Then $[B_{h+1},W]=1$, so
$[O,B_h,B_h]=1$ and
\[
 R_h\le B_{h+1}\le B_h\le Q(O).
\]
Take a simple $G$-quotient $E_0$ of $R_h$. As $O$ centralizes
$E_0$, the commutator induces a nonzero pairing
\[
       B_h/(B_h^3 B_{h+1})\ \times\ V\longrightarrow E_0 .
\]
Indeed, $[B_h,[W,O]]\le[R_h,O]$ by the three-subgroup lemma,
and the pairing is biadditive modulo $[R_h,O]$, so that cubes are
killed after projection to $E_0$.

Extend scalars to $k$ and project onto a simple summand $E$ of
$k\otimes_{\F} E_0$ on which the pairing is nonzero. Such a direct
sum decomposition exists since $\F$ is perfect. Take a composition
series in the first variable and restrict to the first term with
nonzero pairing. Factoring out its predecessor gives a simple module
$D$. Thus $k\otimes_{\F}V$ maps nontrivially, hence injectively,
to $\operatorname{Hom}_k(D,E)$. Its image is fixed by $K$. The
factor giving $D$ occurs above $B_{h+1}$, whereas $E$ comes from
$R_h\le B_{h+1}$. The bound now follows from \eqref{Fbudget}.
\end{proof}

\begin{lem}\label{Ftypes}
In Lemma~\ref{Fpair}, $D|_K$ and $E|_K$ have the same set $\Omega$
of irreducible types. Let $t=|\Omega|$ and let $m,l$ be the
multiplicities of each type in $D,E$, respectively. Then $tml\ge n$.
\begin{enumerate}
\item If $t>1$ and $T$ is generated by $b$ conjugates of the image
of $x$, then $2\sqrt{tn}\le3bd$.
\item If $t=1$, there are irreducible projective representations
$A,B$ of $T$ of dimensions $m,l$ such that
\[
 ml\ge n,\qquad r_x(A)+r_x(B)\le d .
\]
The multiplicity spaces can be chosen so that the simultaneous
action on $\operatorname{Hom}_k(A,B)$ realizes
$\operatorname{Hom}_K(D,E)$. For every $y\in P$ of order three
we have $r_y(D)\ge r_y(A)$ and $r_y(E)\ge r_y(B)$.
\end{enumerate}
\end{lem}

\begin{proof}
Restriction to $K$ is semisimple. Each of the two sets of isotypic
components is transitive under $X_0$, since the sum over any orbit
is a submodule. A nonzero $K$-homomorphism makes the orbits on
types intersect, so they coincide. Schur's lemma gives
$\dim_k\operatorname{Hom}_K(D,E)=tml$.

If $t>1$, the action of the simple group $T$ on $\Omega$ is faithful.
Let $a$ be the number of types moved by $x$. The $b$ conjugates
have no common fixed point, so $ba\ge t$. On three cyclically
permuted isotypic components the rank of $(x-1)^2=1+x+x^2$
is the dimension of one component, as is seen by taking a basis
of one and its two successive images. Each component has dimension
at least its multiplicity. It follows that
\[
 d\ge \frac{a(m+l)}3\ge\frac{2\sqrt{tn}}{3b}.
\]

If $t=1$, let $L$ represent the unique simple $K$-type. Write
$D=L\otimes A$ and $E=L\otimes B$ as $K$-modules. For each
$g\in X_0$ choose an intertwiner $R_g$ on $L$ implementing the
automorphism of $K$ induced by $g$, using the original representation
on $K$. The operators on $D,E$ then have the respective forms
$R_g\otimes A_g$, $R_g\otimes B_g$, since removing $R_g$ leaves
an operator commuting with $K$. The intertwiners are unique up to
scalar. Thus $A_g,B_g$ define projective representations factoring
through $T$ with the same factor set, and the induced action on
$\operatorname{Hom}_k(A,B)$ is the asserted linear action.
Both representations are irreducible, since a proper nonzero
invariant subspace would give one after tensoring with $L$.
For $y\in P$ of order three, rescale $R_y$ to have cube one.
Then $A_y,B_y$ also have cube one. Tensoring a fixed line of
$R_y$ with the two multiplicity spaces proves the two rank
inequalities. Now apply Lemma~\ref{Fpair}.
\end{proof}

\begin{lem}\label{Fnontypes}
In Lemma~\ref{Fpair} we have $t=1$ except possibly for
$T=\mathrm{PSU}_3(3)$.
\end{lem}

\begin{proof}
Assume $t>1$. Then $T\le\operatorname{Sym}(t)$, so $t\ge5$.
First let $T=\mathrm{PSL}_2(q)$, $q=3^f$. The case $f=2$ has
been excluded by Lemma~\ref{A6cover} and Theorem~\ref{q9both}.
For $f\ge3$ we may take $b=2$. Indeed, after conjugation lift the
image of $x$ to an upper unitriangular matrix of parameter $u\ne0$
in $\mathrm{SL}_2(q)$.
A conjugate can be taken lower unitriangular with parameter $-us^2$,
where $s$ is chosen so that $u^2s^2$ generates the group of nonzero
squares. The products of the two differences from the identity,
in the two possible orders, are the coordinate projections scaled by
$-u^2s^2$. This scalar generates $\mathbb F_q$ over $\F$, since its
negative has order $(q-1)/2$, larger than the multiplicative order
of any proper subfield. Thus the $\F$-algebra generated by the two
differences contains all scalar multiples over $\mathbb F_q$ of both
projections, and the differences connect the two coordinate lines.
The generated group acts irreducibly on the $2f$-dimensional
$\F$-space. Both generators act quadratically, so by
\cite[Lemma 2.1]{Chermak} the group is $\mathrm{SL}_2(3^f)$ itself.
The exceptional $\mathrm{SL}_2(5)$ in that lemma acts in dimension
four. But $2\sqrt{5\cdot3^f}>6f$ for $f\ge3$, by checking $f=3$
and comparing consecutive ratios. This contradicts
Lemma~\ref{Ftypes}.

For the unitary and small Ree groups, $n=3^{3f}$, $d\le3f$ and
$|T|<3^{8f}$ by the order formulas. Since $T$ is simple we can
adjoin conjugates successively outside the subgroup already
generated, at least doubling its order at every step. Thus
$b\le\lfloor\log_2|T|\rfloor$. If $f=2$, only the unitary case
arises. Here $73=9^2-9+1$ divides $|T|$, so $t\ge73$ while
$b\le25$. This is impossible since
$2\sqrt{73\cdot729}>3\cdot25\cdot6$.
If $f\ge3$, then $3^{3f}$ divides $t!$. Its $3$-adic valuation
$\sum_{i\ge1}\lfloor t/3^i\rfloor$ is less than $t/2$, whence
$t>6f$. Now
\[
 2\sqrt{6f\cdot 3^{3f}}>9f\cdot 8f\log_2 3\ge 3bd .
\]
The strict inequality holds at $f=3$ and the ratio of the left
side to the middle term increases by the factor
$(3f/(f+1))^{3/2}>1$ at each step. Again Lemma~\ref{Ftypes}
gives a contradiction.
\end{proof}

\subsection{The groups \texorpdfstring{$\mathrm{PSL}_2(3^f)$}{PSL(2,3 to the power f)}}\label{sec:57}

\begin{thm}\label{allpsl}
In the minimal counterexample, $X_1$ is not isomorphic to
$\mathrm{PSL}_2(3^f)$ for any $f$.
\end{thm}

\begin{proof}
By Theorem~\ref{shortlist}, Lemma~\ref{A6cover} and
Theorem~\ref{q9both}, we need only consider $q=3^f$ with $f\ge3$.
Lemmas~\ref{Fpair}, \ref{Ftypes} and \ref{Fnontypes} give irreducible
projective representations $A,B$ with dimensions $m,l$ satisfying
\[
 ml\ge q,\qquad r_x(A)+r_x(B)\le f.
\]
For these parameters $\mathrm{SL}_2(q)$ is the universal central
extension of $\mathrm{PSL}_2(q)$, as recalled in
\cite[p.~523]{BreuerFrob}. Lift both representations to linear
representations of $\mathrm{SL}_2(q)$. Their action on
$\operatorname{Hom}_k(A,B)$ agrees with the one in Lemma~\ref{Ftypes},
since two such actions differ by a linear character of the perfect
group $\mathrm{SL}_2(q)$. We use the lift of $x$ of order three.

For the natural module $N$ of $\mathrm{SL}_2(q)$ all simple
$k$-modules are
\[
 \bigotimes_{i=0}^{f-1}(\operatorname{Sym}^{a_i}N)^{(3^i)},
               \qquad 0\le a_i\le2 ,
\]
where the superscript denotes Frobenius twist. This also follows
from \cite[Theorems 2.2 and 2.3]{LubeckSmall}. For a direct check,
take a monomial basis indexed by $0\le j_i\le a_i$, with $j_i$
the exponent of the second basis vector in factor $i$. After acting
by the upper unitriangular element of parameter $s$, the coefficient
on the highest vector from this monomial is $s^{\sum_i j_i3^i}$.
These exponents are distinct and at most $q-1$. The functions
are therefore linearly independent on $\mathbb F_q$, so the upper
unitriangular fixed space is precisely the highest line. Conversely,
applying the opposite unitriangular group to the highest vector
gives the same powers with nonzero binomial coefficients. Interpolation
shows that this orbit spans. Every nonzero submodule has a fixed
vector for the upper group, proving irreducibility. The diagonal
torus acts on the fixed line by exponent $\sum_i a_i3^i$ modulo
$q-1$. The two cases with exponent zero modulo $q-1$ have distinct
dimensions. There are exactly $q$ semisimple classes, one for each
trace other than $\pm2$ and the two scalars. Indeed distinct-root
characteristic polynomials determine conjugacy already in
$\mathrm{SL}_2(q)$, since the determinant from the centralizer
in $\mathrm{GL}_2(q)$ is surjective, by the field norm for a
nonsplit torus. The count of $3$-regular classes proves completeness.

Write $J_i$ for a Jordan block of length $i$ with eigenvalue one.
A digit two gives a $J_3$ on the corresponding symmetric square,
since the second difference of a square of a moving vector is twice
the square of its first difference. Tensoring $J_3$ with any module
of dimension $s$ gives $sJ_3$ for the diagonal cyclic action. If all
digits are zero or one, the rule $J_2\otimes J_2=J_3\oplus J_1$
shows by induction that after the free summands are removed only
one $J_1$ or $J_2$ remains. Consequently
\[
 m\le3r_x(A)+2,\qquad l\le3r_x(B)+2,\qquad
 3^f\le ml\le(3f+4)^2/4 .
\]
At $f=4$ the right side is $64<81$, and its successive ratios
are less than three for all $f\ge4$.

It remains to consider $f=3$. If one rank is zero then
$ml\le2\cdot11<27$. If both ranks are one then $ml\le25$.
The ranks must therefore be one and two in some order. The digit
formula for dimension, $\prod_i(a_i+1)$, gives only dimensions
three or four for rank one and six or eight for rank two.
The product bound leaves $(m,l)=(4,8)$ up to interchange, with
digit strings a permutation of $(1,1,0)$ and $(1,1,1)$.
On the upper unitriangular group, the matrix entries on
$\operatorname{Hom}_k(A,B)$ are polynomials in the parameter
of degree at most $2(1+3+9)-1=25$, since passing to the dual
only replaces the parameter by its negative and transposes.
Every such polynomial sums to zero over $\mathbb F_{27}$, by
cyclicity of the multiplicative group and characteristic three
for the constant term. Thus the Sylow norm vanishes, contradicting
the regular Sylow submodule in Lemma~\ref{Fpair}.
\end{proof}

\subsection{Small Ree groups}\label{sec:58}

\begin{lem}\label{reerank21}
Let $T={}^2G_2(q)$ with $q=3^f$, $f\ge3$ odd, and $x\in T$ of order
three. Every nontrivial irreducible projective representation $M$
over $k$ satisfies
\[
 12r_x(M)\ge\dim M .
\]
If $A,B$ are irreducible projective representations, allowing the
trivial one, and $(\dim A)(\dim B)\ge q^3$, then
$r_x(A)+r_x(B)>3f$.
\end{lem}

\begin{proof}
The Schur multiplier of $T$ is trivial
\cite[p.~525]{BreuerFrob}, so we can work with linear representations.
We first choose a subgroup meeting all the classes of elements of
order three. By the subfield subgroups and involution structure
in \cite[Section 2.2]{LeemansRee}, we have
\[
 H={}^2G_2(3)\simeq H_0\rtimes\langle\sigma\rangle,\qquad
 H_0=\mathrm{PSL}_2(8),\qquad \sigma\colon a\mapsto a^2,
\]
inside $T$, and $T$ has a single class of involutions. The subgroup
can be obtained by taking successive subfield subgroups along the
prime divisors of $f$. There is one real class of elements of order
three in $T$ and two nonreal classes interchanged by inversion.
The centralizer of a real element of order three has order $q^3$
\cite[Lemmas 15 and 16]{ArumugamRee}. Here real means conjugate
to the inverse. An element $z$ of order three in a nonsplit torus
of order nine in $H_0$ is real, since the torus admits inversion
by an involution. The field automorphism $\sigma$ centralizes an
involution of $\mathrm{PSL}_2(2)$, so cannot be real. Thus
$z,\sigma,\sigma^{-1}$ represent the three classes.

Fix an involution $y$ of $H$. We claim that for each of these
representatives $x$ and every $kH$-module $L$,
\begin{equation}\label{reerankcompare21}
 \operatorname{rank}\bigl((y-1)|_L\bigr)\le4r_x(L).
\end{equation}
It suffices to treat simple modules, since the negative eigenspace
dimension of $y$ is additive on a composition series and the rank
of $(x-1)^2$ is at least the sum of the ranks on the factors.
There are three simple modules. Indeed the $3$-regular elements
lie in $H_0$, where the nonidentity ones have orders two and seven.
The involutions are conjugate, and the three pairs of inverse
nonidentity elements in a split torus of order seven are permuted
transitively by $\sigma$. This gives the three $3$-regular classes,
also recorded in the \href{https://brauer.maths.qmul.ac.uk/Atlas/v3/lin/L28/}{ATLAS
entry for $\mathrm{L}_2(8){:}3$} \cite{AtlasRep}.

The trivial module satisfies \eqref{reerankcompare21}. The second
module is the seven-dimensional quotient of the augmentation submodule
of the nine-point permutation module by the constant line. On the
affine group $B_0=2^3{:}7$, the seven nontrivial characters of the
additive group each occur once, permuted transitively by the
multiplicative group, proving simplicity. We may take $y$ to be
a translation, with four transpositions. Its negative eigenspace
has dimension four, unaffected by removing the two trivial factors.
The element $z$ has three orbits of length three on the projective
line, whereas $\sigma$ and its inverse have three fixed points
and two orbits of length three. For each $x$ choose one point in
each of two distinct orbits of length three. Applying $1+x+x^2$
to the difference of the corresponding basis vectors gives a
difference of orbit sums nonzero modulo constants. Thus $r_x(L)\ge1$.

The third simple module is $\operatorname{Ind}_{B_0}^H\theta$ for
a nontrivial linear character $\theta$ of $B_0$. Its dimension
is $27$. To prove simplicity, note that $B_0$ has two double cosets
in $H_0$. A representative of the nonidentity double coset inverts
the torus of order seven, which is the intersection of the two
point stabilizers. Since $\sigma$ normalizes $B_0$, Mackey's formula
for the endomorphism space compares $\theta$ with
$\theta^{\pm 2^i}$ on this torus for $0\le i<3$. Only the identity
double coset contributes, giving a one-dimensional endomorphism
algebra. The induced module is therefore indecomposable, and it
is projective because $3\nmid|B_0|$. In a symmetric algebra such
as $kH$ the head and socle of an indecomposable projective module
are isomorphic. If the module were not simple, projection onto its
head followed by inclusion of its socle would yield a nonzero
noninvertible endomorphism. This proves simplicity. Each $x$ acts
freely on $H/B_0$, so its orbits on the induced basis lines give
nine regular blocks. Here $r_x(L)=9$ and $27\le4\cdot9$. This
establishes \eqref{reerankcompare21}.

By \cite[Lemma 3.15]{LeemansRee}, $T$ is generated
by three involutions. All three are conjugate to $y$, and they
have zero common fixed space on a nontrivial simple module $M$.
The codimension bound and \eqref{reerankcompare21} give
\[
 \dim M\le3\operatorname{rank}\bigl((y-1)|_M\bigr)\le12r_x(M).
\]
Allowing the trivial module gives $12r_x(M)\ge\dim M-1$, and hence
\[
 12(r_x(A)+r_x(B))\ge \dim A+\dim B-2
              \ge 2\cdot3^{3f/2}-2>36f .
\]
The strict inequality holds at $f=3$, and $3^{3f/2}/f$ increases
thereafter.
\end{proof}

\begin{cor}\label{noree}
The group $X_1$ cannot be a small Ree simple group.
\end{cor}
\begin{proof}
Lemmas~\ref{Fpair}, \ref{Ftypes} and \ref{Fnontypes} give two
projective representations contradicting Lemma~\ref{reerank21}.
\end{proof}

\subsection{Three-dimensional unitary groups in characteristic three}\label{sec:60}

Let $q=3^f$ and $T=\mathrm{PSU}_3(q)$. In this subsection
$L_{ab}$ denotes the simple rational module of $\mathrm{SL}_3(k)$
of highest weight $a\omega_1+b\omega_2$, or its restriction to $T$.

\begin{thm}\label{unitary21}
Let $A,B$ be irreducible projective representations of $T$ and let
$x\in T$ have order three. Suppose that
\[
 (\dim A)(\dim B)\ge q^3,\qquad r_x(A)+r_x(B)\le3f .
\]
Then $q=3$, $x$ has Jordan type $(2,1)$ on the natural module,
and each of $A,B$ belongs to $\{L_{20},L_{02},L_{11}\}$.
For every Sylow $3$-subgroup $P_0$ of $T$ we have
\begin{equation}\label{unitarycenter}
 r_y(A)+r_y(B)\ge
 \begin{cases}
  2,&1\ne y\in Z(P_0),\\
  4,&y\in P_0\setminus Z(P_0).
 \end{cases}
\end{equation}
If $A^*\otimes B$ also contains a Steinberg submodule, then
$A\simeq B$.
\end{thm}

\begin{proof}
The Schur multiplier of $\mathrm{PSU}_3(q)$ has order
$\gcd(3,q+1)=1$ \cite[p.~524]{BreuerFrob}. Thus both representations
can be taken linear and $T=\mathrm{SU}_3(q)$. By Steinberg's tensor
product and restriction theorems \cite[Theorems 2.2 and 2.3]{LubeckSmall},
each simple module has the form
\[
 \bigotimes_{j=0}^{f-1}L_{a_j b_j}^{(3^j)},\qquad
                        0\le a_j,b_j\le2 .
\]

\proofpart{The restricted factors.}
Use $u=1+e_{12}$ in the algebraic group. We need not choose the
Hermitian form so that this particular matrix is unitary. We claim
the following table, with $J_i$ denoting a unipotent block of size $i$.
\[
\begin{array}{c|r|l|r}
 ab&\dim L_{ab}&\text{Jordan blocks of }u&r_u(L_{ab})\\ \hline
 00&1&J_1&0\\
 10,\ 01&3&J_2+J_1&0\\
 20,\ 02&6&J_3+J_2+J_1&1\\
 11&7&J_3+2J_2&1\\
 21,\ 12&15&4J_3+J_2+J_1&4\\
 22&27&9J_3&9
\end{array}
\]

Put $D=k^3$. We have $L_{10}=D$ and $L_{20}=\operatorname{Sym}^2 D$.
The symmetric square of the two-dimensional block gives $J_3$.
The mixed terms with the fixed line and the square of that line
give the other two blocks. Duality preserves the block sizes.
We use the decompositions in \cite[Proposition 4.2(a), (2), (5),
(11), and 4.2(b)]{BowmanSL3}. The composition factors of
$\operatorname{End}(D)$ are $L_{00},L_{11},L_{00}$, and
\[
 \begin{aligned}
 \operatorname{Sym}^2D\otimes D^*&\simeq L_{21}\oplus D,\\
 \operatorname{End}(\operatorname{Sym}^2D)&\simeq
                         L_{22}\oplus\operatorname{End}(D).
 \end{aligned}
\]
In particular $L_{11}=\mathfrak{sl}_3(k)/k1$. Split the first
two coordinates from the last. The two off-diagonal blocks each give
$J_2$. The trace-zero diagonal blocks are
$\operatorname{diag}(C,-\operatorname{tr}C)$ with $C$ an arbitrary
two-by-two matrix. Passing to the quotient by scalar matrices is
exactly quotienting $C$ by the two-by-two scalars, leaving the
conjugation module $\mathfrak{sl}_2(k)$. On the basis
$e_{12},e_{11}-e_{22},e_{21}$ the matrix of conjugation by $u$ is
\[
 \begin{pmatrix}1&1&-1\\0&1&1\\0&0&1\end{pmatrix},
\]
a single $J_3$. Finally $J_3\otimes J_i=iJ_3$ for $i\le3$ and
$J_2\otimes J_2=J_3+J_1$. The two tensor products on the left
above therefore have respective block lists
$4J_3+2J_2+2J_1$ and $10J_3+2J_2+2J_1$.
Subtracting $D$ and $\operatorname{End}(D)$, the latter having
blocks $J_3+2J_2+2J_1$, gives the last two rows.

\proofpart{A bound for all elements of order three.}
The only possible natural Jordan types of $x$ are $(2,1)$ and $(3)$.
Each constitutes a single $\mathrm{SL}_3(k)$-class, since a scalar
can adjust the determinant of a conjugating matrix. On the curve
$1+e_{12}+s e_{23}$, all nonzero $s$ give type $(3)$, whereas
$s=0$ gives $u$. The minors of the second difference in a rational
representation are polynomials on this curve. Thus their rank at
$s=0$ cannot exceed the common rank at $s\ne0$. We may therefore
replace $x$ by $u$ when proving the bound
\begin{equation}\label{unitarybound}
                        \dim A\le7r_x(A)+3 .
\end{equation}

If any nontrivial tensor factor is other than a twist of the natural
module or its dual, the table gives a ratio of rank to dimension at
least $1/7$ on that factor. Since each $J_3$ tensored with another
module gives as many $J_3$ blocks as the dimension of that module,
the ratio remains at least $1/7$ on the whole tensor product. In
the remaining case let $t$ be the number of nontrivial factors.
If $t=0$ the bound is immediate. Otherwise the action is
$(J_2+J_1)^{\otimes t}$. The tensor rules give $2^{t-1}$ blocks
of size one and $2^{t-1}$ of size two by induction. Hence
\[
 \dim A=3^t,\qquad r_u(A)=3^{t-1}-2^{t-1}.
\]
The bound holds directly for $t=1,2$. For $t\ge3$ the ratio is
at least $5/27>1/7$, proving \eqref{unitarybound}. Consequently
\[
 3^{3f}\le(\dim A)(\dim B)\le\left(\frac{21f+6}{2}\right)^2 .
\]
For $f=2$ this would give $729\le576$, and thereafter the left
side grows by a factor of $27$ while the right side grows by a factor
less than four. Thus $f=1$.

\proofpart{Ranks in the group over the prime field.}
Now $r_x(A)+r_x(B)\le3$. The lower bounds from the table exclude
dimensions $15$ and $27$. The product bound then forces both
dimensions to be six or seven. If $x$ has type $(3)$ it can be
represented on the natural module by a cyclic permutation of three
basis vectors. On $\operatorname{Sym}^2 D$ the squares and the
mixed products each form a three-cycle. On $\operatorname{End}(D)$
the matrix units form three orbits of length three, two consisting
of off-diagonal units. Both of these survive taking trace zero and
quotienting by the scalars, giving at least two $J_3$ blocks also
on $L_{11}$. The total rank would exceed three. Thus $x$ has
type $(2,1)$.

For the Hermitian form with ones on the antidiagonal and zeros
elsewhere a Sylow $3$-subgroup is
\[
 P_0=\left\{
 \begin{pmatrix}1&a&b\\0&1&-a^3\\0&0&1\end{pmatrix}
 \ \middle|\ a,b\in\mathbb F_9,\quad b+b^3=-a^4\right\}.
\]
The trace condition gives three choices of $b$ for each $a$, so
$|P_0|=27$, the full $3$-part of $|T|=6048$. Two elements commute
precisely when $a(a')^3=a'a^3$, so the centre consists of the
elements with $a=0$ and has order three. Every nonidentity element
has order three. The only possibly nonzero entry of $(y-1)^2$
is $-a^4$ in the top right position. Thus the noncentral elements
have type $(3)$ and the nonidentity central elements have type
$(2,1)$. This proves \eqref{unitarycenter}.

\proofpart{The Steinberg submodule.}
Suppose $A^*\otimes B$ contains a Steinberg submodule. Choose
$s,t$ lifting a basis of $P_0/Z(P_0)$ and let $z$ generate the
centre. The unique expressions $s^i t^j z^l$, $0\le i,j,l\le2$,
give
\[
 \norm_{P_0}=(s-1)^2(t-1)^2(z-1)^2 .
\]
Consider the integer weights of the algebraic torus
$\operatorname{diag}(c,1,c^{-1})$. The standard basis of $D$ has
weights $1,0,-1$. On $D$ and $D^*$ the operators $s-1,t-1$
raise weights by at least one and $z-1$ by at least two. The
corresponding filtration inclusions persist on tensor products
and torus-stable subquotients. All three possible modules of dimension
six or seven have weights between $-2$ and $2$ with one-dimensional
top weight space. Thus the image of the norm on $A^*\otimes B$
lies in the weight-four line.

The Steinberg module $L_{22}$ restricts to the regular $P_0$-module
and its fixed line is fixed pointwise by the finite diagonal torus.
For a direct check, take the matrix unit sending $e_1^2$ to $e_3^2$
in $\operatorname{End}(\operatorname{Sym}^2 D)$. Its norm lies in
the top weight line and the coefficient on the matrix unit sending
$e_3^2$ to $e_1^2$ is
\[
 \sum_{a,b} b^2 (b^3)^2=-1 .
\]
Indeed the upper right entries of the matrix and its inverse are
$b$ and $b^3$. Of the $27$ pairs only $(0,0)$ has $b=0$, and the
other $26$ contributions are each one. The norm kills the summand
$\operatorname{End}(D)$ of weight span less than eight, so it is
nonzero on $L_{22}$. Lemma~\ref{regular} gives regularity by
dimension. The finite torus
$\operatorname{diag}(d,d^2,d^{-3})$, $d\in\mathbb F_9^\times$,
acts trivially on the indicated weight-four line, with exponent eight.

The weight-four line of $A^*\otimes B$ must therefore also be fixed
pointwise by this torus. On the top lines of $L_{20},L_{02},L_{11}$
its exponents modulo eight are $2,-2,4$, respectively, from
$e_1^2,(e_3^*)^2,e_{13}$. Passing to the dual negates these
exponents, since it interchanges the first two modules and preserves
the third. The three exponents are distinct, forcing $A\simeq B$.
\end{proof}

\begin{cor}\label{nounitary3}
In the minimal counterexample for $D_{\mathrm f}$ the group $X_1$
cannot be $\mathrm{PSU}_3(3^f)$.
\end{cor}

\begin{proof}
For $f\ge2$ apply Lemmas~\ref{Fpair}, \ref{Ftypes} and
\ref{Fnontypes} and Theorem~\ref{unitary21}. Let $f=1$.
If $t>1$, the number $a$ of types moved by $x$ satisfies
$a(m+l)\le3d\le9$ by the proof of Lemma~\ref{Ftypes}.
Since the action is faithful, $a$ is a positive multiple of three.
Thus $a=3$, and $T$ is transitive and generated by conjugates of
a single three-cycle.

Such a group is alternating. Connect the supports of generating
cycles when they intersect. Their union is the whole set and the
graph is connected by transitivity. Start with one triple and
suppose we have generated the alternating group on a set of points.
A cycle meeting the set in two points gives the alternating group
on one more point by conjugation and inversion, since the original
alternating group is transitive on unordered pairs. If the intersection
is one point, conjugate by a permutation of the old alternating group
moving that point. The two cycles then share the two new points and
so generate the alternating group on four points. This provides cycles
with two old points and either new point, completing the induction.
But $6048$ lies strictly between $|A_7|$ and $|A_8|$, a contradiction.

Hence $t=1$. The subgroup $P$ is invariant under $N_{X_0}(S_0)$,
which maps onto $N_T(S_1)$ by Sylow conjugacy within the inverse
image of $S_1$. In the coordinates of Theorem~\ref{unitary21}
the diagonal torus $\operatorname{diag}(d,d^2,d^{-3})$ acts on
the parameter $a$ of $S_1/Z(S_1)$ by all nonzero scalars of
$\mathbb F_9$. Since $|P|\ge9$ and $|Z(S_1)|=3$, the image of
$P$ in this quotient is nonzero and hence surjective. Moreover
$Z(S_1)=\Phi(S_1)$ since $S_1$ is nonabelian of order $27$ and
exponent three. Thus $P=S_0$.

For the same $D,E$ and multiplicity representations $A,B$,
Lemma~\ref{Ftypes} gives $r_y(D)+r_y(E)\ge r_y(A)+r_y(B)$ for
every $1\ne y\in P$. For every lift $\widehat y\in U$ and every
$L\le Q(O)$ satisfying $[L,\widehat y,\widehat y]=1$, we have
\[
 \log_3[Q(O):L]\ge r_y(D)+r_y(E)
     \ge\begin{cases}2,&y\in Z(P),\\4,&y\notin Z(P),\end{cases}
\]
by \eqref{rank9total} and \eqref{unitarycenter}. Writing
$\mathcal P_b=\mathcal P_b(U,O,Q(O))$ as in Section~\ref{sec:59},
we have $\mathcal P_1=1$, $\mathcal P_2,\mathcal P_3\le Z(P)$,
and $|\mathcal P_b|\le27$ for $b\ge4$. Thus $|\mathcal P_b|<3^b$
for every $b\ge1$. Rule (F$^+$) gives $U\to O$, contrary to
\eqref{solvterminal}.
\end{proof}

\section{The three socles over the field of eight elements}\label{sec:61}

\subsection{Dimension estimates}
\label{sec:53}

\begin{lem}\label{otherdimensions}
Every nontrivial linear representation in characteristic three of
$\mathrm{PSU}_3(8)$ has dimension at least $56$, and for $G_2(8)$
and $\,{}^3D_4(8)$ the bound is $63$. In the minimal counterexample,
if $X_1\not\simeq A_6$, the chief factor $V$ of Theorem~\ref{shortlist}
has $\dim_{\F}V\ge27$.
\end{lem}
\begin{proof}
Extend the field to an algebraic closure. In each case the representation
is faithful by simplicity. In $G_2(8)$ the long roots give a split
subgroup of type $A_2$. Its coroots generate the whole coroot lattice.
In $\,{}^3D_4(8)$ take the split subsystem with simple roots
$\alpha_2,\alpha_2+\alpha_1+\alpha_3+\alpha_4$, where $2$ is the
central node. The two coroots span a direct summand in the simple
coroot basis, and triality fixes both roots. Thus the $A_2$ subgroup
is split for the Frobenius given by triality times the eighth power
map, as in the construction in Theorem~\ref{exceptionaltorus}.
Both groups therefore contain $\mathrm{SL}_3(8)$, with the central
node root subgroup included in the second case.
In $\mathrm{SL}_3(8)$ take the elementary abelian subgroup of order
$2^6$ formed by varying the two off-diagonal entries in the first row
of an upper unitriangular matrix and setting the remaining off-diagonal
entry to zero. The lower right $\mathrm{SL}_2(8)$ is transitive on
its nontrivial linear characters, by the trace pairing on $\mathbb F_8^2$.
By faithfulness and coprime action all $63$ occur.

In $\mathrm{PSU}_3(8)$ use the antidiagonal Gram matrix and the image
of the group
\[
 U_2=\left\{u(a,b)=
 \begin{pmatrix}1&a&b\\0&1&a^8\\0&0&1\end{pmatrix}:
 a,b\in\mathbb F_{64},\quad b+b^8=a^9\right\}.
\]
This group meets the scalars trivially and has centre
$Z_2=\{u(0,b): b\in\mathbb F_8\}$. The elements
$\operatorname{diag}(t,t^7,t^{-8})$, $t\in\mathbb F_{64}^\times$,
act on the central parameter by $t^9$ or its inverse. Thus all seven
nontrivial central characters occur. Each corresponding isotypic
component has dimension at least eight. Indeed, for fixed $a\ne0$,
the commutator parameter $ac^8+ca^8$ runs through $\mathbb F_8$
as $c$ varies. Each nontrivial central character therefore gives a
nondegenerate commutator pairing on $U_2/Z_2$. The corresponding
summand of the group algebra is semisimple of dimension $64$, with
basis the coset representatives multiplied by the central character
idempotent. Only the identity coset contributes to its centre by
nondegeneracy, so this algebra is a full matrix algebra of degree eight.
This proves the bound $7\cdot8=56$.

The chief factor in Theorem~\ref{shortlist} is faithful for $X_1$,
so the estimates apply on restriction to these simple socles. The
remaining dimension assertion follows from that theorem in defining
characteristic and from Theorem~\ref{j3critical}.
\end{proof}

\subsection{Passing through the Frattini kernel}

\begin{lem}\label{descent8}
Suppose $X_1$ is one of the cases of Theorem~\ref{shortlist}
with socle $T=\mathrm{PSU}_3(8)$, $G_2(8)$ or $\,{}^3D_4(8)$.
Assume that the Schur multiplier of $T$ has order a power of three,
possibly one. Suppose further that for each $x_1\in X_1$ of order
three, every $k[T\langle x_1\rangle]$-module on which $T$ acts
nontrivially satisfies $r_{x_1}\ge7$. Then this $X_1$ cannot occur
in the minimal counterexample.
\end{lem}

\begin{proof}
The respective Sylow $3$-subgroup orders of the three socles are
$3^4,3^5,3^6$, by the order formulas. The $3$-part of the outer
automorphism group of $\mathrm{PSU}_3(8)$ has order nine
\cite{Atlas,AtlasRep}. For $G_2(8)$ the outer quotient has order
at most three, and for $\,{}^3D_4(8)$ it is trivial by
Theorem~\ref{exceptionaltorus}. Hence $d\le6$.
Take $x$ as in \eqref{Fbudget} and let $x_1$ be its image.
Every absolute constituent coming from $Q(O)$ has rank at most
six, and the sum of all the ranks is at most six. On the faithful
$X_1$-module $k\otimes_{\F} V$ the rank is at least seven. Since
$V$ is simple over the perfect field $\F$, its scalar extension
is semisimple, so $Q(O)$ has no chief factor isomorphic to $V$.

\proofpart{Finding two factors without projectivity.}
Choose $W\le O$ minimal among $G$-normal subgroups having $V$ as
a chief factor. Every nonzero $G$-quotient of $W$ has $V$ as a
chief factor. If $[W,O,W]=1$, then $W\le Q(O)$, a contradiction.
As in Lemma~\ref{Fpair} let $B_0=W$, $B_{j+1}=[B_j,O]$ and take
$h\ge1$ maximal with $[B_h,W]\ne1$. Again $B_h\le Q(O)$.
Take a simple $G$-quotient $E_0$ of $[B_h,W]$. We have
$[B_h,[W,O]]\le[[B_h,W],O]$ since $[B_{h+1},W]=1$. Commutation
therefore gives a nonzero $X_0$-homomorphism
\[
 W/(W^3[W,O])\longrightarrow
       \operatorname{Hom}_{\F}(B_h/(B_h^3B_{h+1}),E_0).
\]
The image has $V$ as a composition factor. Since $K$ acts trivially
on $V$ and $3\nmid |K|$, exactness of taking $K$-fixed points
preserves this factor. Extend scalars and refine composition series
in both variables. Exactness of $\operatorname{Hom}_K$ in both
variables gives absolute constituents $D,E$ from $Q(O)$ such that
$T$ acts nontrivially on $\operatorname{Hom}_K(D,E)$. Indeed,
$k\otimes_{\F}V$ has at least one constituent with nontrivial
$T$-action by faithfulness and semisimplicity. This argument
requires no projectivity of $V$.

\proofpart{The action on types.}
As in Lemma~\ref{Ftypes}, $D|_K$ and $E|_K$ have the same set
$\Omega$ of types. If $T$ acts nontrivially on it, apply the rank
hypothesis to the permutation module $k[\Omega]$ for
$T\langle x_1\rangle$. Each three-cycle of $x_1$ contributes one to
the rank, so there are at least seven such cycles. Then $r_x(D)\ge7$,
contrary to \eqref{Fbudget}. Thus $T$ fixes $\Omega$ pointwise.

\proofpart{A pair of multiplicity spaces.}
For $\theta\in\Omega$ let $D_\theta,E_\theta$ denote the isotypic
components of that type. Choose $\theta$ for which $T$ acts
nontrivially on the summand $\operatorname{Hom}_K(D_\theta,E_\theta)$
of $\operatorname{Hom}_K(D,E)$. The intertwiner argument of
Lemma~\ref{Ftypes}, now on the inverse image of the stabilizer
of $\theta$, gives projective actions on the two multiplicity
spaces. At least one of these actions is projectively nontrivial
on $T$. Otherwise $T$ acts by scalars on the summand and hence
trivially since it is perfect.

If $x_1$ moves $\theta$, its three-cycle gives
$r_x(D)\ge\dim D_\theta$ and $r_x(E)\ge\dim E_\theta$. Thus both
dimensions are at most six. Since $k^\times$ has no elements of
order three, the multiplier hypothesis linearizes every projective
representation of $T$ over $k$, by lifting to the universal central
extension. We would obtain a nontrivial representation of $T$
of dimension at most six. But the proof of
Lemma~\ref{otherdimensions} gives lower bounds $56,63,63$,
respectively, from the seven nontrivial central characters of the
unitary unipotent group and the split $\mathrm{SL}_3(8)$ subgroups
in the other two groups.

Thus $x_1$ fixes $\theta$ and we have projective actions of
$T\langle x_1\rangle$ on the multiplicity spaces. These too lift
to linear actions. If $x_1\notin T$, the group is
$T\rtimes\langle x_1\rangle$. Linearize on $T$ and scale the
matrix of $x_1$ to have cube one. Any discrepancy in the conjugation
relation gives a linear character of $T$, hence is trivial.
On at least one multiplicity space $T$ acts nontrivially, so the
rank of $x_1$ there is at least seven. Tensoring with a fixed line
of the normalized intertwiner for $x$, as in Lemma~\ref{Ftypes},
gives rank at least seven on $D_\theta$ or $E_\theta$. This again
contradicts \eqref{Fbudget}.
\end{proof}

\subsection{Second differences in the three groups}

The Schur multiplier of $\mathrm{PSU}_3(8)$ has order three
by the \href{https://brauer.maths.qmul.ac.uk/Atlas/clas/U38/}{ATLAS
entry for $\mathrm U_3(8)$} \cite{AtlasRep}. The multipliers of
$G_2(8)$ and $\,{}^3D_4(8)$ are trivial
\cite[p.~525]{BreuerFrob}. It therefore remains to prove the rank
hypothesis of Lemma~\ref{descent8}.

\begin{lem}\label{nondefrank8}
Let $T=\mathrm{PSU}_3(8)$, $G_2(8)$ or $\,{}^3D_4(8)$ and let
$x\in\Aut(T)$ have order three, with $x\in T$ in the last case.
Put $X=T\langle x\rangle$. If $T$ acts nontrivially on a
finite-dimensional $kX$-module $M$, then $r_x(M)\ge7$.
\end{lem}

\begin{proof}
By simplicity $T$ acts faithfully. We may conjugate $X$ and $x$
in $\Aut(T)$ and transport the module along the isomorphism. This
does not require an extension of $M$ to a larger group.

\proofpart{Comparison inside a rank-one subgroup.}
For elements $x,y$ of orders three and two in $\mathrm{SL}_2(8)$,
respectively, every $k[\mathrm{SL}_2(8)]$-module $L$ satisfies
\begin{equation}\label{nondefL28}
 \operatorname{rank}\bigl((y-1)|_L\bigr)\le4r_x(L).
\end{equation}
Indeed induce $L$ to $\mathrm{SL}_2(8){:}3$ and apply
\eqref{reerankcompare21}. Restriction back to $\mathrm{SL}_2(8)$
gives the direct sum of three twists by field automorphisms.
All three summands give the same ranks, since elements of order two
form one class and those of order three form one class. For involutions
this follows from the Jordan form and the fact that all nonzero
elements of $\mathbb F_8$ are squares. Elements of order three have
irreducible characteristic polynomial $z^2+z+1$, and the determinant
on the nonsplit centralizer in $\mathrm{GL}_2(8)$ is a surjective
field norm. Dividing by three gives \eqref{nondefL28}.

\proofpart{The unitary group and split elements.}
Let $T=\mathrm{PSU}_3(8)$. Use the antidiagonal Gram matrix and
the groups $U_2,Z_2$ of Lemma~\ref{otherdimensions}. Thus
\[
 U_2=\left\{u(a,b)=
 \begin{pmatrix}1&a&b\\0&1&a^8\\0&0&1\end{pmatrix}
 \ \middle|\ a,b\in\mathbb F_{64},\quad b+b^8=a^9\right\},
 \qquad Z_2=\{u(0,b)\mid b\in\mathbb F_8\}.
\]
Each of the seven nontrivial central characters occurs with
multiplicity at least eight. Exactly four are negative on a given
$1\ne y\in Z_2$, so $\operatorname{rank}(y-1)\ge32$ on $M$.

We may take $x$ in the group generated by $\mathrm{PGU}_3(8)$ and
the coordinatewise fourth-power automorphism $\sigma$. Indeed
$|\mathrm{PGU}_3(8):T|=3$, and $\sigma$ has order three and
normalizes $\mathrm{PGU}_3(8)$ but does not belong to it. On
$u(0,b)$ it sends $b$ to $b^4$, whereas a linear isometry
normalizing $Z_2$ must scale $b$, by conjugation on $be_{13}$.
Equality of projective unipotent matrices here gives equality of
their unipotent representatives. Thus the indicated subgroup has
the full $3$-part of $\Aut(T)$, since $\operatorname{Out}(T)$
has order $18$ \cite{AtlasRep}. Sylow conjugacy suffices.

Suppose first $x\in\mathrm{PGU}_3(8)$. Lift $x$ to an isometry
$A$ with $A^3=a1$, $a\in\mu_9$, the group of norm-one scalars in
$\mathbb F_{64}^\times$. If $a$ is a cube in $\mu_9$, rescale so
that $A^3=1$. Its eigenvalues lie in $\mu_3$ and distinct
eigenspaces are orthogonal and nondegenerate. If all eigenvalues
are distinct, the eigenspace of eigenvalue one can be taken as the
middle coordinate and the remaining two as a decomposition of its
orthogonal complement. Thus $x$ belongs to the
$\mathrm{SU}_2(8)\simeq\mathrm{SL}_2(8)$ acting on the first and
third coordinates. This subgroup contains $Z_2$. Applying
\eqref{nondefL28} gives $r_x(M)\ge8$.

If an eigenvalue is repeated we may take
$A=\operatorname{diag}(1,\omega,1)$ with $\omega$ a primitive cube
root of unity. Then $x$ centralizes $Z_2$ and acts on $U_2/Z_2$
by a nonidentity scalar of order three. In the isotypic component
of each nontrivial central character choose a simple
$U_2\langle x\rangle$-submodule $D$. Its restriction to $U_2$ is
the unique eight-dimensional simple module for that central character.
Indeed the corresponding summand of $kU_2$ is a full matrix algebra
of degree eight by Lemma~\ref{otherdimensions}. An intertwiner
between the simple module and its $x$-twist has scalar cube and can
be rescaled to have cube one, giving an extension. The multiplicity
space then carries a cyclic action of order dividing three and hence
has a nonzero fixed vector. Simplicity of $D$ forces multiplicity one.

The matrices of representatives of $U_2/Z_2$ on $D$ span
$\operatorname{End}_k(D)$, so these $64$ matrices form a basis.
On the corresponding lines $x$ fixes one and permutes the rest in
$21$ three-cycles. Each cycle contributes a regular summand, whence
$r_x(\operatorname{End}_k(D))\ge21$. If $(x-1)^2D=0$, write the
operator on $D$ as $1+N$. Then $N^2=0$, $\operatorname{rank}N\le4$,
and the second difference of conjugation on the matrix space is
$B\mapsto-2NBN$, of rank at most $16$. This contradiction shows
that each of the seven distinct central isotypic components contributes
at least one to $r_x(M)$.

\proofpart{Nonsplit elements in the unitary group.}
If $a$ is not a cube in $\mu_9$, then $z^3-a$ is irreducible over
$\mathbb F_{64}$, since the cubes in $\mathbb F_{64}^\times$
intersect $\mu_9$ in $\mu_3$. Let $E=\mathbb F_{64^3}$ and take
$\lambda^3=a$ in $E$, so $|\lambda|=27$. On the three-dimensional
$\mathbb F_{64}$-space $E$ take the Hermitian form
\[
 (u,v)=\operatorname{Tr}_{E/\mathbb F_{64}}(u v^{8^3}).
\]
This form is nondegenerate by the trace pairing. Both multiplication
by $\lambda$ and $v\mapsto v^{64}$ are isometries, since
$27\mid 8^3+1$ and the trace is invariant under the latter map.
The isometry $B\colon v\mapsto\lambda v^{64}$ satisfies
\[
 B^3=\lambda^{1+64+64^2}1=a1
\]
because the exponent is three modulo $27$. Hence $A,B$ have the
same irreducible characteristic polynomial. They are conjugate
by an isometry. Indeed, identify them first by a linear conjugacy.
The two invariant Hermitian forms then differ by an invertible
self-adjoint operator $C$ commuting with the common transformation.
The commuting algebra is the field $E$, on which the adjoint induces
a nontrivial involution since it restricts to the Hermitian involution
on the scalars. Surjectivity of the field norm gives $C=D^*D$.
Correcting the linear conjugacy by $D$ gives an isometry.

It follows that $x$ normalizes a group $J$ of order $19$ of
multiplication operators, acting on it by the nontrivial $64$th
power map. Indeed $19\mid 8^3+1$ and $19\nmid63$, so these
operators are isometries with determinant one and map injectively
into $T$. The \href{https://www.math.rwth-aachen.de/homes/sam/ctbllib/ctbltoc/data/U3(8).html}{maximal
subgroup list for $\mathrm U_3(8)$} in \cite{CTblLib} shows that
the only maximal subgroups of order divisible by $19$ have structure
$19{:}3$. Each contains a unique subgroup of order $19$. Thus two
distinct conjugates of $J$ generate $T$.

Take a nontrivial simple factor $L$ of $M|_T$. Such a factor exists,
since otherwise the image of $T$ would be a $3$-group. By
Lemma~\ref{otherdimensions}, $\dim L\ge56$. Two distinct conjugates
of $J$ have no nonzero common fixed vector on $L$, so
$\operatorname{codim}_L C_L(J)\ge28$. Restriction to $J$ is
semisimple. Its nontrivial character spaces in $M$ therefore have
total dimension at least $28$. They are permuted by $x$ in
three-cycles, and $r_x(M)\ge28/3>6$.

\proofpart{Field automorphisms in the unitary case.}
If $x\notin\mathrm{PGU}_3(8)$, replace it by its inverse if
necessary, which preserves $r_x$. Take a semilinear lift $A\sigma$
with $A$ an isometry. Its cube is a scalar in $\mu_9$ fixed by
$\sigma$, so it lies in $\mu_3$. Since $b\mapsto b^{1+4+16}$
maps $\mu_9$ onto $\mu_3$, rescaling gives a lift with cube one.
By Galois descent the fixed vectors form an $\mathbb F_4$-space
of dimension three whose scalar extension is the original space.
The form restricts to a nondegenerate Hermitian form there, since
the eighth power on $\mathbb F_4$ is the square map. Choose a basis
of this fixed space with antidiagonal Gram matrix. In that basis $x$
acts by fourth powers. On $Z_2$ the map $b\mapsto b^4$ has fixed
space $\mathbb F_2$, so on its seven nontrivial characters it has
one fixed point and two three-cycles. Each cycle contributes at
least eight to the rank, giving $r_x(M)\ge16$.

\proofpart{The classes of elements of order three in the exceptional groups.}
Use the simply connected algebraic group and the Frobenius $F_0$
from Theorem~\ref{exceptionaltorus}. First assume $x\in T$.
Elements of order three are semisimple, and their algebraic conjugacy
classes are determined by Weyl group orbits in a maximal torus.
Their centralizers in the algebraic group are connected by Steinberg's
theorem, see \cite[Theorem 2.1 and Lemma 2.2]{Cotner}. Hence two
$F_0$-fixed elements in the same algebraic class are conjugate in
the finite group. Indeed, if a conjugating element $g$ sends the
first to the second by $v\mapsto gvg^{-1}$, then $g^{-1}F_0(g)$
centralizes the first element. Apply Lang--Steinberg in that
centralizer \cite[Theorem 1.4.8]{GeckMalle} to write
$g^{-1}F_0(g)=c^{-1}F_0(c)$. Now $gc^{-1}$ is an $F_0$-fixed
conjugating element. After choosing a primitive cube root of unity,
the $3$-torsion of the maximal torus identifies with the coroot
lattice modulo three, by simple connectedness. A semisimple element
of order three in a root $\mathrm{SL}_2$ is represented by the
corresponding coroot up to sign.

For $G_2$ let $\alpha,\beta$ be simple roots, short and long,
respectively. Modulo three $s_\alpha$ sends $\beta^\vee$ to
$\beta^\vee+\alpha^\vee$, and $s_\beta$ fixes $\alpha^\vee$.
Each reflection negates its own coroot. Thus the two nonzero
multiples of $\alpha^\vee$ form one orbit and the other six
nonzero vectors form the orbit of $\beta^\vee$. The two simple-root
subgroups $\mathrm{SL}_2(8)$ therefore contain representatives
for all possibilities.

For $D_4$ take simple roots
\[
 e_1-e_2,\quad e_2-e_3,\quad e_3-e_4,\quad e_3+e_4 .
\]
The coroot lattice has index two in $\mathbb Z^4$, so modulo three
it is $\F^4$. Its Weyl group consists of permutations and even
numbers of sign changes. Vectors with one, two or three nonzero
coordinates give one orbit for each support size. Those with four
nonzero coordinates give two orbits distinguished by the parity
of the number of minus signs. Triality $\tau$ cycles the three
outer nodes, so the images of $e_1$ under $\tau,\tau^2$ are the
vectors $\tfrac12(e_1+e_2+e_3\pm e_4)$ in some order. This follows
also by writing $e_1$ as the sum of the first two simple roots and
half the sum of the last two. Thus triality cycles the orbit of
support size one and the two of size four. The eighth power acts
modulo three as the negative identity, which belongs to the Weyl
group. Hence only the orbits of support sizes two and three can
be stable under $F_0=\tau\rho_8$, where $\rho_q$ is the
$q$th-power Frobenius.

The central node gives an $\mathrm{SL}_2(8)$ representing support
size two. The diagonal $\mathrm{SL}_2(8)$ in the three commuting
outer root groups of type $A_1$ represents support size three,
since the sum of their coroots is $e_1-e_2+2e_3$. This diagonal
group is contained in the $F_0$-fixed subgroup
$\mathrm{SL}_2(8^3)$ of the product of the three rank-one groups.
Indeed a fixed triple has the form
$(g,\rho_8(g),\rho_{8^2}(g))$ with $\rho_{8^3}(g)=g$, after choosing
the cyclic order of the three nodes.

\proofpart{Ranks in the exceptional groups.}
For the long root of $G_2$ and the central node of $D_4$, the
corresponding $\mathrm{SL}_2(8)$ lies in the split
$\mathrm{SL}_3(8)$ of Lemma~\ref{otherdimensions}. On the elementary
abelian subgroup of order $2^6$ in the first row, every nontrivial
linear character occurs. Each nonidentity element acts negatively
on at least $32$ dimensions. All root involutions are conjugate
in this $\mathrm{SL}_3(8)$, so \eqref{nondefL28} gives $r_x(M)\ge8$.
For the outer diagonal group in $D_4$, all nontrivial characters
of the upper unitriangular group of $\mathrm{SL}_2(8^3)$ occur,
since the diagonal torus acts transitively by nonzero squares and
the action is faithful. Hence a nonidentity upper unitriangular
element of the diagonal $\mathrm{SL}_2(8)$ has negative eigenspace
of dimension at least $8^3/2=256$. Again apply \eqref{nondefL28}.

For the short root of $G_2$ take the involution $y=x_\alpha(1)$.
It normalizes the abelian group
$X_{2\alpha+\beta}X_{3\alpha+\beta}$, centralizes the second factor
and satisfies
\[
 x_{2\alpha+\beta}(u)^y
       =x_{2\alpha+\beta}(u)x_{3\alpha+\beta}(u)
                    \qquad(u\in\mathbb F_8).
\]
Indeed in the Chevalley commutator formula \cite{Steinberg} the
root string in the negative $\alpha$-direction has two steps, so
the coefficient is $\pm3$, equal to one in characteristic two,
and there are no higher terms. Each of the seven nontrivial characters
of $X_{3\alpha+\beta}$ has multiplicity at least eight, since this
long root group can be taken as one coordinate of the first-row
subgroup in the split $\mathrm{SL}_3(8)$. Among characters of
the displayed abelian group all those nontrivial on this long root
group are interchanged in pairs by $y$, by the formula above.
On each pair of character spaces $y-1$ has rank half their total
dimension. Thus $\operatorname{rank}(y-1)\ge7\cdot8/2=28$
and \eqref{nondefL28} yields $r_x(M)\ge7$.

Finally, for $T=G_2(8)$ and $x\notin T$, inversion if necessary
gives $x=g\rho_2$ with $g\in T$ by
\cite[Proposition 11.14]{Schulte}. By Lang--Steinberg in the
algebraic group write $g=b^{-1}\rho_2(b)$. Then
\[
 1=g\rho_2(g)\rho_2^2(g)=b^{-1}\rho_8(b),
\]
so $b\in T$ and we may take $x=\rho_2$. On the first-row subgroup
of the split long-root $\mathrm{SL}_3(8)$ this acts by coordinatewise
squaring. Its fixed subgroup has order four and the same is true
on the dual group. Of the $63$ nontrivial characters, only three
are fixed. The other $60$ character spaces give at least $20$
regular summands. This completes the proof.
\end{proof}

Combining Lemmas~\ref{descent8} and~\ref{nondefrank8} with the
multiplier orders above excludes all three socles over the field
of eight elements.

\section{Proof of the main theorem}\label{sec:62}
\begin{proof}[Proof of Theorem~\ref{main}]
Apply the rules in Section~\ref{sec:1} to the given group $S$ until
none applies. Theorem~\ref{Fplus} shows that the resulting subgroup
$D_{\mathrm f}(S)$ is nontrivial, characteristic and independent of
the chain. This fixes $D_{\mathrm f}(S)$ before $G$ is chosen.

If \eqref{goal} fails, take a minimal counterexample as in
Section~\ref{sec:30}. For $O=O_3(G)$, Theorem~\ref{minimalenv}
gives $1<O<S$, $C_G(O)=Z(O)$ and a unique maximal overgroup of $S$.
Theorem~\ref{criticalfactor} yields a chief factor of $O$ on which
every nonidentity element of $S/O$ acts nonquadratically.
By Theorems~\ref{onecomponent} and~\ref{shortlist}, the group
$X_1=(G/O)/\Phi(G/O)$ belongs to the list in
Theorem~\ref{shortlist}. For clarity we collect the exclusions.
\[
\begin{array}{ll}
 \text{Group or socle}&\text{Exclusion}\\ \hline
 \mathrm{PSL}_2(9) & \text{Lemma~\ref{A6cover} and Theorem~\ref{q9both}}\\
 \mathrm{PSL}_2(3^f),\ f\ge3&\text{Theorem~\ref{allpsl}}\\
 \mathrm{PSU}_3(3^f)&\text{Corollary~\ref{nounitary3}}\\
 {}^2G_2(3^f),\ f\ge3\text{ odd}&\text{Corollary~\ref{noree}}\\
 J_3&\text{Theorem~\ref{j3critical}}\\
 \mathrm{PSU}_3(8),\ G_2(8),\ {}^3D_4(8)&
                 \text{Lemmas~\ref{descent8} and~\ref{nondefrank8}}
\end{array}
\]
The last line includes the extensions allowed by the list. This
exhausts the possibilities and proves \eqref{goal}.
\end{proof}

\begin{cor}\label{joint}
Let $K_1(S),K_2(S)$ be the subgroups in Glauberman's
theorem~\cite[Theorem~A]{G24}. For every finite $G$ with
$S\in\Syl_3(G)$, put $H_i=N_G(K_i(S))$. Then the same subgroup
$D_{\mathrm f}(S)$ satisfies
\[
 S\cap H_i'\ \le\ S\cap N_G(D_{\mathrm f}(S))'
                           \qquad(i=1,2).
\]
\end{cor}
\begin{proof}
Both derived subgroups lie in $G'$, so both inclusions follow from
Theorem~\ref{main}. Conversely, the product formula \eqref{two}
shows that these two inclusions would suffice to prove the theorem.
\end{proof}

\end{document}